\documentclass[11pt,a4paper]{amsart}
\usepackage[T1]{fontenc}
\usepackage[utf8]{inputenc}
\usepackage{lmodern}
\usepackage{amscd,amssymb,amsopn,amsmath,amsthm,amsfonts,graphics,verbatim,calc}
\usepackage{rotating,mathrsfs,color,booktabs}
\usepackage[all]{xy}
\usepackage{tikz-cd}
\usepackage{enumitem}
\usepackage[a4paper,margin=1in]{geometry}
\usepackage{microtype}
\usepackage{hyperref}
\numberwithin{equation}{section}

\hypersetup{colorlinks=true,linkcolor=blue,citecolor=blue,urlcolor=blue}
\newtheorem{theorem}{Theorem}[section]
\newtheorem{proposition}[theorem]{Proposition}
\newtheorem{corollary}[theorem]{Corollary}
\newtheorem{lemma}[theorem]{Lemma}
\newtheorem{fact}[theorem]{Fact}
\newtheorem{example}[theorem]{Example}\newtheorem{notation}[theorem]{Notation}

\newtheorem{remark}[theorem]{Remark}
\newtheorem{question}[theorem]{Question}
\newtheorem{conjecture}[theorem]{Conjecture}\newtheorem{discussion}[theorem]{Discussion}

\newtheorem{definition}[theorem]{Definition}

\newcommand{\Hom}{\operatorname{Hom}}
\newcommand{\Gr}{\operatorname{Gr}}
\newcommand{\Ann}{\operatorname{Ann}}

\DeclareMathOperator{\edim}{edim}
\DeclareMathOperator{\len}{\ell}
\newcommand{\m}{\mathfrak m}
\newcommand{\n}{\mathfrak n}
\newcommand{\Soc}{\operatorname{Soc}}
\newcommand{\Fr}{\operatorname{Fr}}\newcommand{\tr}{\operatorname{tr}}

\newcommand{\dimF}{\dim_k}

\newcommand{\WLP}{\mathrm{WLP}}
\newcommand{\SLP}{\mathrm{SLP}}

\newcommand{\N}{\mathcal N}

\newcommand{\gr}{\operatorname{gr}}
\newcommand{\Tr}{\operatorname{Tr}}
\newcommand{\ini}{\operatorname{in}}
\newcommand{\rk}{\operatorname{rank}}

\newcommand{\Dq}{\Delta_q}

\DeclareMathOperator{\id}{id}

\newcommand{\ellR}{\ell_R}
\begin{document}
\author[M. Asgharzadeh and E. Mahdavi]{Mohsen Asgharzadeh and Elham Mahdavi}
\date{}

\address{M. Asgharzadeh}
\email{mohsenasgharzadeh@gmail.com}

\address{E. Mahdavi}
\email{elham.mahdavi.gh@gmail.com}
\title[Eggert's conjecture]{Eggert's conjecture in local algebra}

\begin{abstract}
Let $\mathcal{N}$ be a finite-dimensional commutative associative nilpotent algebra
 over a perfect field $k$ of characteristic $p>0$. Eggert's conjecture
 asserts that $\dim_k \mathcal{N}\geq p\dim_k \mathcal{N}^{[p]}$, where $\mathcal{N}^{[p]}$ is the
 image of Frobenius. Using the Artinian local algebra $k\oplus \mathcal{N}$, we obtain sufficient
 conditions in terms of Hilbert functions, and so positive answer for monomial algebras. Then we investigate (nearly) Gorensteinness in
 characteristic two,  and present an approach toward the nilpotency index. Then we prove the desired claim when $p<5$, and several higher  characteristic.

 For Cohen--Macaulay local rings, we formulate an
 equivalent conjecture in terms of the inverse image of a minimal
 reduction under Frobenius. In characteristics two and three the
 conjecture remains equivalent even if the tangent cone is required to
 be Cohen--Macaulay with unimodal $h$-vector. A stronger numerical
 condition on this vector gives the inequality for all minimal
 reductions of strict complete intersections and of rings with
 Gorenstein tangent cone of embedding codimension at most three.
 Finally, we express the conjecture in terms of inverse systems,
 local cohomology, integral closure and Cartier operators.
\end{abstract}
	\maketitle
 \tableofcontents

\section{Introduction}\label{sec:intro}
Let $k$ be a perfect field of characteristic $p>0$, and let $\mathcal{N}$ be a
 finite-dimensional commutative associative nilpotent $k$-algebra. For
 $q=p^r$ with $r\geq1$, set
$\mathcal{N}^{[q]}:=\{a^q:a\in \mathcal{N}\},$ this is denoted in some references by  $\mathcal{N}^{(q)}$.
Since the $q$th-power map is additive and semilinear with respect to an
 automorphism of $k$, this is an $k$-subalgebra of $\mathcal{N}$. Eggert's
 conjecture \cite{Eggert} asserts that
$\dim_k \mathcal{N}\geq p\dim_k \mathcal{N}^{[p]}.$
For history, survey, additional discussions  and related questions, see \cite{Bergman} and references therein by Bergman.

The algebra $\mathcal{N}$  has no identity unless it is zero. To apply the methods of
 local algebra, we consider its unitization
$$A:=k\oplus \mathcal{N},\qquad (a,x)(b,y):=(ab,ay+bx+xy).$$
Then $A$ is an Artinian local $k$-algebra with maximal ideal $\m=\mathcal{N}$
 and residue field $k$. Conversely, any finite-dimensional local
 $k$-algebra with residue field $k$ is of this form. Since $k$ is perfect
 $A^{[q]}=k^{[q]}\oplus\m^{[q]}=k\oplus\m^{[q]}$, the conjecture is equivalent to
\[
 p\bigl(\dim_k A^{[p]}-1\bigr)\leq\dim_k A-1.
\]
If the conjecture holds for all nilpotent algebras in characteristic
 $p$, iteration on the Frobenius image algebras gives the same inequality
 with $p$ replaced by any power $q=p^r$.

For an algebra
 or an ideal $B$, we distinguish the Frobenius image $B^{[q]}$ from the
 ordinary power $B^q$ and, for an ideal, from the Frobenius ideal
 $B^{[q]}$ generated by its $q$th powers. For an Artinian local
 $k$-algebra with residue field $k$, length equals $k$-dimension.

In Section~2 we show that a positively graded algebra with unimodal
 Hilbert function satisfies Eggert's inequality:
 
 \begin{theorem} 	Let $A=k\oplus\bigoplus_{n>0}A_n$ be a finite-dimensional	positively graded commutative algebra over a perfect field $k$	of characteristic $p>0$. Let	$	\mathcal{N}=\bigoplus_{n>0}A_n$.	If the Hilbert function $(h_n)_{n\geq 1}$ is unimodal, then
 	${\dim_k \mathcal{N}\geq p\dim_k \mathcal{N}^{[p]}.}$
 \end{theorem}
 This applies to standard graded
 Artinian Gorenstein algebras of embedding dimension at most three and
 to certain nonstandard gradings.  Then relates the conjecture to
 Bergman's power-subspace question,  and Lefschetz
 properties.   Then relates the conjecture to
 Bergman's power-subspace question.  We show the Eggert bound over monomial algebras (see {Proposition} \ref{prop:monomial}). This drops some additional conditions from the main result of \cite{KimPark}. Then, we recover this from  a different argument. Let $A=\bigoplus_{i\geq0}A_i$ be a standard graded Artinian algebra with $A_0=k$. It has the weak Lefschetz property if there exists $\ell\in A_1$ such that
 $\times\ell:A_i\longrightarrow A_{i+1}$
 has maximal rank for every $i$. It has the strong Lefschetz property if some $\ell\in A_1$ makes all maps
 $\times\ell^j:A_i\longrightarrow A_{i+j}$
 have maximal rank. See the survey \cite{MN}.
 
 \begin{proposition}	For standard graded Artinian algebras over a perfect field of	positive characteristic,	\[	\SLP\ \Longrightarrow\ \WLP\ \Longrightarrow\	\text{unimodal Hilbert function}\ \Longrightarrow\	\text{Eggert's inequality for }\mathfrak m_A.	\]
 \end{proposition}

In Section~3 we establish the conjecture in characteristic two for
 Artinian Gorenstein algebras, their socle quotients (Proposition~\ref{thm:gor} and
 Corollary~\ref{prop:teter}).  We also record equality examples,
 a formulation for complete intersections in terms of Frobenius roots,
 and a formulation in terms of Macaulay inverse systems.  In arbitrary
 characteristic we obtain a sufficient condition in terms of the
 symmetric decomposition of the radical Hilbert function:\begin{theorem}
 	With the above notation, assume that each sequence
 	$(b_l(0),\ldots,b_l(l))$	is unimodal. Then, for every $q=p^r$,
 	$q\dim_k\mathfrak n^{[q]}	\leq\dim_k A-1.$	Moreover, if
 	$\Soc(A)\cap\mathfrak n^{[q]}=0,$	then the inequality is strict. The socle quotient	$A/\Soc(A)$ also satisfies the same Eggert inequality, with	its own maximal ideal, for every $q=p^r$.
 \end{theorem}

  Section~4
 treats the case of small nilpotency index.
When then present the Eggert's formula in characteristic 2 and 3 without additional assumptions. \begin{corollary} 
	In characteristic three, without additional assumptions,
	$3\dim_k\N\geq7\dim_k\N^{[3]}.$
	Consequently, for all $m\geq1$,
	$\dim_k\N\geq\left(\frac73\right)^m\dim_k\N^{[3^m]}.$
\end{corollary}The proof  of this uses algebraic De Rham complex. We give the formula in char. five in a serial of nontrivial cases.  Also, we investigate the  algebras of small Loewy length:\begin{corollary} 
Suppose that $\mathcal{N}^N=0$. Then Eggert's inequality holds in each of the following:	
\begin{enumerate}	
	\item $p\geq N-1$;		
	\item $p\geq N$;	
	\item $\dim_k \mathcal{N}\leq p+3$.
\end{enumerate}
\end{corollary} Also we investigate algebras of high characteristic, as well.
We close \S 4 by presenting several related inequalities.

Section~5 concern Artinian reductions of Cohen--Macaulay local
 rings. We show that the proposed lower bound for the colength of the
 Frobenius ideal is false even for Gorenstein local domains, and determine
 a sharp replacement. In Theorem~\ref{thm:higherequiv} we reformulate
 Eggert's conjecture using the inverse image of a minimal reduction
 under Frobenius and prove the equivalence in each fixed dimension.
 We distinguish the resulting Frobenius rank from the colength of the
 Frobenius ideal and from Hilbert--Kunz multiplicity.
Theorem~\ref{thm:filtered-equivalence} shows that in characteristics two
 and three the conjecture remains equivalent under a restriction on the
 $h$-vector of the Cohen--Macaulay tangent cone. Nonlinear reductions
 can have larger Frobenius rank than all linear reductions
 (Proposition~\ref{prop:nonlinear-rank}). Nevertheless,
 Corollary~\ref{cor:balancedhigher} establishes the desired inequality
 for all minimal reductions of strict complete intersections and
 rings with Gorenstein tangent cones of embedding codimension at most
 three. The finally, we interpret the parameter-ideal formulation
 in terms of a modified Frobenius action on local cohomology and the
 corresponding Cartier operator on the canonical module.

As a  sample we show:
\begin{theorem}
Let $(R,\m,k)$ be a Noetherian local ring and let $I$ be an
$\m$-primary and integrally closed ideal. For an integer $n\ge1$, recall that
$K_n(I)=\{x\in R:x^n\in I\}$,  $\N=\m/I$. Then
	$$
	\ellR(R/I)-1\ \ge\ n\bigl(\ellR(R/K_n(I))-1\bigr)
	\qquad(n\ge1).
	$$
	Consequently, if $R/I$ has a perfect coefficient field of characteristic
	$p>0$, then $\dim_k\N\ge q\dim_k\N^{[q]}$ for every $q=p^r$.
\end{theorem}
	If $\overline I$ is defined by one discrete valuation and
$\ellR(\overline I/I)=1$, then we show the desired bound.

\section{Eggert's conjecture and unimodality}The book \cite{wat3} is our reference for unimodal  of Hilbert function and related topics such as the Lefschetz properties.
\subsection{Unimodality}
\begin{definition}	Let	$	A=\bigoplus_{n\geq 0} A_n	$	be a finite-dimensional positively graded algebra over a	field $k$,  and set	$	h_n=\dim_k A_n.	$	The Hilbert function of $A$ is called \emph{unimodal} if	there exists an integer $s\geq 0$ such that	\[	h_0\leq h_1\leq\cdots\leq h_s	\geq h_{s+1}\geq h_{s+2}\geq\cdots.	\]
\end{definition}

\begin{theorem}\label{thm:unimodal}	Let $A=k\oplus\bigoplus_{n>0}A_n$ be a finite-dimensional	positively graded commutative algebra over a perfect field $k$	of characteristic $p>0$. Let	$	\mathcal{N}=\bigoplus_{n>0}A_n$.	If the Hilbert function $(h_n)_{n\geq 1}$ is unimodal, then
${\dim_k \mathcal{N}\geq p\dim_k \mathcal{N}^{[p]}.}$
\end{theorem}

\begin{proof}	For each $n\geq 1$, let  	$q_n:=\dim_k\{a^p:a\in A_n\}.$	Since $k$ is perfect, the Frobenius map is semilinear with	respect to an automorphism of $k$. Moreover, it sends	$A_n$ into $A_{pn}$. Consequently,
$q_n\leq \min\{h_n,h_{pn}\}.$	Since Frobenius is additive in characteristic $p$ and the	images of distinct homogeneous components have distinct	degrees, we have	$\dim_k \mathcal{N}^{[p]}=\sum_{n\geq 1}q_n.$ We claim that	$$h_j\geq q_n	\qquad\text{whenever}n\leq j\leq pn.$$	Indeed, by unimodality of the Hilbert function,	$h_j\geq\min\{h_n,h_{pn}\}\geq q_n$	for every $j$ in this interval.
For each $n\geq 1$, consider the block of $p$ consecutive	integers
$$B_n:=\{p(n-1)+1,\ldots,pn\}.$$	Observe that	$p(n-1)+1\geq n,$	and hence
$B_n\subseteq\{n,n+1,\ldots,pn\}.$	It follows from the preceding claim that	$h_j\geq q_n$ for every  $j\in B_n.$	Since $B_n$ contains exactly $p$ integers, we obtain	$\sum_{j\in B_n}h_j\geq pq_n.$
Finally, the blocks $B_n$ are pairwise disjoint and partition	the set of positive integers. Therefore,	\[\begin{aligned}	\dim_k\mathcal{N}=\sum_{j\geq 1}h_j=\sum_{n\geq 1}\sum_{j\in B_n}h_j\geq \sum_{n\geq 1}pq_n=p\sum_{n\geq 1}q_n=p\dim_k \mathcal{N}^{[p]}.	\end{aligned}\]	This establishes the desired inequality.
\end{proof}
\begin{corollary}\label{thm:gradedgor}	Let $P=k[X,Y,Z]$ with its standard grading, and let $I\subseteq P$
be a homogeneous ideal such that $A=P/I$ is Artinian Gorenstein.
Then Eggert's conjecture holds for the maximal ideal of $A$ in every
positive characteristic.
\end{corollary}

\begin{proof}	The standard graded Artinian Gorenstein algebra $A$ has embedding dimension at most three. Stanley's theorem states that every such algebra has a unimodal Hilbert function; see \cite{Stanley}. This theorem has no characteristic-zero restriction. If necessary, extend $k$ to an algebraic closure to obtain an infinite field; the Hilbert function, Gorenstein property, and Frobenius ranks are preserved. Apply Theorem~\ref{thm:unimodal}.
\end{proof}
\iffalse
\begin{example}\label{ex:family}
Let $a\geq2$ and $b\geq2a+1$. Over a perfect field  $k$  of positive
characteristic, set
\[
A=k[x,y,z]/(x^a,y^b,z^2-xy^2),
\qquad \deg x=2,\quad\deg y=1,\quad\deg z=2.
\]
All three relations are homogeneous for these weights. The last relation has ordinary total degrees two and three, so this is not a standard homogeneous presentation with these generators.

Since $z^2-xy^2$ is monic in $z$, a basis is
\[
\{x^iy^jz^k:0\leq i<a,\ 0\leq j<b,\ k\in\{0,1\}\}.
\]
In particular, $A$ is finite-dimensional and local. Its maximal ideal
$R=(x,y,z)A$ has $\dim_k R=2ab-1$. Its weighted Hilbert series is
\[H_A(t)
	=\bigl(1+t^2+\cdots+t^{2a-2}\bigr)(1+t^2)
	\bigl(1+t+\cdots+t^{b-1}\bigr).
\]
Write the product of the first two factors as $P(t)=\sum_{i=0}^{2a}c_it^i$, where $c_i\geq0$, and set $c_i=0$ outside this range. If $H_A(t)=\sum h_nt^n$, then
\[
h_n-h_{n-1}=c_n-c_{n-b}.
\]
For $n<b$ this is nonnegative. For $n\geq b$, it is nonpositive because $b>2a$ implies $c_n=0$. Thus the weighted Hilbert function is unimodal. Theorem~\ref{thm:unimodal} proves
${\dimF R\geq p\dimF \mathcal{N}^{[p]}}$
for this family in every characteristic, including $2$, $3$, and arbitrarily large primes.
\end{example}
\fi
The following is the characteristic-$p$ case of the power-subspace
formulation considered by Bergman \cite{Bergman}.	\begin{proposition}\label{prop:equivalence}		Let $k$ be an algebraically closed field of characteristic $p>0$.		The following statements are equivalent:		\begin{enumerate}			\item Eggert's inequality holds for every finite-dimensional			commutative nilpotent $k$-algebra $\mathcal{N}$, that is,
$			\dim_k \mathcal{N}\geq p\dim_k \mathcal{N}^{[p]}.$			\item For every finite-dimensional commutative nilpotent			$k$-algebra $\mathcal{N}$ and every $k$-vector subspace $V\subseteq \mathcal{N}$			satisfying
$v^p\neq 0$ {for every }$0\neq v\in V,$			one has
$\dim_k \mathcal{N}\geq p\dim_k V.$		\end{enumerate}	\end{proposition}	\begin{proof}	
	\medskip		\noindent		\textbf{(1)$\Rightarrow$(2).}		Assume that Eggert's inequality holds for every finite-dimensional		commutative nilpotent $k$-algebra.		Let $V\subseteq \mathcal{N}$ be a $k$-vector subspace such that		$		v^p\neq 0$	 {for every }	$0\neq v\in V.		$		Consider the Frobenius map	$F:\mathcal{N}\longrightarrow \mathcal{N}	$ via $r\longmapsto \mathcal{N}^p.$
Since $\operatorname{char}(k)=p$, the map $k$ is additive.		Moreover, because $k$ is perfect, Frobenius is an automorphism		of $k$, and hence $k$ is semilinear with respect to this		automorphism.		The hypothesis on $V$ implies that the restriction		$F|_V:V\longrightarrow \mathcal{N}^{[p]}$		is injective. Therefore,
$\dim_k V=\dim_k F(V)\leq \dim_k \mathcal{N}^{[p]}.$		By Eggert's inequality, we consequently obtain
$\dim_k \mathcal{N}	\geq p\dim_k \mathcal{N}^{[p]}	\geq p\dim_k V.$		This proves (2).	

	\medskip		\noindent		\textbf{(2)$\Rightarrow$(1).}		Assume that (2) holds. Let $\mathcal{N}$ be a finite-dimensional		commutative nilpotent $k$-algebra, and consider the Frobenius map.		Since $k$ is additive and semilinear over the perfect field $k$,		its kernel is a $k$-vector subspace of $\mathcal{N}$.
 Choose a $k$-vector-space complement $V$ of $\ker F$ in $\mathcal{N}$.		Thus
$\mathcal{N}=\ker k\oplus V.$		In particular, the restriction
$F|_V:V\longrightarrow \mathcal{N}^{[p]}$	is injective.
We claim that this restriction is also surjective. Indeed,	let $r^p\in \mathcal{N}^{[p]}$. Write
$r=u+v,u\in\ker F$ and $ v\in V.$
Since Frobenius is additive, we have
$r^p=u^p+v^p=v^p.$
Thus every element of $\mathcal{N}^{[p]}$ belongs to $F(V)$, proving
the claim. Hence
$F(V)=\mathcal{N}^{[p]}$
and, by semilinearity,
$\dim_k V=\dim_k \mathcal{N}^{[p]}.$	Furthermore, injectivity of $F|_V$ implies that
$v^p\neq 0$ {for every }$0\neq v\in V.$ Therefore $V$ satisfies the hypothesis in (2). Applying (2),
we obtain
$\dim_k \mathcal{N}
\geq p\dim_k V
=p\dim_k \mathcal{N}^{[p]},$
as desired.
	\end{proof}

\begin{proposition}\label{prop:units}	Let $K=\mathbb F_{p^f}$ be a finite field of characteristic $p>0$,	and let $\mathcal{N}$ be a finite-dimensional commutative associative	nilpotent $k$-algebra. Set	$	A=K\oplus \mathcal{N}	$ and $G=1+\mathcal{N}\subseteq A^\times.	$
	For each $i\geq 0$, let	$q_i=\dim_k \mathcal{N}^{(p^i)}	$ 	$q_0=\dim_k \mathcal{N}.$
Then, for every $i\geq 0$,	\[	G^{p^i}=1+\mathcal{N}^{(p^i)}	\quad\text{and}\quad	\log_p|G^{p^i}|=kq_i.	\]	Moreover, if $d(G)$ denotes the minimum number of generators	of the finite abelian $p$-group $G$, then	$	d(G)=k(q_0-q_1).	$
	In particular,
$\dim_k \mathcal{N}\geq p\dim_k \mathcal{N}^{[p]}$
	is equivalent to
$d(G)\geq \frac{p-1}{p}\log_p|G|.$
\end{proposition}

\begin{proof}
	Since $\mathcal{N}$ is nilpotent, every element $1+n$, with $n\in \mathcal{N}$,
	is invertible in $A$. Thus $G=1+\mathcal{N}$ is a subgroup of
	$A^\times$. Since $\mathcal{N}$ is commutative, so is $G$.

	For every $n\in \mathcal{N}$ and every $i\geq 0$, the binomial theorem
	and the fact that $\operatorname{char}(K)=p$ yield
	$
	(1+n)^{p^i}=1+\mathcal{N}^{p^i}.
	$
	Because $\mathcal{N}$ is nilpotent, every element of $G$ has order a
	power of $p$. Also, $G$ is finite, since $\mathcal{N}$ is finite-dimensional
	over the finite field $k$. Hence $G$ is a finite abelian
	$p$-group.
We first prove that
	$
	G^{p^i}=1+\mathcal{N}^{(p^i)}.
	$
	Indeed, by the preceding identity,
	\[
	\begin{aligned}
		G^{p^i}
		&=\{g^{p^i}:g\in G\}=\{(1+n)^{p^i}:n\in \mathcal{N}\}\\
		&=\{1+\mathcal{N}^{p^i}:n\in \mathcal{N}\}=1+\mathcal{N}^{(p^i)}.
	\end{aligned}
	\]
	Since $\mathcal{N}^{(p^i)}$ is a $k$-vector space of dimension $q_i$,
	and $|K|=p^f$, we obtain
	\[
	|G^{p^i}|
	=|\mathcal{N}^{(p^i)}|
	=|K|^{q_i}
	=p^{fq_i}.
	\]
	Consequently,
	$
	\log_p|G^{p^i}|=kq_i.
	$	We next comlete the minimum number of generators of $G$.
	For a finite abelian $p$-group, one has
	$
	d(G)=\dim_{\mathbb F_p}(G/G^p).
	$
	In particular,
	\[
	\begin{aligned}
		d(G)=\log_p|G/G^p|=\log_p|G|-\log_p|G^p|=kq_0-fq_1=k(q_0-q_1).
	\end{aligned}
	\]
	Finally, Eggert's inequality is precisely
$q_0\geq pq_1.$
	This is equivalent to
$q_0-q_1\geq \frac{p-1}{p}q_0.$
Multiplying by $k$ and using
\[d(G)=k(q_0-q_1)
\quad\text{and}\quad	\log_p|G|=kq_0,	\]	we conclude that Eggert's inequality is equivalent to
$d(G)\geq \frac{p-1}{p}\log_p|G|.$
\end{proof} 
Let $A=\bigoplus_{i\geq0}A_i$ be a standard graded Artinian algebra with $A_0=k$. It has the weak Lefschetz property if there exists $\ell\in A_1$ such that
$\times\ell:A_i\longrightarrow A_{i+1}$
has maximal rank for every $i$. It has the strong Lefschetz property if some $\ell\in A_1$ makes all maps
$\times\ell^j:A_i\longrightarrow A_{i+j}$
have maximal rank. See the survey \cite{MN}.

\begin{proposition}\label{prop:wlp}	For standard graded Artinian algebras over a perfect field of	positive characteristic,	\[	\SLP\ \Longrightarrow\ \WLP\ \Longrightarrow\	\text{unimodal Hilbert function}\ \Longrightarrow\	\text{Eggert's inequality for }\mathfrak m_A.	\]
\end{proposition}

\begin{proof}
The first implication is immediate from the definitions. Suppose that
$A$ has the weak Lefschetz property, with Lefschetz element $\ell$, and
let $h_i=\dim_k A_i$. If $h_i>h_{i+1}$ for some $i$, maximal rank gives
$A_{i+1}=\ell A_i$. Since $A$ is standard graded,
$A_{i+2}=A_1A_{i+1}=A_1\ell A_i=\ell A_{i+1}.$
Induction gives $A_{j+1}=\ell A_j$ for every $j\geq i$, so that
$h_{j+1}\leq h_j$ for every such $j$. Hence, once the Hilbert function
strictly decreases, it cannot increase again. This proves unimodality.
The last implication is Theorem~\ref{thm:unimodal}.
\end{proof}

Let $(A,\mathfrak n,k)$ be an Artinian local ring. The
\emph{radical} filtration of $A$ is the descending filtration
\[
A=\mathfrak n^0\supseteq\mathfrak n
\supseteq\mathfrak n^2\supseteq\cdots
\supseteq\mathfrak n^N=0,
\]
where $N$ is sufficiently large.
The associated graded ring is
\(
\operatorname{gr}_{\mathfrak n}(A)
=\bigoplus_{i\geq0}\mathfrak n^i/\mathfrak n^{i+1}.
\)
We write
\( 
h_i(A)=\dim_k(\mathfrak n^i/\mathfrak n^{i+1})
\)
for the Hilbert function of this filtration. In particular,
\(
\ell_A(A)
=\sum_{i\geq0}h_i(A).
\)

\begin{theorem}\label{thm:balancedfiltered}	Let $(A,\mathfrak n,k)$ be an Artinian local algebra over a perfect field	of characteristic $p>0$, with radical Hilbert function	$h_i=\dim_k(\mathfrak n^i/\mathfrak n^{i+1})$ and socle degree $s$.	Assume that	$$(+):\quad h_i\leq h_j\quad\text{whenever }1\leq i\leq j\leq s-i.$$	Then	$q\dim_k\mathfrak n^{[q]}\leq\dim_k A-1 $ for every $q=p^r$, $r\geq1$.	In particular this holds if the radical Hilbert function is symmetric	and unimodal.
\end{theorem}

\begin{proof}
Let $e:=\dim_k A$, 	$\alpha:=\dim_k\mathfrak n^{[q]},$	and write	$s=qu+v, 0\leq v<q,$	
where $0\leq v<q$.
The cases $A=k$ and $s<q$ are immediate. Thus we may	assume $u\geq1$.	Since $F^r(\mathfrak n^j)\subseteq\mathfrak n^{qj}$,	Frobenius induces a surjective semilinear map	$\mathfrak n/\mathfrak n^j	\longrightarrow	\mathfrak n^{[q]}/
\big(\mathfrak n^{[q]}\cap\mathfrak n^{qj}\big).$
The surjectivity of the induced Frobenius map gives
$\dim_k\frac{\mathfrak n^{[q]}}	{\mathfrak n^{[q]}\cap\mathfrak n^{qj}}	\leq	\dim_k(\mathfrak n/\mathfrak n^j).$	Using the short exact sequence	\[
0\longrightarrow	\mathfrak n^{[q]}\cap\mathfrak n^{qj}	\longrightarrow \mathfrak n^{[q]}	\longrightarrow	\frac{\mathfrak n^{[q]}}	{\mathfrak n^{[q]}\cap\mathfrak n^{qj}}	\longrightarrow0,	\]	we obtain	\[	\begin{aligned}
\alpha
	&=\dim_k\mathfrak n^{[q]} \leq
	\dim_k(\mathfrak n/\mathfrak n^j)
	+\dim_k(\mathfrak n^{[q]}\cap\mathfrak n^{qj}) \leq
	\dim_k(\mathfrak n/\mathfrak n^j)
	+\dim_k\mathfrak n^{qj}.
	\end{aligned}
	\]
Finally, the short exact sequences	\[	0\longrightarrow\mathfrak n^{i+1}/\mathfrak n^j	\longrightarrow	\mathfrak n^i/\mathfrak n^j	\longrightarrow	\mathfrak n^i/\mathfrak n^{i+1}	\longrightarrow0	\]	for $1\leq i<j$, and	\[	0\longrightarrow	\mathfrak n^{i+1}	\longrightarrow\mathfrak n^i\longrightarrow	\mathfrak n^i/\mathfrak n^{i+1}	\longrightarrow0	\]	for $i\geq qj$, yield	$\dim_k(\mathfrak n/\mathfrak n^j)	=\sum_{i=1}^{j-1}h_i$ and $\dim_k\mathfrak n^{qj}	=\sum_{i=qj}^s h_i.$
Thus
$\alpha\leq	\sum_{i=1}^{j-1}h_i+	\sum_{i=qj}^s h_i.$
Hence, by considering the quotient	$\mathfrak n/\mathfrak n^j$, we obtain	$$\alpha	 \leq\dim_k(\mathfrak n/\mathfrak n^j)+\dim_k\mathfrak n^{qj} =		\sum_{i=1}^{j-1}h_i+\sum_{i=qj}^s h_i \quad(\dagger)$$	Here we used the radical filtration	$A=\mathfrak n^0\supseteq\mathfrak n	\supseteq\mathfrak n^2\supseteq\cdots	\supseteq\mathfrak n^{s+1}=0$	and the equality	$e-1=\sum_{i=1}^s h_i.$	We also record two consequences of condition $(+)$. Taking
$j=s-i$ in that condition gives
\[h_i\leq h_{s-i}
\qquad (1\leq i\leq s/2).
\tag{$\ddagger$}
\]	Moreover, whenever $s\geq2u$, condition $(+)$ yields	\[	h_i\leq h_u\quad(1\leq i\leq u),	\qquad	h_j\geq h_u\quad(u\leq j\leq s-u).	\]

\medskip
\noindent\textbf{Case 1.} Suppose that $v>0$.	
Taking $j=u+1$ in $(\dagger)$, and noting that	$q(u+1)>qu+v=s$, we obtain	 $\alpha\leq P:=\sum_{i=1}^u h_i.$	Since $s=qu+v\geq2u+1$, the first and last $u$ indices	in $\{1,\ldots,s-1\}$ are disjoint. By $(\ddagger)$,	$\sum_{i=s-u}^{s-1}h_i	=\sum_{i=1}^u h_{s-i}	\geq\sum_{i=1}^u h_i=P.$	The intervening indices are $u+1,\ldots,s-u-1$,	and their number is $s-1-2u$. Since each corresponding	Hilbert function value is at least $h_u$, we have	$\sum_{i=u+1}^{s-u-1}h_i	\geq(s-1-2u)h_u.$	On the other hand, condition $(+)$ gives	$P=\sum_{i=1}^u h_i\leq uh_u.$	Consequently,	$$\sum_{i=u+1}^{s-u-1}h_i	 \geq(s-1-2u)h_u\\		 \geq(q-2)uh_u \geq(q-2)P,$$	where we used	$s-1-2u=(q-2)u+v-1\geq(q-2)u.$	Combining these estimates, we obtain	$$	 \dim_k A-1 =e-1	 =\sum_{i=1}^s h_i \geq P+(q-2)P+P+h_s =qP+h_s \geq q\alpha=q\dim_k\mathfrak n^{[q]}.$$
	
	\medskip
	\noindent\textbf{Case 2.} Suppose that $v=0$, so that
$s=qu$.	
Taking $j=u$ and $j=u+1$, respectively, in	$(\dagger)$, we obtain	\[	\alpha\leq P+h_s	\qquad\text{and}\qquad	\alpha\leq P+h_u,	\]	where	$	P:=\sum_{i=1}^{u-1}h_i.	$ Thus	$\alpha\leq P+\min\{h_s,h_u\}.$
Since $s=qu\geq2u$, the first and last $u-1$ indices	in $\{1,\ldots,s-1\}$ are disjoint. By $(\ddagger)$,	\[	\sum_{i=s-u+1}^{s-1}h_i	=\sum_{i=1}^{u-1}h_{s-i}	\geq\sum_{i=1}^{u-1}h_i=P.	\]	The intervening indices are $u,u+1,\ldots,s-u$,	and their number is $s-2u+1$. Each corresponding	Hilbert function value is at least $h_u$. Hence	$\sum_{i=u}^{s-u}h_i\geq(s-2u+1)h_u.$ Also, condition $(+)$ gives	$P\leq(u-1)h_u.$	We therefore obtain	$$e-1
=\sum_{i=1}^s h_i
\geq P+(s-2u+1)h_u+P+h_s 
=2P+(s-2u+1)h_u+h_s.	$$
Subtracting $qP$ and using $s=qu$, we get	\[
\begin{aligned}		e-1-qP		&\geq h_s+(s-2u+1)h_u-(q-2)P\\		&\geq h_s+\big((q-2)u+1\big)h_u		-(q-2)(u-1)h_u\\		&=h_s+(q-1)h_u\\		&\geq q\min\{h_s,h_u\}.	\end{aligned}	\]	It follows that	\[	e-1\geq qP+q\min\{h_s,h_u\}	\geq q\alpha.	\]	This proves the desired inequality. The argument in	this case also applies when $u=1$, with the convention	that an empty sum is zero.
\end{proof}

For an Artinian local $k$-algebra $(A,\n,k)$ and $q=p^r$, define its
Eggert defect by
$\Delta_q(A)=q(\dim_k A^{[q]}-1)-(\dim_k A-1).$

\begin{proposition}\label{prop:socle}	Suppose $A$ is a counterexample of minimal length, either among all	Artinian local $k$-algebras or among those of embedding dimension	at most a fixed integer. Then	\begin{enumerate}		\item $\Soc(A)=(0:_A\n)\subseteq A^{[q]}$;		\item $1\leq \Delta_q(A)\leq q-1$;		\item $q\dim_k(J\cap A^{[q]})\geq\len_A(J)+\Delta_q(A)$ for every nonzero proper ideal $J\subset A$.
\end{enumerate}
\end{proposition}

\begin{proof}
Let $J$ be a proper ideal of $A$. The natural surjection
$A\to A/J$ induces a surjective homomorphism
$A^{[q]}\to (A/J)^{[q]}.$
Its kernel is $J\cap A^{[q]}$. Thus we have a short exact
sequence of $k$-vector spaces
\[0\longrightarrow J\cap A^{[q]}
\longrightarrow A^{[q]}
\longrightarrow (A/J)^{[q]}
\longrightarrow 0.
\]
Consequently,
$\dim_k(A/J)^{[q]}
=\dim_k A^{[q]}-\dim_k(J\cap A^{[q]}).$
Since $\dim_k(A/J)=\dim_k A-\len_A(J)$, it follows that
$$\Delta_q(A/J)
=\Delta_q(A)+\len_A(J)
-q\dim_k(J\cap A^{[q]})\quad
(\ast)
$$
	
Now suppose that $J\ne0$. By the minimality of $A$ as a
counterexample, we have $\Delta_q(A/J)\leq0$. (The class of
Artinian local rings of embedding dimension bounded by the
given integer is closed under taking quotients.) Hence, by
$(*)$,
we have $\geq \len_A(J)+\Delta_q(A),$
which proves (3).
We next show that $\Soc(A)\subseteq A^{[q]}$. Suppose otherwise,
$u\in\Soc(A)\setminus A^{[q]}.$	Then $J=ku$ is a one-dimensional ideal of $A$. Since	$J\cap A^{[q]}=0$, applying (3) gives	$0\geq 1+\Delta_q(A),$ contrary to the fact that $A$ is a counterexample, so that	$\Delta_q(A)>0$. This proves (1).		Finally, choose a one-dimensional socle ideal $J\subseteq A$.	By (1), we have $J\subseteq A^{[q]}$, and therefore	$\len_A(J)=\dim_k(J\cap A^{[q]})=1.	$	Applying (3) once more yields	$	q\geq 1+\Delta_q(A),$	or equivalently $\Delta_q(A)\leq q-1$. Together with	$\Delta_q(A)\geq1$, this proves (2).
\end{proof} 

\begin{corollary}\label{cor:p2}
In characteristic two, the Eggert conjecture for $q=2$ (also with
any fixed upper bound on embedding dimension) is equivalent to the
nonexistence of an Artinian local $k$-algebra in the given class with
$\Soc(A)\subseteq A^{[2]}$ and $ \dim_k A=2\dim_k A^{[2]}-2.$
\end{corollary}

\begin{proof}	Such a ring has defect one, so is a counterexample. Conversely, if	a counterexample exists, take one of minimal length and apply	Proposition~\ref{prop:socle}.
\end{proof}
 In {Corollary} \ref{cor:eggert}, see below, we prove Eggert's formula in characteristic two. So, we have:
\begin{corollary}
There is no   Artinian local $k$-algebra of characteristic two in the given class with
$\Soc(A)\subseteq A^{[2]}$ and $ \dim_k A=2\dim_k A^{[2]}-2.$
\end{corollary}

\subsection{Monomial algebras}
\begin{proposition}\label{prop:monomial}
Let $I\subseteq k[x_1,\ldots,x_e]$ be a monomial ideal primary to
$\mathfrak n=(x_1,\ldots,x_e)$. Then Eggert's conjecture holds for
$\mathfrak n/I$, in any number of variables.
\end{proposition}

\begin{proof}	Write	$A=k[x_1,\ldots,x_e]/I, \mathcal{N}:=\mathfrak n/I,	$	where $\mathfrak n=(x_1,\ldots,x_e)$, and let	$\mathcal D	=\{\alpha\in\mathbb N^e:x^\alpha\notin I\}	$	be the set of exponent vectors of standard monomials.	Since $I$ is $\mathfrak n$-primary, $\mathcal D$ is finite.	Moreover, $\mathcal D$ contains $0$ and is downward closed:	if $\alpha\in\mathcal D$ and	$0\leq\gamma_i\leq\alpha_i$ for every $i$, then	$\gamma\in\mathcal D$.
The residue classes of the standard monomials form a	$k$-basis of $A$. Hence	$	\dim_k \mathcal{N}=|\mathcal D|-1.	$
Let $\mathcal Q=\{\beta\in\mathbb N^e:p\beta\in\mathcal D\}.$	Since $k$ is perfect, the nonzero monomials occurring in	the Frobenius image $\mathcal{N}^{[p]}$ are precisely those	corresponding to the exponent vectors in	$p\mathcal Q\setminus\{0\}$. Consequently,	$\dim_k \mathcal{N}^{[p]}=|\mathcal Q|-1.$
We construct an injective map	$$\Phi:	(\mathcal Q\setminus\{0\})\times\{0,\ldots,p-1\}	\longrightarrow\mathcal D\setminus\{0\}.$$	For $\beta=(\beta_1,\ldots,\beta_e)\in	\mathcal Q\setminus\{0\}$, let	$i(\beta)=\min\{i:\beta_i>0\},$	and denote by $e_i$ the $i$-th standard unit vector	of $\mathbb N^e$. Define	$\Phi(\beta,j)=p\beta-je_{i(\beta)}$ for any $ 0\leq j\leq p-1.$	We first verify that $\Phi$ is well defined. Since	$\beta\in\mathcal Q$, we have $p\beta\in\mathcal D$.	Furthermore, $\beta_{i(\beta)}\geq1$, and therefore
$p\beta_{i(\beta)}-j\geq p-(p-1)=1.$	Thus $\Phi(\beta,j)$ has nonnegative coordinates and	is nonzero. Moreover,	\[0\leq\Phi(\beta,j)_r\leq p\beta_r	\qquad\text{for every }r.	\]	The downward-closed property of $\mathcal D$ now gives	$	Phi(\beta,j)\in\mathcal D\setminus\{0\}.$	We next prove that $\Phi$ is injective. Suppose	$\Phi(\beta,j)=\Phi(\gamma,h)=:\alpha.$	By construction, all coordinates of $\alpha$ preceding	the $i(\beta)$-th coordinate are zero, whereas	$\alpha_{i(\beta)}	=p\beta_{i(\beta)}-j\geq1.$	Consequently,	$i(\beta)=\min\{r:\alpha_r>0\}.	$	The same argument applied to $(\gamma,h)$ shows that	$i(\gamma)=\min\{r:\alpha_r>0\}.$	Hence $i(\beta)=i(\gamma)=:i$.	Comparing the $i$-th coordinates, we obtain	$	\alpha_i=p\beta_i-j=p\gamma_i-h.$	Since $0\leq j,h\leq p-1$, reduction modulo $p$	gives	$j\equiv h\pmod p,$	and thus $j=h$. Finally, from
$\alpha=p\beta-je_i=p\gamma-je_i$	we get $\beta=\gamma$. This proves the injectivity	of $\Phi$.	Taking cardinalities, we conclude that	\[	p(|\mathcal Q|-1)	=	|(\mathcal Q\setminus\{0\})\times\{0,\ldots,p-1\}|	\leq|\mathcal D|-1.	\]	Using the preceding dimension formulas, this becomes	$p\dim_k \mathcal{N}^{[p]}\leq\dim_k \mathcal{N},	$	which is precisely Eggert's inequality.
\end{proof}

We now present another approach to monomial algebras.
Fix $q=p^r$, and let $S=k[X_1,\ldots,X_n]$ and
$T=k[X_1^q,\ldots,X_n^q]$. Let $I$ be an ideal with
$\sqrt I=(X_1,\ldots,X_n)$. Then $A=S/I$ is Artinian local, and
$A^{[q]}\cong T/(I\cap T)$ by perfection of $k$. Fix a monomial order
on $S$ and restrict it to $T$. We write $\ini_S$ and $\ini_T$ for the
initial ideals in the respective rings.

\begin{proposition}\label{thm:groebner}	If $\ini_T(I\cap T)=\ini_S(I)\cap T,$
	then $A$ satisfies Eggert's inequality for $q$.
\end{proposition}

\begin{proof}
Let $L=\ini_S(I)$. The standard monomial bases give	$\dim_k A=\dim_k S/L$ and, by the assumption,	$\dim_k A^{[q]}=\dim_k(T/(L\cap T))=\dim_k(S/L)^{[q]}$.	Thus it is enough to prove the assertion for a monomial ideal.	For every nonconstant standard monomial $X^{q\alpha}$, choose an	index $j$ with $\alpha_j>0$, and associate to it the $q$ monomials	$\{	X^{q\alpha},\ X^{q\alpha-e_j},\ \dots,\ X^{q\alpha-(q-1)e_j}	\}$.	All are nonconstant standard monomials, being divisors of	$X^{q\alpha}$. These families are pairwise disjoint: reducing exponent	vectors modulo $q$ either gives zero (the original monomial), or	uniquely identifies the index $j$ and the positive amount subtracted,	from which one recovers the original vector $q\alpha$. This proves	$\dim_k S/L-1\geq q(\dim_k(S/L)^{[q]}-1)$.
\end{proof}

\begin{corollary}\label{cor:multigrading}	If $I$ is homogeneous for the multigrading	$\deg X_i=e_i\in(\mathbb Z/q\mathbb Z)^n$, then $	\ini_T(I\cap T)=\ini_S(I)\cap T$	holds for every monomial order. In particular, this applies if $I$	is generated by elements of the form $X^\beta f^q$  with $f\in S$.
\end{corollary}

\begin{proof}
The inclusion $	\ini_T(I\cap T)\subseteq\ini_S(I)\cap T,$ always holds.	A monomial $u\in\ini_S(I)\cap T$ is the leading monomial of an element 	$f\in I$, after multiplication by a suitable monomial if necessary.	The homogeneous component of $k$ of multidegree zero belongs to	$I\cap T$ and still has leading monomial $u$. This proves the reverse	inclusion. The stated generators are homogeneous for this multigrading.
\end{proof}

\section{Eggert's conjecture for (nearly) Gorenstein algebras}
Recall that ``$\mathcal{N}$ is Gorenstein'' means that $A$ is Gorenstein, equivalently $\dimF\Soc(A)=1$. Similarly, ``nearly Gorenstein'' means
\[
\m\subseteq\tr_A(\omega_A),\qquad
\omega_A=\operatorname{Hom}_k(A,k),\qquad
\tr_A(\omega_A)=\sum_{\phi\in\operatorname{Hom}_A(\omega_A,A)}\phi(\omega_A).
\]
This is the usual canonical-trace definition; see \cite{HHS}.
 We consider the Frobenius map
$\Fr:A\longrightarrow A$,
and set
$J:=\ker\Fr, I:=\Ann_A(J).$	Since Frobenius is additive in characteristic $p$, and is semilinear with respect to the automorphism $c\mapsto c^p$ of $k$, its kernel $J$ is an ideal. Assuming $J\ne0$, it is a proper ideal, since no unit can have zero $p$-th power. Thus $J\subseteq\mathfrak m$, and consequently	\[	I=\Ann_A(J)\supseteq\Ann_A(\mathfrak m)=\Soc(A).	\]

\begin{lemma}\label{lem:ann}	For every $u\in I$, one has $u^p\in\Soc(A)$. In particular,		$I^{[p]}\subseteq\Soc(A)\cap A^{[p]}.$
\end{lemma}	

\begin{proof}	Fix $u\in I$ and $a\in\mathfrak m$. Since $a$ is nilpotent, there exists a least positive integer $t$ such that	$a^tu^p=0.$		We claim that $t=1$. Suppose, to the contrary, that $t\ge2$, and let		$s=\left\lceil\frac{t}{p}\right\rceil.$		Then $1\le s<t$ and $sp\ge t$. It follows that		$(a^su)^p=a^{sp}u^p=0,$		so $a^su\in J$. Since $u\in I=\Ann_A(J)$, we obtain		$a^su^2=0.$		Multiplying this equality by $u^{p-2}$, we get	$a^su^p=0,$	contradicting the minimality of $t$. Hence $t=1$, and therefore	$au^p=0.$	Since $a\in\mathfrak m$ was arbitrary, we conclude that	$\mathfrak m u^p=0.$	Thus $u^p\in\Soc(A)$, as desired.	
\end{proof}	

\begin{proposition}\label{thm:gor}	
Suppose that $A=k\oplus \mathcal{N}\ne k$ is an Artinian Gorenstein local $k$-algebra. Set	$\ell:=\dim_k A=d+1,	r:=\dim_k A^{[p]}=q+1,$		and		$\varepsilon:=\dim_k\bigl(\Soc(A)\cap A^{[p]}\bigr)\in\{0,1\}.$		Then
$\ell\ge 2r-\varepsilon,$ and			$d\ge 2q+1-\varepsilon\ge 2q.$		
\end{proposition}

\begin{proof}		Since $k$ is perfect, the Frobenius map
is semilinear with respect to the field automorphism
$\sigma:k\to k,\ c\mapsto c^p$. Its kernel is $J$, and its image is $A^{[p]}$. Thus we have an exact sequence of additive groups
$0\to J
\to A
\xrightarrow{\Fr} A^{[p]}
\to0.$
Since $\sigma$ is an automorphism, the usual rank-nullity formula for semilinear maps gives
$\dim_k A=\dim_k J+\dim_k A^{[p]}.$
In particular,
$\dim_k J=\ell-r.$ We first show that $\dim_k I=r$. This follows from Gorenstein duality. Indeed, since $A$ is Artinian Gorenstein, its socle is one-dimensional over $F$. Choose an $k$-linear functional
$\lambda:A\longrightarrow k$
whose restriction to $\Soc(A)$ is nonzero. The bilinear form
$A\times A\longrightarrow k, 
(x,y)\longmapsto\lambda(xy)$
is nondegenerate. To see this, let $0\ne x\in A$. The ideal $Ax$ is nonzero, and every nonzero ideal of an Artinian local ring meets its socle nontrivially. Hence there exists $a\in A$ such that
$0\ne ax\in\Soc(A).$
It follows that $\lambda(ax)\ne0$, proving nondegeneracy.
For an ideal $J$ of $A$, define its orthogonal complement by
\[
J^\perp:=\{x\in A:\lambda(xj)=0
\text{ for every }j\in J\}.
\]
We claim that
$J^\perp=\Ann_A(J)=I.$
The inclusion $\Ann_A(J)\subseteq J^\perp$ is immediate. Conversely, suppose that $x\in J^\perp$. Then $\lambda(xJ)=0$. If $xJ\ne0$, the ideal $xJ$ meets the socle nontrivially. This contradicts the fact that $\lambda$ is nonzero on the one-dimensional socle. Thus $xJ=0$, proving the claim.
Since the bilinear form is nondegenerate, the orthogonal-complement formula gives
\[
\dim_k I=\dim_k J^\perp
=\ell-\dim_k J
=\ell-(\ell-r)=r.
\]

We now restrict Frobenius to $I$. Since $I$ is an ideal, its Frobenius image is $I^{[p]}$, and the kernel of this restriction is $I\cap J$. We therefore have the exact sequence
$0\to I\cap J
\to I
\xrightarrow{\Fr} I^{[p]}
\to0.$
As above, perfection of $F$ gives the corresponding dimension formula
$\dim_k I
=\dim_k(I\cap J)+\dim_k I^{[p]}.$
By Lemma~\ref{lem:ann},
$I^{[p]}\subseteq\Soc(A)\cap A^{[p]}.$
Consequently,
$\dim_k I^{[p]}\leq\varepsilon.$
Combining this with $I\cap J\subseteq J$, we obtain
\[
\begin{aligned}
	r
=\dim_k I =\dim_k(I\cap J)+\dim_k I^{[p]}\leq\dim_k J+\varepsilon =\ell-r+\varepsilon.
\end{aligned}
\]
It follows that
$\ell\geq2r-\varepsilon.$	\end{proof}
\iffalse
\begin{remark}\label{rem:odd}		For $p\ge3$, the same argument gives the stronger conclusion	$I\subseteq J.$	Indeed, let $u\in I$. By Lemma~\ref{lem:ann}, we have	$u^p\in\Soc(A).$		Since $A$ is Artinian local, $\Soc(A)\subseteq\mathfrak m$, and hence
$(u^p)^2=0.	$		Thus		$(u^2)^p=u^{2p}=0,$		so $u^2\in J$. As $u\in I=\Ann_A(J)$, we get		$u^3=0.
$		Since $p\ge3$, it follows that $u^p=0$, and therefore $u\in J$. This proves $I\subseteq J$.	Using $\dim_k I=r$ and $\dim_k J=L-r$, we conclude that		$r\le L-r,$		so
${L\ge2r, d\ge2q+1.}$
	\end{remark}
\fi

\begin{corollary}\label{prop:teter}	Let $k$ have characteristic $2$, let $(B,\mathfrak n,k)\ne k$ be an Artinian Gorenstein $k$-algebra. Let
$	H=\Soc(B)$, $A=B/H$ and 		$\mathfrak m=\mathfrak n/H.$ Then $A$ is nearly Gorenstein and		$\dim_k\mathfrak m\geq	2\dim_k\mathfrak m^{[2]}.$
\end{corollary}
\begin{proof}	We first prove that $A$ is nearly Gorenstein. Since $B$ is Artinian Gorenstein, its canonical module is isomorphic to $B$. Consequently, the canonical module of the quotient $A=B/H$ is $\omega_A\cong \Hom_B(A,B)\cong \Ann_B(H).$	We claim that		$\Ann_B(H)=\mathfrak n.$	Indeed, since $H=\Soc(B)$, we have		$\mathfrak nH=0,$	and hence $\mathfrak n\subseteq\Ann_B(H)$. On the other hand, $H\ne0$, and every element outside $\mathfrak n$ is a unit. A unit cannot annihilate the nonzero ideal $H$. Thus	$\Ann_B(H)=\mathfrak n.$ It follows that		$\omega_A\cong\mathfrak n$		as $A$-modules. Notice that $H\mathfrak n=0$, so the $B$-module structure on $\mathfrak n$ factors through $A=B/H$.
Now the natural projection		$\pi:\mathfrak n\longrightarrow\mathfrak n/H=\mathfrak m$		is $A$-linear and surjective. Since the trace of a module $M$ is the sum of the images of all homomorphisms $M\to A$, we obtain		$\mathfrak m\subseteq\tr_A(\omega_A).$		Thus $A$ is nearly Gorenstein.	We next prove the numerical inequality. Set		
\[	\ell:=\dim_k B,\qquad r:=\dim_k B^{[2]},\qquad	\varepsilon:=\dim_k(H\cap B^{[2]}).	\]	
Since $B$ is Artinian Gorenstein, its socle $H$ is one-dimensional over $k$. Hence		$\varepsilon\in\{0,1\}.$ Let $\rho:B\to A=B/H$ be the quotient map. Since Frobenius commutes with ring homomorphisms, we have
$A^{[2]}=\rho(B^{[2]})=\frac{B^{[2]}+H}{H}=\frac{B^{[2]}}{B^{[2]}\cap H}.$		Therefore, by the dimension formula,	\[\dim_k A^{[2]}=\dim_k B^{[2]}-\dim_k(B^{[2]}\cap H)		=r-\varepsilon.	\]	
Moreover, since $B=k\oplus\mathfrak n$ and $k$ is perfect,	$B^{[2]}=k\oplus\mathfrak n^{[2]}.$ Similarly,		$A^{[2]}=k\oplus\mathfrak m^{[2]}.$	Thus
$\dim_k A=\ell-1,		\dim_k\mathfrak m=\ell-2,$	and	$\dim_k\mathfrak m^{[2]}		=\dim_k A^{[2]}-1		=r-\varepsilon-1.$	Applying Theorem~\ref{thm:gor} to $B$, we obtain		$\ell\geq2r-\varepsilon.$		Consequently,
\[		\begin{aligned}		\dim_k\mathfrak m	-2\dim_k\mathfrak m^{[2]}
=(\ell-2)-2(r-\varepsilon-1)
=\ell-2r+2\varepsilon\geq\varepsilon\geq0.		\end{aligned}		\]
This proves the desired inequality.
Finally, if $A=k$, then $\mathfrak m=0$, and the assertion is immediate. In fact, the same calculation already covers this case.	\end{proof}

\begin{proposition}\label{prop:fibre}		Let $A_1,\ldots,A_t$ be nonfield Artinian Gorenstein $k$-algebras with residue field $k$, and maximal ideals	$\mathfrak m_1,\ldots,\mathfrak m_t$. Then $A=A_1\times_k\cdots\times_k A_t=k\oplus\mathfrak m_1\oplus\cdots\oplus\mathfrak m_t$		is nearly Gorenstein. 	\end{proposition}	\begin{proof}		The case $t=1$ is immediate. Assume henceforth that $t\geq2$.
Let
$D:=\Hom_k(A,k),$
		which is a canonical module of $A$. Let
$e:A\longrightarrow k$
be the residue functional, namely the natural projection onto the residue field $k$.
For each $i$, the natural projection	$\pi_i:A\longrightarrow A_i$		induces an embedding		\[D_i=\Hom_k(A_i,k)\longrightarrow D,		\qquad		\varphi\longmapsto\varphi\circ\pi_i.\]		We identify $D_i$ with its image in $D$.	Since	$A=k\oplus\mathfrak m_1\oplus\cdots\oplus\mathfrak m_t$		as an $k$-vector space, dualizing gives		$D=ke\oplus\mathfrak m_1^*		\oplus\cdots\oplus\mathfrak m_t^*.$		On the other hand, $D_i=ke\oplus\mathfrak m_i^*.$		Consequently,		$D=\sum_{i=1}^tD_i$		and, for every $i$,		$D_i\cap\sum_{j\ne i}D_j=ke.$
Since $A_i$ is Artinian Gorenstein, its canonical module	$D_i=\Hom_k(A_i,k)$		is isomorphic to $A_i$ as an $A_i$-module. Choose an $A_i$-linear isomorphism		$\theta_i:D_i\xrightarrow{\ \cong\ }A_i.$		The element $e\in D_i$ is annihilated by $\mathfrak m_i$, because	$(xe)(a)=e(xa)=0$	for $x\in\mathfrak m_i,\ a\in A_i$.	Moreover, $e\ne0$. Thus $e$ generates the one-dimensional socle of $D_i$. Since $\theta_i$ is an isomorphism, we conclude that	$\theta_i(e)\in\Soc(A_i)$	is nonzero and generates $\Soc(A_i)$. In particular,		$\mathfrak m_i\theta_i(e)=0.$
We claim that
$\mathfrak m_i\subseteq\tr_A(D)$
{for every }i.
Fix such an $i$ and $x\in\mathfrak m_i$. Define an $k$-linear map	$\varphi_{i,x}:D\longrightarrow A$
as follows. For $d\in D_j$, define
\[\varphi_{i,x}(d)=		\begin{cases}			x\theta_i(d),&j=i,\\			0,&j\ne i.		\end{cases}\]		We must verify that this definition is well defined.
Indeed, the only nontrivial intersections among the subspaces $D_j$ are their common subspace $Fe$. On this subspace, the two possible definitions agree, because
$x\theta_i(e)=0.$
Therefore $\varphi_{i,x}$ is well defined.
	We next verify that it is $A$-linear. Write
$a=c+x_1+\cdots+x_t$ with
	$c\in k,  x_j\in\mathfrak m_j$.
If $d\in D_i$, then the action of $a$ on $D_i$ is the action of $c+x_i\in A_i$. Hence, using the $A_i$-linearity of $\theta_i$,
\[	\begin{aligned}
\varphi_{i,x}(ad)
=x\theta_i((c+x_i)d)=x(c+x_i)\theta_i(d)=a\bigl(x\theta_i(d)\bigr)=a\varphi_{i,x}(d).\end{aligned}\]
The third equality follows because products between distinct maximal-ideal summands vanish in the fibre product.	If $d\in D_j$ with $j\ne i$, then $ad\in D_j$, so		$\varphi_{i,x}(ad)=0=a\varphi_{i,x}(d).$		Thus $\varphi_{i,x}$ is $A$-linear.	Finally, since $\theta_i$ is surjective, there exists $d\in D_i$ such that
$\theta_i(d)=1.	$		For this element,		$\varphi_{i,x}(d)=x.$	Therefore $x$ belongs to the image of an $A$-linear map $D\to A$, and hence	$x\in\tr_A(D).$		Since $x\in\mathfrak m_i$ was arbitrary, we have proved
$\mathfrak m_i\subseteq\tr_A(D)$
for every $i$.		It follows that		$\mathfrak m=\mathfrak m_1\oplus\cdots\oplus\mathfrak m_t		\subseteq\tr_A(D).	$	Thus $A$ is nearly Gorenstein.	\end{proof}

\begin{corollary}
Suppose each $A_i$ satisfy Eggert's inequality, then so their fiber product.
\end{corollary}
\begin{proof}
Since products between distinct maximal-ideal summands are zero, we have		$\mathfrak m^{[p]}	=\mathfrak m_1^{[p]}\oplus\cdots\oplus\mathfrak m_t^{[p]}.$		Consequently,	$\dim_k\mathfrak m	=\sum_{i=1}^t\dim_k\mathfrak m_i$		and		$\dim_k\mathfrak m^{[p]}	=\sum_{i=1}^t\dim_k\mathfrak m_i^{[p]}.$  We have		$\dim_k\mathfrak m_i		\geq p\dim_k\mathfrak m_i^{[p]}.	$		Summing these inequalities gives		\[		\begin{aligned}			\dim_k\mathfrak m		=\sum_{i=1}^t\dim_k\mathfrak m_i\geq p\sum_{i=1}^t\dim_k\mathfrak m_i^{[p]}=p\dim_k\mathfrak m^{[p]}.		\end{aligned}\]
This proves Eggert's inequality for the maximal ideal of $A$.
\end{proof}

\begin{example}\label{thm:examples}
		Fix a prime $p$, integers $k,\ell\geq1$, and define
$N=pk+1$ and $ M=p\ell.$ Set
\[	A=k[X,Y,Z]/
\bigl(XY,XZ,YZ,\ X^p-Y^N,\ Y^{N+1},\ Z^{M+1}\bigr).
\]	Then $A$ is Artinian local of embedding dimension three.
	Writing $\mathfrak m$ for its maximal ideal, we have
\[{\dim_k\mathfrak m=p(k+\ell+1),\qquad
\dim_k\mathfrak m^{[p]}=k+\ell+1.	}	\]		Thus equality holds in Eggert's inequality for every prime,	with arbitrarily large Frobenius-image dimension.	Moreover, $A$ has type two and is nearly Gorenstein.
\end{example}

\begin{proof}	
We first determine a $k$-basis of $A$. Consider the		lexicographic monomial order $X>Y>Z$. The leading		monomials of the defining generators are	
\[XY,\quad XZ,\quad YZ,\quad X^p,\quad		Y^{N+1},\quad Z^{M+1}.		\]
We claim that the displayed generators form a		Gr\"obner basis.
Indeed, the only nonmonomial generator is
$f=X^p-Y^N.$	Its $S$-polynomials with $XY$ and $XZ$ are, up to	signs,	\[	Yf=X^pY-Y^{N+1},		\qquad		Zf=X^pZ-Y^NZ,\]		which reduce to zero using $XY,YZ,Y^{N+1}$ and		$XZ,YZ$, respectively. Its $S$-polynomial with		$YZ$ reduces to zero by the product criterion, since the leading		monomials are relatively prime. Finally, its $S$-polynomials with		$Y^{N+1}$ and $Z^{M+1}$ reduce to zero using		$YZ$ and $XZ$, respectively. The remaining		$S$-polynomials are those of monomials and reduce		to zero by the product criterion or directly.	Thus the generators form a Gr\"obner basis.	It follows that the standard monomials are precisely		\[1,\ x,x^2,\ldots,x^{p-1},\		y,y^2,\ldots,y^N,\
z,z^2,\ldots,z^M.\]		In particular, these monomials form a $k$-basis of $A$.
The defining relations imply
\[x^p=y^N,\qquad y^{N+1}=0,\qquad z^{M+1}=0,	\]	and		$xy=xz=yz=0.$		Hence $x,y,z$ are nilpotent. Since		$A/(x,y,z)\cong k,$	the ideal	$\mathfrak m=(x,y,z)$	is the unique maximal ideal. Moreover, all defining	relations belong to		 $(X,Y,Z)^2$, so
$\dim_k\mathfrak m/\mathfrak m^2=3.$
Thus $A$ is Artinian local of embedding dimension three.
	Counting the basis elements gives
\[\begin{aligned}	
\dim_k\mathfrak m=(p-1)+N+M=(p-1)+(pk+1)+p\ell=p(k+\ell+1).
\end{aligned}\]
 We have
$x^p=y^N$ and 
$(x^i)^p=0$ for $i\geq2$,	because $x^{2p}=y^{2N}=0$. Also,
$(y^j)^p=y^{jp}$ and $(z^r)^p=z^{rp}.$	The nonzero powers among these are exactly \[y^p,y^{2p},\ldots,y^{kp},\quad y^N,		\quad		z^p,z^{2p},\ldots,z^{\ell p}.	\]		Indeed, $jp\leq N$ precisely for $1\leq j\leq k$,		and $rp\leq M$ precisely for $1\leq r\leq\ell$.		Furthermore, $N=pk+1$ is not divisible by $p$.		Thus all the displayed monomials are distinct members		of the above $k$-basis of $A$. They are   therefore
linearly independent, and we obtain
$\dim_k\mathfrak m^{[p]}=k+\ell+1.$
Consequently,
$\dim_k\mathfrak m=p\dim_k\mathfrak m^{[p]}.$	It remains to comlete the type and prove that $A$ is
nearly Gorenstein. Since
$\mathfrak m=(x,y)\oplus(z)$
and the two summands annihilate each other, we have
$A\cong B\times_k C,$
where
$B=k[X,Y]/(XY,X^p-Y^N,Y^{N+1})$ and
$C=k[Z]/(Z^{M+1}).	$	We first complete the socles. In $B$, an element
$b=a_0+\sum_{i=1}^{p-1}a_ix^i+
\sum_{j=1}^{N}b_jy^j	$
belongs to the socle precisely when $xb=yb=0$.
Using $xy=0$ and $x^p=y^N$, these conditions force
\[a_0=a_1=\cdots=a_{p-1}=0,
\qquad b_1=\cdots=b_{N-1}=0.	\]
Hence
$\operatorname{Soc}(B)=ky^N.$
Similarly,
$\operatorname{Soc}(C)=kz^M.$
It follows that
$\operatorname{Soc}(A)	=ky^N\oplus kz^M.$	Therefore	$\operatorname{type}(A)	=\dim_k\operatorname{Soc}(A)=2.	$	In particular, both $B$ and $C$ are Artinian	Gorenstein rings. By Proposition~\ref{prop:fibre}, the fibre product $A$ of the two nonfield Artinian Gorenstein algebras $B$ and $C$ is nearly Gorenstein.
	\end{proof}

\begin{discussion}
Let $(A,\mathfrak n,k)$ be a nonfield Artinian Gorenstein local
algebra with residue field $k$ and socle degree $s$. Let
$H_j=\Ann_A(\mathfrak n^j),$	where $H_0=0$ and $H_{s+1}=A$. For $0\leq l\leq s$ and	$0\leq i\leq l$, define	\[	b_l(i)=	\dim_k\frac{G_i\cap H_{l+1-i}}	{(G_{i+1}\cap H_{l+1-i})+	(G_i\cap H_{l-i})}.	\]	These are the Hilbert functions of the symmetric subquotients	$Q(s-l)$ in Iarrobino's symmetric decomposition.
The Gorenstein perfect pairing gives
$b_l(i)=b_l(l-i).$	Indeed, for a functional nonzero on the socle, the pairing on	$A$ satisfies
$G_i^\perp=H_i,  H_i^\perp=G_i.$	The perpendicular of $G_i\cap H_j$ is $H_i+G_j$, while	the perpendicular of
$(G_{i+1}\cap H_j)+(G_i\cap H_{j-1})$	is
$(H_{i+1}+G_j)\cap(H_i+G_{j-1}).$	Using the modular law for subspaces, the quotient of these	perpendiculars has dimension	\[\dim_k	\frac{G_{j-1}\cap H_{i+1}}	{(G_j\cap H_{i+1})+(G_{j-1}\cap H_i)}.\]	Taking $j=l+1-i$ gives the asserted symmetry.
Also,	\[	b_s(0)=b_s(s)=1,\qquad	b_l(0)=b_l(l)=0\quad l<s \emph{ and  } 	h_i=\sum_{l=i}^s b_l(i).	\]
\end{discussion}

\begin{lemma}	Let $A$ be a finite-dimensional vector space over a field $k$, and suppose
\begin{enumerate}
\item $	A=G_0\supseteq G_1\supseteq\cdots\supseteq G_{r+1}=0$;
\item $0=H_0\subseteq H_1\subseteq\cdots\subseteq H_{t+1}=A$, 
\end{enumerate}	
are two finite filtrations of $A$. For any pair $(i,j)$, choose a	vector-space complement $V_{ij}$ so that
$G_i\cap H_j=\bigl((G_{i+1}\cap H_j)+(G_i\cap H_{j-1})\bigr)	\oplus V_{ij}.$	Then
$G_i\cap H_j=\bigoplus_{\substack{a\geq i, b\leq j}}V_{ab}.$
\end{lemma}

\begin{proof}	We prove the assertion by induction on the number of pairs	$(a,b)$ satisfying $a\geq i$ and $b\leq j$.
By the choice of $V_{ij}$, we have
$G_i\cap H_j=V_{ij}	\oplus	\bigl((G_{i+1}\cap H_j)+(G_i\cap H_{j-1})\bigr).$	By induction,	\[	G_{i+1}\cap H_j	=\bigoplus_{\substack{a\geq i+1,b\leq j}}V_{ab},
\qquad	G_i\cap H_{j-1}	=\bigoplus_{\substack{a\geq i,b\leq j-1}}V_{ab}.	\]	The intersection of these two spaces is
$G_{i+1}\cap H_{j-1}	=	\bigoplus_{\substack{a\geq i+1,b\leq j-1}}V_{ab},$	again by induction. Hence their sum is	\[(G_{i+1}\cap H_j)+(G_i\cap H_{j-1})	=
\bigoplus_{\substack{a\geq i+1,b\leq j}}V_{ab}	\;+\;	\bigoplus_{\substack{a=i,b\leq j-1}}V_{ab},	\]	where the displayed sum is direct. Consequently, $	G_i\cap H_j	=	\bigoplus_{\substack{a\geq i,b\leq j}}V_{ab},$	as desired.
\end{proof}

\begin{theorem}\label{thm:symdecomp}
With the above notation, assume that each sequence
$(b_l(0),\ldots,b_l(l))$	is unimodal. Then, for every $q=p^r$,
$q\dim_k\mathfrak n^{[q]}	\leq\dim_k A-1.$	Moreover, if
$\Soc(A)\cap\mathfrak n^{[q]}=0,$	then the inequality is strict. The socle quotient	$A/\Soc(A)$ also satisfies the same Eggert inequality, with	its own maximal ideal, for every $q=p^r$.
\end{theorem}

\begin{proof} Recall that
$G_i=\mathfrak n^i,
H_j=\operatorname{Ann}_A(\mathfrak n^j),$
with $G_0=A$, $G_{s+1}=0$, $H_0=0$, and $H_{s+1}=A$.
For each pair $(i,j)$, choose $V_{ij}$ as above. Then
\[
\dim_k V_{ij}
=
\dim_k
\frac{G_i\cap H_j}
{(G_{i+1}\cap H_j)+(G_i\cap H_{j-1})}
=
b_{i+j-1}(i).
\]

In particular, since $G_1=\mathfrak n$ and $H_{s+1}=A$,
$\mathfrak n=G_1\cap H_{s+1}=
\bigoplus_{\substack{i\geq1,1\leq j\leq s+1}}V_{ij}.$
Since $V_{i,s+1}=0$ for $i\geq1$ (because
$G_i\cap H_{s+1}=G_i$ and $G_{i+1}\cap H_{s+1}=G_{i+1}$,
while $G_i\cap H_s=G_i$), we obtain
$\mathfrak n=
\bigoplus_{\substack{i\geq1,j\geq1,i+j-1\leq s}}V_{ij}=\bigoplus_{l=1}^{s}
\bigoplus_{1\leq i\leq l}V_{i,l+1-i}.$
Writing $l=i+j-1$, this becomes
$\mathfrak n=\bigoplus_{l=0}^s	\bigoplus_{1\leq i\leq l}V_{i,l+1-i}.$	Consequently,
$\dim_k\mathfrak n=\sum_{l=0}^s\sum_{i=1}^l b_l(i).$	We next examine the Frobenius images of these summands. If	$v\in V_{ij}$, then $v\in\mathfrak n^i$ and $v\mathfrak n^j=0.$	In particular,
$v^q\in\mathfrak n^{qi}.$	If $j\leq(q-1)i$, then $v^{q-1}\in\mathfrak n^{(q-1)i}	\subseteq\mathfrak n^j,$	and hence
$v^q=v\cdot v^{q-1}=0.$	If $j=(q-1)i+1$, then, for every $x\in\mathfrak n$, $v^qx=v^{q-1}(vx)=0,$	because
$vx\in\mathfrak n^{(q-1)i+1}=\mathfrak n^j.$	Thus $v^q\in\Soc(A)$.	Recalling that $l=i+j-1$, we have proved that
$v^q=0\text{ if }qi>l,$	and
$v^q\in\Soc(A)\text{ if }qi=l.$ Let	\[M=
\sum_{l=0}^s
\sum_{1\leq i\leq\lfloor(l-1)/q\rfloor}b_l(i),
\qquad
\epsilon=
\dim_k(\Soc(A)\cap\mathfrak n^{[q]}).	\]	Since $A$ is Gorenstein, $\epsilon\in\{0,1\}$.	The Frobenius map is additive and $q$-semilinear. Since $k$	is perfect, the image of each interior summand has dimension	at most the dimension of that summand. The total contribution
from the summands satisfying $qi<l$ is therefore at most $M$.
The images of the boundary summands satisfying $qi=l$ all	belong to the socle, so their total contribution is at most	$\epsilon$. It follows that
$$(\ast):\quad\quad
\dim_k\mathfrak n^{[q]}\leq M+\epsilon.$$	If there is no nonzero boundary summand, the stronger estimate
$$(\ast)':\quad\quad	\dim_k\mathfrak n^{[q]}\leq M$$	holds, regardless of the value of $\epsilon$.	We now establish the required numerical estimates.	For each fixed $l$, the symmetric unimodal sequence
$b_l(0),b_l(1),\ldots,b_l(l)$	can be decomposed into indicator sequences of symmetric intervals:
$b_l=\sum_{a=0}^{\lfloor l/2\rfloor}	c_{l,a}\mathbf 1_{[a,l-a]},$	where $	c_{l,0}=b_l(0)$ and	$c_{l,a}=b_l(a)-b_l(a-1)$.	Here $\mathbf 1_{[a,l-a]}$ denotes the sequence which is	$1$ on the interval $[a,l-a]$ and zero elsewhere. The	unimodality assumption ensures that all the coefficients	$c_{l,a}$ are nonnegative integers.	Since
$b_s(0)=1,b_l(0)=0$ for $l<s$,
there is exactly one interval starting at zero, namely	$[0,s]$ in $b_s$, with multiplicity one. Every other interval	has the form
$[a,l-a], a\geq1.
$  Consider one such interval. Let $L$ denote the number of its	positive indices, and let $N$ denote the number of its positive	indices satisfying $qi<l$. Its contributions to	$\dim_k\mathfrak n$ and $M$ are respectively $L$ and $N$.
For the distinguished interval $[0,s]$, we have
$L=s$ and 
$N=\left\lfloor\frac{s-1}{q}\right\rfloor.$
Therefore
$L-qN =s-q\left\lfloor\frac{s-1}{q}\right\rfloor  \geq1.$	More precisely, writing $s=qu+v$ with $0\leq v<q$,	we have	\[	L-qN=	\begin{cases}v,&v>0,\\		q,&v=0.
	\end{cases}	\]
Now consider any other interval $[a,l-a]$, where $a\geq1$.	Its number of positive indices is
$L=l-2a+1.$ Let
$t=\left\lfloor\frac{l-1}{q}\right\rfloor.$	If $a>t$, then $N=0$, and consequently
$L-qN=l-2a+1\geq1.$	If $a\leq t$, then the indices satisfying $qi<l$ are
$a,a+1,\ldots,t.$	Thus$	N=t-a+1,$	and	\[	\begin{aligned}		L-qN		&=l-2a+1-q(t-a+1)=l-qt+(q-2)a+1-q\\		&\geq1+(q-2)+1-q=0.	\end{aligned}	\]	Here we used $l-qt\geq1$ and $a\geq1$.	It follows that every interval contributes a nonnegative	amount to $\dim_k\mathfrak n-qM$, while the distinguished	interval contributes at least one. Therefore
$\dim_k\mathfrak n-qM\geq1.$	Equivalently,
$$(+):\quad\quad	\dim_k\mathfrak n\geq qM+1.$$		We need a stronger estimate when a nonzero boundary summand	occurs. Suppose that
$V_{u,l+1-u}\neq0$ where $ l=qu.$	In the interval decomposition of $b_l$, there must be an	interval $[a,l-a]$ containing $u$. Since $a\geq1$, we have	$a\leq u$.	If $a<u$, then
$t=\left\lfloor\frac{qu-1}{q}\right\rfloor=u-1,$	and hence$	N=u-a.$	Consequently,	\[	\begin{aligned}		L-qN	 =qu-2a+1-q(u-a) 
 =(q-2)a+1 
\geq q-1.
\end{aligned}
\]
	If $a=u$, then $N=0$, and
$ L-qN
 =qu-2u+1 
 =(q-2)u+1 
 \geq q-1.$
Thus a nonbaseline interval containing a nonzero boundary	index contributes at least $q-1$ to	$\dim_k\mathfrak n-qM$.
If instead the boundary index belongs to the distinguished	interval $[0,s]$, then $l=s=qu$, and that interval itself	contributes exactly $q$.	In either case, the distinguished interval contributes at	least one and the occurrence of a nonzero boundary summand	provides at least $q-1$ additional units. Therefore
${\dim_k\mathfrak n-qM\geq q}$	whenever a nonzero boundary summand occurs. Equivalently,
$$(+)':\quad\quad	\dim_k\mathfrak n\geq q(M+1).$$
We can now complete the proof. If	$\epsilon=0$, then $(\ast)$ gives
$\dim_k\mathfrak n^{[q]}\leq M.$	Using (+), we obtain
$q\dim_k\mathfrak n^{[q]}
 \leq qM 
 \leq\dim_k\mathfrak n-1.$	In particular, the inequality is strict.
Suppose next that $\epsilon=1$. If there is no nonzero	boundary summand, then $(\ast)'$ and $(+)$ again give
$q\dim_k\mathfrak n^{[q]}\leq qM\leq\dim_k\mathfrak n-1.$	Otherwise, $(\ast)$  and $(+)'$ yield
$q\dim_k\mathfrak n^{[q]}\leq q(M+1)\leq\dim_k\mathfrak n.$	Since
$\dim_k\mathfrak n=\dim_k A-1,$	this proves
$q\dim_k\mathfrak n^{[q]}\leq\dim_k A-1.$
Finally, define
$B:=A/\Soc(A)$ and 	$\mathfrak b=\mathfrak n/\Soc(A).$ Since $A$ is a nonfield Artinian Gorenstein ring, its socle	is contained in $\mathfrak n$. Thus
$\dim_k\mathfrak b=\dim_k\mathfrak n-1.$	Frobenius commutes with the quotient map, and the kernel of	the restriction
$\mathfrak n^{[q]}\longrightarrow\mathfrak b^{[q]}$	is precisely $\mathfrak n^{[q]}\cap\Soc(A)$. Hence
$\dim_k\mathfrak b^{[q]}=\dim_k\mathfrak n^{[q]}-\epsilon.$	It follows that	$$\dim_k\mathfrak b-q\dim_k\mathfrak b^{[q]}=\dim_k\mathfrak n-1		-q\big(\dim_k\mathfrak n^{[q]}-\epsilon\big)=\dim_k\mathfrak n		-q\dim_k\mathfrak n^{[q]}-1+q\epsilon.$$
If $\epsilon=1$, the original Eggert inequality gives
$\dim_k\mathfrak b-q\dim_k\mathfrak b^{[q]}	\geq q-1\geq0.$	If $\epsilon=0$, the strictness already proved gives $\dim_k\mathfrak n-q\dim_k\mathfrak n^{[q]}\geq1,$	and therefor e$	\dim_k\mathfrak b-q\dim_k\mathfrak b^{[q]}
\geq0.$	Thus$q\dim_k\mathfrak b^{[q]}\leq\dim_k B-1.$	This completes the proof.
\end{proof}

	\iffalse
Let us record a special case of 2.4.

\begin{corollary}\label{cor:quadratic3}	Let $A=k[[x,y,z]]/I$ be an Artinian local complete intersection of		embedding dimension three, with $h_2=3$ and $h_3\leq3$. Then		$q\dim_k\mathfrak n^{[q]}\leq\dim_k A-1$ for every $q=p^r$.	
\end{corollary}

\begin{proof}	Since $A$ is Artinian Gorenstein, its Hilbert function has the	form	\[	h=(1,3,3,h_3,\ldots,h_s=1).	\]	By Macaulay's growth bound and the assumption $h_3\leq 3$,	we may write	\[	h=(1,3,3,	\underbrace{3,\ldots,3}_{u},	\underbrace{2,\ldots,2}_{v},	\underbrace{1,\ldots,1}_{w},1),	\]	for some nonnegative integers $u,v,w$. In particular,	$s=u+v+w+3$.
	
By Jelisiejew--Masuti--Rossi	\cite[Proposition~5.1(a)]{JMR}, the actual symmetric	decomposition of the Hilbert function of $A$ is uniquely	determined and consists of the following three rows:	\[	\begin{aligned}		D^{(0)}&=(1,1,\ldots,1),		&&\text{supported in }[0,s],\\		D^{(w)}&=(0,1,\ldots,1,0,\ldots,0),		&&\text{supported in }[1,u+v+2],\\		D^{(w+v)}&=(0,1,\ldots,1,0,\ldots,0),		&&\text{supported in }[1,u+2].	\end{aligned}	\]	Here, as usual, coincident rows are added when one or more	of $v,w$ are zero. Thus every row in the actual symmetric	decomposition is unimodal. Consequently, the hypothesis of	Theorem~\ref{thm:symdecomp} is satisfied, and the desired	inequality follows:	\[	q\dim_k\mathfrak n^{[q]}	\leq \dim_k A-1	\qquad\text{for every }q=p^r.	\]
\end{proof}
\fi
\section{Small nilpotency index, low and high characteristic}
\subsection{Small nilpotency index}

We need the following standard consequence of the projective space:

\begin{fact}	Over an algebraically closed field, fewer than $q$ homogeneous polynomials of positive degree in $q$ variables have a common nonzero zero. Indeed, if there were fewer than $q$ such equations, their common zero locus in projective space
	$\mathbb P_k^{q-1}$ would be nonempty.
\end{fact}
\begin{proposition}\label{prop:short}	
If $\mathcal{N}^{p+1}=0$, then
$\dim_k \mathcal{N}\geq p\dim_k \mathcal{N}^{[p]}$.
\end{proposition}

\begin{proof}	Let	$q:=\dim_k\mathcal{N}^{[p]}.$		If $q=0$, there is nothing to prove. Thus assume that $q>0$.		The Frobenius map
is additive and semilinear with respect to the automorphism		$c\mapsto c^p$ of $k$. Hence its image has dimension $q$, and we can choose a $q$-dimensional $k$-vector subspace		$V\subseteq \mathcal{N}$		such that the restriction		$\Fr|_V:V\longrightarrow \mathcal{N}^{[p]}$	is injective.		We may extend scalars from $k$ to its algebraic closure $\overline F$. The dimensions of $\mathcal{N}$, $\mathcal{N}^{[p]}$, and $V$, as well as the linear independence of the Frobenius images of a basis of $V$, are preserved under this extension. Thus we may assume that $k$ is algebraically closed.	We claim that, for every $1\leq i\leq p$, the map	$\Phi_i:V\to \mathcal{N}^i/\mathcal{N}^{i+1}$ induced by	$v\mapsto v^i+\mathcal{N}^{i+1}$	has no nonzero zero.	First, note that $\Phi_i$ is a homogeneous polynomial map of degree $i$. Indeed, if $v_1,\ldots,v_q$ is a basis of $V$, then	\[	\Phi_i(c_1v_1+\cdots+c_qv_q)		=(c_1v_1+\cdots+c_qv_q)^i+\mathcal{N}^{i+1},\]		whose coordinates are homogeneous polynomials of degree $i$ in	$c_1,\ldots,c_q$.	We now prove the claim. Suppose that $v\in V$ satisfies	$\Phi_i(v)=0.$
Then $v^i\in \mathcal{N}^{i+1}$	If $i<p$, multiplying this inclusion by $v^{p-i}\in \mathcal{N}^{p-i}$ gives	\[v^p=v^iv^{p-i}\in \mathcal{N}^{i+1}\mathcal{N}^{p-i}	=\mathcal{N}^{p+1}=0.\]
If $i=p$, the equality	$v^p\in \mathcal{N}^{p+1}=0$	follows directly from $\Phi_p(v)=0$.
In either case, $v^p=0$. Since Frobenius is injective on $V$, we obtain $v=0$. This proves that $\Phi_i$ has no nonzero zero.
Now choose an $k$-basis of $\mathcal{N}^i/\mathcal{N}^{i+1}$, and write
$h_i=\dim_k(\mathcal{N}^i/\mathcal{N}^{i+1}).$		The coordinate functions of $\Phi_i$ are $h_i$ homogeneous polynomials of positive degree in the $q$ variables		$c_1,\ldots,c_q$.
But the coordinate polynomials of $\Phi_i$ have no common nonzero zero.  By previous fact,		$h_i\geq q.$	We have proved that		$\dim_k(\mathcal{N}^i/\mathcal{N}^{i+1})\geq q.$
Finally, since $\mathcal{N}^{p+1}=0$, the radical filtration gives		$\mathcal{N}\supseteq \mathcal{N}^2\supseteq\cdots\supseteq \mathcal{N}^p\supseteq \mathcal{N}^{p+1}=0.$	Consequently, $\dim_k \mathcal{N}	=\sum_{i=1}^{p}\dim_k(\mathcal{N}^i/\mathcal{N}^{i+1})\geq\sum_{i=1}^{p}q=pq.$	Since $q=\dim_k \mathcal{N}^{[p]}$, this gives	${\dim_k \mathcal{N}\geq p\dim_k \mathcal{N}^{[p]}.}$
\end{proof}

\begin{corollary}\label{cor:large}	
Suppose that $\mathcal{N}^N=0$. Then Eggert's inequality holds in each of the following:	
\begin{enumerate}	
\item $p\geq N-1$;		
\item $p\geq N$;	
\item $\dim_k \mathcal{N}\leq p+3$.
\end{enumerate}
\end{corollary}

\begin{proof}	
\text{(1)}		Since $\mathcal{N}^N=0$ and $p+1\geq N$, we have
$\mathcal{N}^{p+1}=0.$	Thus Proposition~\ref{prop:short} applies and gives
$\dim_k R\geq p\dim_k \mathcal{N}^{[p]}.$		This is Eggert's inequality.

		\medskip
		\noindent
		\text{(2)}		Since $\mathcal{N}^N=0$ and $p\geq N$, we have
$\mathcal{N}^p=0.$		As $\mathcal{N}^{[p]}\subseteq \mathcal{N}^p$, it follows that
$	\mathcal{N}^{[p]}=0.$		Therefore Eggert's inequality is immediate.

		\medskip
		\noindent
		\text{(3)}
Let $d=\dim_k \mathcal{N}, q=\dim_k \mathcal{N}^{[p]}.$ If $\mathcal{N}^p=0$, then $\mathcal{N}^{[p]}=0$, and there is nothing to prove. Thus assume that
$		\mathcal{N}^p\ne0.$
We first show that
$\mathcal{N}^i\ne \mathcal{N}^{i+1}$
 {for every } $1\leq i<p.$		Indeed, suppose that $\mathcal{N}^i=\mathcal{N}^{i+1}$ for some $i<p$. Multiplying this equality successively by $R$, we obtain
$\mathcal{N}^i=\mathcal{N}^{i+1}=\mathcal{N}^{i+2}=\cdots.$ 	Since $\mathcal{N}$ is nilpotent, this forces $\mathcal{N}^i=0$, and hence $\mathcal{N}^p=0$, a contradiction.
Thus each of the $p-1$ quotients		$\mathcal{N}/\mathcal{N}^2,\ \mathcal{N}^2/\mathcal{N}^3,\ \ldots,\ \mathcal{N}^{p-1}/\mathcal{N}^p$		is nonzero. In particular,	$\dim_k(\mathcal{N}^i/\mathcal{N}^{i+1})\geq1.$ Using the filtration
$\mathcal{N}\supseteq \mathcal{N}^2\supseteq\cdots\supseteq \mathcal{N}^p,$		we obtain	
\[		\begin{aligned}		d	=\dim_k(\mathcal{N}/\mathcal{N}^p)+\dim_k \mathcal{N}^p =\sum_{i=1}^{p-1}\dim_k(\mathcal{N}^i/\mathcal{N}^{i+1})+\dim_k \mathcal{N}^p \geq(p-1)+\dim_k \mathcal{N}^p.		\end{aligned}		\]	
Therefore		$\dim_k \mathcal{N}^p\leq d-(p-1).$
Since $\mathcal{N}^{[p]}\subseteq \mathcal{N}^p$, we conclude that	
$$q\leq\dim_k \mathcal{N}^p		\leq d-(p-1)		\leq(p+3)-(p-1)=4.$$
By   \cite{McLean} recall that Eggert's inequality holds whenever		$\dim_k \mathcal{N}^{[p]}\leq4$, we obtain		$\dim_k \mathcal{N}\geq p\dim_k \mathcal{N}^{[p]}.$		This completes the proof.
	\end{proof}
\iffalse
\begin{example}	Let $N_1,\ldots,N_t$ be positive integers and let	\[	A=k[x_1,\ldots,x_t]/	\bigl(x_i x_j\ (i\ne j),\ x_i^{N_i+1}\ (1\leq i\leq t)\bigr).	\]	This is the fibre product of the Gorenstein algebras $F[x_i]/(x_i^{N_i+1})$, so Proposition~\ref{prop:fibre}'s trace argument shows that it is nearly Gorenstein in every characteristic. Its type is $t$, and	\[	\dimF\m=\sum_{i=1}^t N_i,	\qquad	\dimF\m^{[p]}=\sum_{i=1}^t\left\lfloor\frac{N_i}{p}\right\rfloor.	\]	Thus Eggert's inequality holds, with equality whenever all $N_i$ are divisible by $p$. For $t=1$, these are Gorenstein equality examples. For $t\geq2$, they are non-Gorenstein nearly Gorenstein equality examples. Taking $N_i=pk_i$ makes the Frobenius-image dimension arbitrarily large, for $p=2$, for $p=3$, or for arbitrarily large primes.	Consequently neither Gorensteinness nor near Gorensteinness permits a strict improvement of the coefficient $p$ valid for all such algebras. Near Gorensteinness also does not force the Frobenius image to have dimension at most four.	\end{example}\fi

\subsection{The characteristic 3} 
We recall two elementary tools that will be used in the sequel.

\medskip
\noindent
\text{(1): Differential forms.}
Let $P:=k[X_1,\ldots,X_s]$ be a polynomial ring over a field $k$.
We denote by $\Omega^q_{P/k}$ the $P$-module of polynomial
differential forms of degree $q$. The polynomial de Rham complex is
\[
0\longrightarrow P
\xrightarrow{d}\Omega^1_{P/k}
\xrightarrow{d}\cdots
\xrightarrow{d}\Omega^s_{P/k}
\longrightarrow 0.
\]
Here
$\Omega^1_{P/k}=\bigoplus_{j=1}^s P\,dX_j,$
and the higher differential forms are obtained by taking exterior
products. In particular,
$dX_i\wedge dX_j=-dX_j\wedge dX_i$
and $ dX_i\wedge dX_i=0.$
The exterior derivative is characterized by
$df=\sum_{j=1}^s
\frac{\partial f}{\partial X_j}\,dX_j$
and the graded Leibniz rule
\[
d(\alpha\wedge\beta)
=d\alpha\wedge\beta+(-1)^q\alpha\wedge d\beta,
\qquad \alpha\in\Omega^q_{P/k}.
\]
In particular, $d^2=0$.
A differential form $\alpha$ is called closed if $d\alpha=0$,
and exact if $\alpha=d\beta$ for some differential form $\beta$.
Every exact form is closed, but the converse need not hold.
The following observation will be useful: if $\alpha$ is exact
and $\beta_1,\ldots,\beta_t$ are closed forms, then
$\alpha\wedge\beta_1\wedge\cdots\wedge\beta_t$
is exact. Indeed, this follows immediately from the graded
Leibniz rule.

\medskip
\noindent
\text{(2): Nilpotent Jordan blocks.}
Let $V$ be a finite-dimensional vector space over a field $F$,
and let $T:V\to V$ be a nilpotent linear operator. Its Jordan
decomposition is a direct sum of nilpotent Jordan blocks. A block
of length $l$ has a basis $e_1,\ldots,e_l$ satisfying
\[
Te_1=0,\qquad Te_j=e_{j-1}\quad(2\leq j\leq l).
\]
Thus it is represented by the matrix
\[
J_l:=
\begin{pmatrix}
	0&1&0&\cdots&0\\
	0&0&1&\cdots&0\\
	\vdots&&\ddots&\ddots&\vdots\\
	0&\cdots&0&0&1\\
	0&\cdots&\cdots&0&0
\end{pmatrix}.
\]

If the Jordan block lengths of $T$ are $l_1,\ldots,l_h$, then
\[
\dim_F V=\sum_{j=1}^h l_j,
\qquad
\rk_F(T^q)=\sum_{j=1}^h\max\{l_j-q,0\}.
\]
Moreover, on the image $T^qV$, the restriction of $T$ has,
for each block of length $l_j>q$, a Jordan block of length
$l_j-q$.
We shall also use the following elementary computation. On a
single Jordan block of positive length $m$, one has
\[
\dim_F\frac{V}{TV+\ker T}
=
\begin{cases}
	0,&m=1,\\
	1,&m\geq2.
\end{cases}
\]
Indeed, if $e_1,\ldots,e_m$ is a Jordan basis, then
$TV=\langle e_1,\ldots,e_{m-1}\rangle_F$ and $\ker T=\langle e_1\rangle_F.$
Thus the quotient is generated by the class of $e_m$ when
$m\geq2$, and is zero when $m=1$.

Since kernels, images, ranks, and Jordan block lengths of a
linear operator are unchanged by extension of the ground field,
these computations can also be used after extending the field.

Here, we assume $k$ is a perfect field of characteristic $3$, $\N$ is a
finite-dimensional commutative associative nilpotent $k$-algebra, and
\[
B:=\N^{[3]},\qquad n:=\dim_k\N,\qquad r:=\dim_k B.
\]
Ordinary algebra powers are denoted by superscripts without brackets.
In particular, $B^i=(\N^i)^{[3]}$. We write $\N_E=\N\otimes_k E$
and $B_E=B\otimes_k E$ for an extension field $E$. If $E$ is perfect,
then $(\N_E)^{[3]}=B_E$: the cubes of a $k$-basis of $\N$ span $B$
and remain a spanning set of the Frobenius image after scalar
extension.
Choose a $k$-basis $e_1,\ldots,e_n$ of $\N$, let
$K=k(t_1,\ldots,t_n)$, where the $t_i$ are algebraically independent,
and let
\[
u=\sum_{i=1}^n t_i e_i\in\N_K,\qquad T=m_u:\N_K\to\N_K,
\quad x\longmapsto ux.
\]
We call $u$ a generic element. The case $n=0$ is immediate, and we
assume $n>0$ below. All derivations of $K$ over $k$ act coefficientwise
on $\N_K$ and satisfy the Leibniz rule there.

\begin{lemma}\label{lem:generic-rank}
	With the above notation,
$\rk_K T^2\geq r.$	More generally, if $v_1,\ldots,v_s\in\N$ have linearly independent	cubes, and $v=\sum_{j=1}^s X_jv_j$ with independent indeterminates	$X_j$, then $v^2v_1,\ldots,v^2v_s$ are linearly independent over
	$k(X_1,\ldots,X_s)$.
\end{lemma}
\begin{proof}
It suffices to prove the more general assertion. Indeed, choose
$r$ elements of $\N$ whose cubes are linearly independent, extend
them to a basis of $\N$, and specialize the remaining generic
coordinates to zero. Since the rank of the matrix of generic
multiplication is invariant under a change of basis, this gives
the desired inequality. The assertion for $s=0$ is vacuous.		
Choose $k$-linear functionals
$\lambda_1,\ldots,\lambda_s$ on $\N$ such that
$\lambda_i(v_j^3)=\delta_{ij}.$
We claim that the polynomial
\[
D=\det\big(\lambda_i(v^2v_j)\big)_{1\leq i,j\leq s}
\]
is nonzero.
Let $P=k[X_1,\ldots,X_s]$ and work in the polynomial de Rham
complex of $P$ over $k$. For $1\leq i\leq s$, consider the
polynomial $1$-form
$\omega_i=\sum_{j=1}^s\lambda_i(v^2v_j)\,dX_j.$
We first claim  that
$\omega_i=X_i^2\,dX_i+df_i,$	where
$f_i:={}	\sum_{j\ne l}\lambda_i(v_j^2v_l)X_j^2X_l+2\sum_{j<l<h}
\lambda_i(v_jv_lv_h)X_jX_lX_h.$	Indeed, expanding $v^2v_j$ and collecting terms according to	the number of distinct indices gives this identity. More	precisely, a term
$\lambda_i(v_j^2v_l)X_j^2X_l$	contributes
\[	\lambda_i(v_j^2v_l)
\big(2X_jX_l\,dX_j+X_j^2\,dX_l\big)	\]	to $df_i$. Similarly, the terms involving three distinct	indices are accounted for by the second sum. The remaining	terms are
$\sum_{j=1}^s\lambda_i(v_j^3)X_j^2\,dX_j
=X_i^2\,dX_i,$ as claimed.	In particular, each $\omega_i$ is closed, since
$d(X_i^2\,dX_i)
=2X_i\,dX_i\wedge dX_i=0$
and $d^2f_i=0$.	We now use the elementary properties of the de Rham complex		recalled above. We proved that  each $\omega_i$ is the		sum of the closed form $X_i^2\,dX_i$ and an exact form $df_i$.	Expanding the wedge product, every term other than		\[		(X_1^2\cdots X_s^2)\,	dX_1\wedge\cdots\wedge dX_s		\]		contains at least one exact factor and otherwise only closed		factors. Hence every such term is exact. Consequently, there		exists $\eta\in\Omega^{s-1}_{P/k}$ such that		\[		\begin{aligned}		\omega_1\wedge\cdots\wedge\omega_s			=(X_1^2\cdots X_s^2)\,			dX_1\wedge\cdots\wedge dX_s
+d\eta.		\end{aligned}		\]	On the other hand, by the definition of a determinant,
\[	\omega_1\wedge\cdots\wedge\omega_s
=D\,dX_1\wedge\cdots\wedge dX_s.
	\]
Therefore
$D=X_1^2\cdots X_s^2+
\text{the polynomial coefficient of }d\eta.$
It remains to observe that the coefficient of
$X_1^2\cdots X_s^2$ in the polynomial coefficient of $d\eta$
is zero. Indeed, write
\[\eta=\sum_{j=1}^s(-1)^{j-1}g_j\,
dX_1\wedge\cdots\wedge
\widehat{dX_j}\wedge\cdots\wedge dX_s
\]	with $g_j\in P$. Then
\(
d\eta=
(\sum_{j=1}^s\frac{\partial g_j}{\partial X_j})dX_1\wedge\cdots\wedge dX_s.
\)
For the monomial $X_1^2\cdots X_s^2$ to occur in
$\partial g_j/\partial X_j$, the polynomial $g_j$ must contain
a term divisible by
$X_1^2\cdots X_j^3\cdots X_s^2.$		Its contribution to the indicated coefficient is a multiple
of $3$, and hence is zero in characteristic three.	It follows that the coefficient of $X_1^2\cdots X_s^2$ in		$D$ is exactly $1$. In particular, $D\ne0$, proving that		$v^2v_1,\ldots,v^2v_s$ are linearly independent over		$k(X_1,\ldots,X_s)$.
\end{proof}

\begin{lemma}\label{lem:generic-kernel}
	For every $x\in\ker T$, one has $x^3=0$ in $\N_K$.
\end{lemma}
\begin{proof}	Write $x=\sum_{i=1}^n a_i e_i$ with $a_i\in K$ and consider the	$k$-derivation $\delta=\sum_i a_i\partial/\partial t_i$ of $K$.	Then $\delta(u)=x$. Since $ux=0$, differentiation gives	$0=\delta(ux)=x^2+u\delta(x).$
	Multiplying by $x$ and using $ux=0$ yields $x^3=0$.
\end{proof}

\begin{remark}\label{rem:base-extension}
The use of the rational function field is essential in
Lemma~\ref{lem:generic-kernel}. We may subsequently pass to the
perfect closure $L=K^{\mathrm{perf}}$. The kernel of the linear
operator $T$ commutes with scalar extension, and cubing is additive.
Therefore its containment in the Frobenius kernel remains true over
$L$. Ranks, dimensions, and Jordan block sizes are unchanged by
this extension. We use perfection only after the derivation argument.
\end{remark}

\begin{proposition}\label{thm:main}	Let $u$ be a generic element as above and let
$a=\dim_K(u^3B_K)$. Then
\[\dim_k\N\geq3\dim_k B-2a
	\geq3\dim_k B-2\dim_k B^2.
\]

\end{proposition} 
\begin{proof}	Pass to the perfect closure $L$ of $K$ as in	Remark~\ref{rem:base-extension}. In the remainder of the proof we	write $T$ also for its scalar extension. Since	$(ux)^3=u^3x^3\quad(x\in\N_L),	$ we have $(T\N_L)^{[3]}=u^3B_L$. Moreover,	$(\ker T)^{[3]}=0$ by Lemma~\ref{lem:generic-kernel} and scalar	extension. Hence the cube map induces a surjective semilinear map $	\frac{\N_L}{T\N_L+\ker T}\longrightarrow\frac{B_L}{u^3B_L}.$	By perfection of $L$, if $g=\dim_L(\N_L/(T\N_L+\ker T))$, then	$g\geq r-a$. The dimension formula gives	$g=\dim_L(T\N_L\cap\ker T).$	Also the restriction of $T$ gives an exact sequence	$0\to\ker T\to\ker T^2	\xrightarrow{\ T\ } T\N_L\cap\ker T\to 0.$	Thus $\dim_L\ker T^2=\dim_L\ker T+g\geq2g$.	Lemma~\ref{lem:generic-rank} gives $\rk_L T^2\geq r$. It follows that	\[
\begin{aligned}
n=\dim_L\ker T^2+\rk_L T^2
\geq2g+r\geq2(r-a)+r=3r-2a.
\end{aligned}
\]
Since $u^3\in B_K$, we have $u^3B_K\subseteq (B^2)_K$ and hence
$a\leq\dim_k B^2$. The last assertion follows when $B^2=0$.
\end{proof}

\begin{theorem}\label{thm:jordan}
Let $l_1,\ldots,l_h$ be the sizes of the nilpotent Jordan blocks of
generic multiplication $T$ on $\N_K$. For each $i\geq0$. Set
$a_i=\dim_K(u^{3i}B_K),$	where $a_0=r$. Then
$a_i-a_{i+1}\leq\#\{j:l_j\geq3i+2\}.$	In particular,
$r\leq\sum_{j=1}^h\left\lfloor\frac{l_j+1}{3}\right\rfloor.$
\end{theorem}
\begin{proof}
Let $s=u^3$ and $M_i=s^i\N_K$ for $i\geq0$, where
$s^0=1$ refers to the identity in the unitization. Since
$T=m_u$, we have
$M_i=T^{3i}\N_K.$ We first define a cube-semilinear map	\[	F_i:M_i\longrightarrow M_i,	\qquad	F_i(s^ix)=s^ix^3.	\]	This is well-defined: if $s^i(x-y)=0$, then
$s^i(x-y)^3=(s^i(x-y))^3=0.$
Here we use the additivity of the cube map in characteristic
three.

We claim that
$F_i\big(\ker(T|_{M_i})\big)=0.$	Indeed, suppose that $s^iux=0$. Write
$x=\sum_{j=1}^n a_je_j$ with $ a_j\in K$
and consider the $k$-derivation
$\delta=\sum_{j=1}^n a_j
\frac{\partial}{\partial t_j}$	of $K$. By construction, $\delta(u)=x$. Since	$\operatorname{char}(k)=3$, we have
$\delta(s)=\delta(u^3)=0.$	Applying $\delta$ to $s^iux=0$ gives
$0=s^ix^2+s^iu\delta(x).$	Multiplying by $x$ and using $ux=0$ yields
$s^ix^3=0.$
This proves the claim.
	
Now pass to the perfect closure $L$ of $K$. The preceding
construction and the vanishing assertion remain valid after
scalar extension. Indeed, the kernel of a linear operator
commutes with field extension, and the cube map is additive
and cube-semilinear.
	
Since $L$ is perfect, the image of $F_i$ is precisely $s^iB_L$.
Moreover,	$F_i\big(T(M_i)_L\big)=s^{i+1}B_L.$	Thus $F_i$ induces a surjective semilinear map
$$(\ast):\quad		\frac{(M_i)_L}		{T(M_i)_L+\ker(T|_{(M_i)_L})}		\longrightarrow		\frac{s^iB_L}{s^{i+1}B_L}.
$$	The dimension of the target is	$\dim_L(s^iB_L/s^{i+1}B_L)=a_i-a_{i+1}.$	We next compute the dimension of the source using the Jordan	decomposition of $T$. Suppose that the Jordan block lengths	of $T$ are $l_1,\ldots,l_h$. Since
$M_i=T^{3i}\N_K,$
the restriction of $T$ to $M_i$ has one Jordan block of
length $l_j-3i$ for each $j$ with $l_j>3i$.
Recall that on a Jordan block of length $m$,	the quotient by the sum of the image and the kernel of the	corresponding nilpotent operator has dimension zero if	$m=1$, and dimension one if $m\geq2$.	Consequently,	\[	\dim_L	\frac{(M_i)_L}	{T(M_i)_L+\ker(T|_{(M_i)_L})}	=	\#\{j:l_j\geq3i+2\}.	\]	Comparing dimensions in the surjection
$(\ast)$ gives	$	a_i-a_{i+1}	\leq\#\{j:l_j\geq3i+2\},$	which proves the first assertion.
Since $a_i=0$ for all sufficiently large $i$, summing these	inequalities yields
\[
\begin{aligned}
r
 =\sum_{i\geq0}(a_i-a_{i+1})\leq\sum_{i\geq0}\#\{j:l_j\geq3i+2\} =\sum_{j=1}^h
\#\{i\geq0:3i+2\leq l_j\}=\sum_{j=1}^h
		\left\lfloor\frac{l_j+1}{3}\right\rfloor.
\end{aligned}	\]
This proves second assertion.
\end{proof}

\begin{corollary}\label{cor:seven-thirds}
In characteristic three, without additional assumptions,
$3\dim_k\N\geq7\dim_k\N^{[3]}.$
Consequently, for all $m\geq1$,
$\dim_k\N\geq\left(\frac73\right)^m\dim_k\N^{[3^m]}.$
\end{corollary}
\begin{proof}
For every positive integer $l$ one has
$$(\ast):\quad	l\geq 2\left\lfloor\frac{l+1}{3}\right\rfloor
	+\frac13\max\{l-2,0\}.$$
For $l=1$ this is immediate; for $l\geq2$ use
$\lfloor(l+1)/3\rfloor\leq(l+1)/3$. Summing
$(\ast)$ over the Jordan blocks, then using	Theorem~\ref{thm:jordan} and Lemma~\ref{lem:generic-rank}, gives
	\[
	\begin{aligned}
n&\geq2\sum_{j=1}^h\left\lfloor\frac{l_j+1}{3}\right\rfloor
+\frac13\sum_{j=1}^h\max\{l_j-2,0\}\geq2r+\frac13\rk_K T^2\geq\frac73 r.
\end{aligned}	\]	Apply this inequality successively to the finite-dimensional	nilpotent algebras $\N,\N^{[3]},\ldots,\N^{[3^{m-1}]}$ to obtain	the second assertion.
\end{proof}

\subsection{A generic pairing and the radical filtration}
\label{subsec:generic-pairing}

Throughout this subsection, let $k$ be a perfect field of
characteristic $p>0$, and let $\N$ be a finite-dimensional
commutative associative nilpotent $k$-algebra. Fix
$q=p^r$, where $r\geq1$, and define
$B:=\N^{[q]}=\{x^q:x\in\N\}.$
Since the $q$th-power map is additive in characteristic $p$
and $k$ is perfect, $B$ is a $k$-subalgebra of $\N$.
Moreover, for every $i\geq1$,
$B^i=(\N^i)^{[q]}.$
Indeed, both sides are spanned by the products
$x_1^q\cdots x_i^q=(x_1\cdots x_i)^q$, with
$x_1,\ldots,x_i\in\N$.

\begin{definition}
The radical of a bilinear form
$B:V\times V\to L$ is
\(
\operatorname{rad}(B)
=\{x\in V:B(x,y)=0\text{ for all }y\in V\}.
\)
Equivalently, it is the kernel of the associated map
$V\to V^*$.
\end{definition}
\begin{lemma}\label{lem:generic}
There exist a perfect extension $L$ of $k$ and an
$L$-linear functional $\lambda:\N_L\to L$, where
$\N_L=\N\otimes_k L$, such that, for every $i\geq1$,
the radical of the symmetric bilinear form
\[\N_L^i\times\N_L^i\longrightarrow L,
\qquad (x,y)\longmapsto\lambda(xy)
\]
is contained in $\ker(\Fr^r|_{\N_L^i})$.
\end{lemma}

\begin{proof}
We may assume that $\N\neq0$. Choose a $k$-basis
$e_1,\ldots,e_d$ of $\N$, and let
$:=k(T_1,\ldots,T_d),$
where $T_1,\ldots,T_d$ are algebraically independent over $k$.
Define a $K$-linear functional
$\lambda_0:\N_K\to K$ by
$\lambda_0(e_j):=T_j.$
Thus $\lambda_0$ is the generic linear functional on $\N$.	
The key observation is that
\begin{equation*}
x\in\N_K,\quad \lambda_0(x^q)=0
\quad\Longrightarrow\quad x^q=0.	\tag{$\ast$}
\end{equation*}
	
To prove this, write
$x=\sum_{j=1}^d a_je_j$ where $ a_j\in K,$	and express the $q$th powers of the basis elements as
$e_j^q=\sum_{\nu=1}^d c_{\nu j}e_\nu,
 c_{\nu j}\in k.$
By additivity of the $q$th-power map,
$x^q=\sum_{\nu=1}^d
\left(\sum_{j=1}^d c_{\nu j}a_j^q\right)e_\nu.$
Set
$b_\nu=\sum_{j=1}^d c_{\nu j}a_j^q.$
Since $k$ is perfect, $b_\nu\in K^q$ for every $\nu$.
Consequently,
$\lambda_0(x^q)=\sum_{\nu=1}^d T_\nu b_\nu.$ We claim that $T_1,\ldots,T_d$ are linearly independent
over $K^q$. Recall that
$K^q=k(T_1^q,\ldots,T_d^q).$
Indeed, the monomials
$\{T_1^{a_1}\cdots T_d^{a_d}: 0\leq a_j<q\}$
form a basis of $K$ over $K^q$. In particular,	$T_1,\ldots,T_d$ are linearly independent over $K^q$.
Equivalently, a relation
$\sum_{\nu=1}^d T_\nu b_\nu=0,$ with $ b_\nu\in K^q,$
forces every $b_\nu$ to vanish. Thus
$\lambda_0(x^q)=0$ implies $b_\nu=0$ for all $\nu$,
and hence $x^q=0$. This proves $(\ast)$.
	
For each $i\geq1$, set
$V_i^0:=\N_K^i$
and let
$R_i^0:=	\{x\in V_i^0:\lambda_0(xV_i^0)=0\}$.
We claim that every element of $R_i^0$ has zero $q$th power.	Indeed, if $x\in R_i^0$, then
$x^{q-1}\in V_i^0,$
because $q-1\geq1$ and $V_i^0$ is an ideal of $\N_K$.
By the definition of $R_i^0$, we therefore have
$\lambda_0(x^q)
=\lambda_0(x\cdot x^{q-1})=0.$	It follows from $(\ast)$ that $x^q=0$.		Now let $L:=K^{\mathrm{perf}}$ be the perfect closure of $K$,	and let $\lambda$ be the scalar extension of $\lambda_0$.	Since ordinary powers commute with scalar extension,
$\N_L^i:=\N_K^i\otimes_K L.$
Moreover, the radical of a bilinear form is the kernel
of the associated linear map to the dual space. Hence the
radical of the extended pairing is precisely
$R_i^0\otimes_K L.$
Every element of $R_i^0$ has zero $q$th power. Since the	$q$th-power map is additive, every element of	$R_i^0\otimes_K L$ also has zero $q$th power: explicitly,	if $z=\sum_j a_jx_j$, with $a_j\in L$ and $x_j\in R_i^0$,
then
$z^q=\sum_j a_j^qx_j^q=0.$	Thus the radical of the pairing on $\N_L^i$ is contained	in $\ker(\Fr^r|_{\N_L^i})$, as desired.
\end{proof}

\begin{lemma}\label{lem:filtration}	With the notation of Lemma~\ref{lem:generic}, let
\[
\begin{aligned}
V_i&:=\N_L^i,\quad
J_i :=\{x\in V_i:x^q=0\},\\	R_i&:=\{x\in V_i:\lambda(xV_i)=0\},\
W_i:=\{x\in V_i:\lambda(x^q\N_L)=0\}.
\end{aligned}
\]
Then
$R_i\subseteq J_i\subseteq W_i$	and, for every $i\geq1$,
$\dim_L(W_i/R_i)\geq\dim_L(V_i^{[q]}) $.
\end{lemma}

\begin{proof}
The  first inclusion is in Lemma~\ref{lem:generic}. If $x\in J_i$, then $x^q=0$,
so $\lambda(x^q\N_L)=0$, proving $J_i\subseteq W_i$.
All the spaces involved are $L$-vector spaces. For example,
the condition $x^q=0$ is preserved under scalar
multiplication, and the same is true of the defining
condition for $W_i$, since the $q$th-power map is
$q$-semilinear.
Let
$b_i=\dim_L(V_i^{[q]}).$	Since $L$ is perfect, the $q$th-power map on $V_i$ has
image $V_i^{[q]}$ and kernel $J_i$. Thus the dimension
formula for a semilinear map gives
\begin{equation*}
b_i=\dim_LV_i-\dim_LJ_i.
\tag{+}
\end{equation*}
	
We prove the desired inequality by descending induction on
$i$. Since $\N_L$ is nilpotent, $V_i=0$ for all sufficiently
large $i$, and the assertion is then immediate. Suppose
that the assertion has been established for $i+1$.
Consider the intermediate annihilator
$U_i=\{x\in V_i:\lambda(xV_{i+1})=0\}.$	We first establish two useful relations:
\begin{equation*}
U_i\subseteq W_i,
\qquad
U_i\cap W_{i+1}=R_{i+1}.
\tag{$\dagger$}
\end{equation*}
	
For the first inclusion, let $x\in U_i$ and $y\in\N_L$.
Since $x\in V_i=\N_L^i$ and $q-1\geq1$, we have	\(
x^{q-1}y\in\N_L^{i(q-1)+1}
\subseteq\N_L^{i+1}=V_{i+1}.
\)
The definition of $U_i$ now gives
$\lambda(x^qy)=\lambda\bigl(x(x^{q-1}y)\bigr)=0.$
As this holds for every $y\in\N_L$, we obtain $x\in W_i$.
For the second equality in $(\dagger)$, observe that
$W_{i+1}\subseteq V_{i+1}\subseteq V_i$. Hence an element
$x\in U_i\cap W_{i+1}$ belongs to $V_{i+1}$ and satisfies
$\lambda(xV_{i+1})=0.$
This is precisely the condition that $x\in R_{i+1}$.
Conversely, if $x\in R_{i+1}$, then
$x\in W_{i+1}$ by the first inclusion of the lemma and
$x\in U_i$ by the definition of $U_i$.
This proves $(\dagger)$.
	
We also have $W_{i+1}\subseteq W_i$, because
$V_{i+1}\subseteq V_i$ and the defining condition
$\lambda(x^q\N_L)=0$ is the same for both spaces.
Consequently,
$U_i+W_{i+1}\subseteq W_i.$
Using the dimension formula for a sum of subspaces and
the induction hypothesis, we obtain
\begin{align*}
\tag{$\ddagger$}	\dim_L W_i
&\geq\dim_L(U_i+W_{i+1})\\
&=\dim_LU_i+\dim_LW_{i+1}
-\dim_L(U_i\cap W_{i+1})\\
&=\dim_LU_i+\dim_LW_{i+1}-\dim_LR_{i+1}\geq\dim_LU_i+b_{i+1}.
\end{align*}
We next compute $\dim_LU_i$ using the symmetry of the
pairing. Consider
$ 	V_i\times V_{i+1}\to L$ defined by $ (x,y)\mapsto\lambda(xy).$ Its left kernel is $U_i$. Its right kernel is	$R_i\cap V_{i+1}$. Indeed, an element $y\in V_{i+1}$	belongs to the right kernel precisely when	$\lambda(V_i y)=0$. By commutativity of multiplication,	this is equivalent to $\lambda(yV_i)=0$, which means	$y\in R_i$.
The ranks of a matrix and its transpose are equal.
	Applying this to the matrix of the above pairing gives
$$	\dim_LU_i
=\dim_LV_i-\dim_LV_{i+1}
+\dim_L(R_i\cap V_{i+1})\quad
(\star)
$$
	
Finally, we compare the radical $R_i$ with the Frobenius	kernel $J_i$. Since $R_i\subseteq J_i$ and
$J_i\cap V_{i+1}=J_{i+1},$	the natural map
$R_i/(R_i\cap V_{i+1})
\longrightarrow J_i/J_{i+1}$	induced by inclusion is injective. Therefore
\begin{equation*}		\dim_LR_i-\dim_L(R_i\cap V_{i+1})	\leq\dim_LJ_i-\dim_LJ_{i+1}.
\tag{$\star\star$}	\end{equation*}
	
We can now combine the preceding estimates. From	$(\ddagger)$ and $(\star)$, we obtain
\[\begin{aligned}
\dim_L(W_i/R_i)
 \geq b_{i+1}+\dim_LV_i-\dim_LV_{i+1}
 -\dim_LR_i+\dim_L(R_i\cap V_{i+1}).
\end{aligned}
\]
	Applying $(\star\star)$ yields
\[	\begin{aligned}	\dim_L(W_i/R_i)		&\geq b_{i+1}+\dim_LV_i-\dim_LV_{i+1}-\dim_LJ_i+\dim_LJ_{i+1}\\		&=b_{i+1}		+\bigl(\dim_LV_i-\dim_LJ_i\bigr)-\bigl(\dim_LV_{i+1}-\dim_LJ_{i+1}\bigr)\\		&=b_{i+1}+b_i-b_{i+1}=b_i,	\end{aligned}	\]
where the last equality uses $(+)$.
This completes the descending induction and proves
the lemma.
\end{proof}

\begin{theorem}\label{thm:main}
Let $\N$ be a finite-dimensional commutative associative
nilpotent algebra over a perfect field $k$ of characteristic	$p>0$. Let $q=p^r$, $r\geq1$, and let $B=\N^{[q]}$.
Then
$\dim_k(\N^j/B)\geq\dim_k B^j$ for $1\leq j\leq q.$	In particular,
$\dim_k\N\geq2\dim_k\N^{[q]}$
and
$\dim_k(\N^2/B)\geq\dim_k B^2.$
\end{theorem}

\begin{proof}
	
We first pass to the perfect extension $L$ provided by
Lemma~\ref{lem:generic}. This does not change the dimensions	of the spaces occurring in the statement. More precisely,	ordinary powers commute with scalar extension, and, since	$k$ is perfect, the $q$th powers of a $k$-basis of any	$\N^i$ span $(\N^i)^{[q]}$ over $k$ and span the corresponding	Frobenius image after extension to $L$.	Thus it suffices to prove the assertion over $L$.		We use the notation of Lemma~\ref{lem:filtration}, and	write $\N$ and $B$ for their scalar extensions to $L$.	Fix $1\leq j\leq q$ and define
$U:=\{x\in\N:\lambda(xV_j)=0\}.$
Since $B=\N^{[q]}\subseteq\N^q\subseteq\N^j=V_j$,
the quotient $V_j/B$ is well-defined.	
We first observe that
$U\subseteq W_1.$	Indeed, if $x\in U$ and $y\in\N$, then
$x^{q-1}y\in\N^q=V_q\subseteq V_j.$	Therefore
$\lambda(x^qy)=\lambda\bigl(x(x^{q-1}y)\bigr)=0.$	Since this holds for every $y\in\N$, we have $x\in W_1$.		We  consider the transpose map	\[	\Phi_j:\N\longrightarrow V_j^*,	\qquad	\Phi_j(x)(z)=\lambda(xz).\]
Its kernel is exactly $U$. Hence
$\dim_L\Phi_j(\N)=\dim_L\N-\dim_LU.$	
	On the other hand, consider the $q$-semilinear map
$D_\lambda:\N\longrightarrow V_j^*$ defined by
$D_\lambda(x)(z)=\lambda(x^qz).	$ 
Its kernel is $W_1$, since $V_j\subseteq\N$ and
the defining condition for $W_1$ is that
$\lambda(x^q\N)=0$.
Its image is $\Phi_j(B)$: indeed, $x^q$ ranges over $B$.
Since $L$ is perfect, the image of this semilinear map
is an $L$-vector space and the usual dimension formula applies.
Thus
$\dim_L\Phi_j(B)=\dim_L\N-\dim_LW_1.$ As $B\subseteq V_j$, we have
$\Phi_j(B)\subseteq\Phi_j(V_j).$
Moreover, the quotient
$\Phi_j(V_j)/\Phi_j(B)$ is an image of $V_j/B$
under the map induced by $\Phi_j$. Therefore
	\[
\begin{aligned}
(\ast):\quad		\dim_L(W_1/U)
		&=\dim_LW_1-\dim_LU=\dim_L\Phi_j(V_j)-\dim_L\Phi_j(B)\leq\dim_L(V_j/B).
	\end{aligned}
	\]

It remains to obtain a lower bound for the left-hand side.
Since $j\geq1$, we have
$W_j\subseteq W_1.$
Furthermore, $W_j\subseteq V_j$, and hence
$W_j\cap U=R_j.$	Indeed, an element of this intersection belongs to $V_j$	and annihilates $V_j$ under the pairing; this is precisely	the definition of $R_j$. Conversely, $R_j\subseteq W_j$	by Lemma~\ref{lem:filtration}, and $R_j\subseteq U$	by definition.		It follows that the inclusion $W_j\subseteq W_1$ induces	an injective map
$W_j/R_j\longrightarrow W_1/U.$
Apply this for the second inequality:  
	\[
	\dim_L(V_j^{[q]})
	\stackrel{\ref{lem:filtration}}	\leq\dim_L(W_j/R_j)
\leq\dim_L(W_1/U)\stackrel{(\ast)}\leq\dim_L(V_j/B).
	\]
	Since $V_j=\N^j$ and $V_j^{[q]}=B^j$, this is precisely
$\dim_L(\N^j/B)\geq\dim_L B^j.$
The desired inequality over $k$ follows by faithfully
extending scalars.
Finally, taking $j=1$ gives
$\dim_k(\N/B)\geq\dim_k B.$
Since $\N$ is a $k$-vector space containing $B$, this is
equivalent to
$\dim_k\N\geq2\dim_k B.$
Taking $j=2$ gives the second asserted inequality.
\end{proof}
\subsection{Characteristic two}
To the end of this subsection, $k$ is a field of characteristic two,  and
$B:=\mathcal{N}^{[2]}=\operatorname{span}_k\{x^2:x\in \mathcal{N}\}.$
\begin{corollary}\label{cor:eggert}
	In characteristic two, Eggert's conjecture holds. More
	generally, if $k$ is a perfect field of characteristic two
	and $q=2^r$, then
$q\dim_k\N^{[q]}\leq\dim_k\N.$
\end{corollary}

\begin{proof}
	Taking $q=2$ and $j=1$ in Theorem~\ref{thm:main} gives
$\dim_k\N\geq2\dim_k\N^{[2]}.$
Now apply the same inequality successively to the
finite-dimensional commutative associative nilpotent
algebras
$\{\N, \N^{[2]}, \N^{[2^2]}, \ldots,
\N^{[2^{r-1}]}\}.$
We obtain
\[\begin{aligned}
\dim_k\N
\geq2\dim_k\N^{[2]} \geq2^2\dim_k\N^{[2^2]} 
\geq\cdots \geq2^r\dim_k\N^{[2^r]}.
\end{aligned}
\]
Since $q=2^r$, the assertion follows.
\end{proof}

In order to present additional inequalities, we write
\[
e:=\dim_k(\mathcal{N}/\mathcal{N}^2),\qquad
r:=\dim_k B,\qquad
b:=\dim_k B^2,\qquad
c:=\dim_k(\mathcal{N}^2/B).
\]
Since Frobenius is additive and multiplicative, we have
$B^2=(\mathcal{N}^2)^{[2]}
\text{ and }  
B\subseteq \mathcal{N}^2.$
The restriction of Frobenius to $\mathcal{N}^2$, together with the induced surjective semilinear map
$\mathcal{N}/\mathcal{N}^2\longrightarrow B/B^2,$
gives
$r\leq e+b
\emph{ and } 
\dim_k \mathcal{N}=e+r+c.$

\begin{lemma}\label{lem:trilinear-bound}	Let $\lambda\in \mathcal{N}^*:=\operatorname{Hom}_k(\mathcal{N},k)$, and consider the Frobenius-semilinear map $D_\lambda:\mathcal{N}\longrightarrow \mathcal{N}^*$ defined by	$D_\lambda(x)(y);=\lambda(x^2y).$	If $V\subseteq\ker D_\lambda$ is an $k$-vector subspace, then the rank of the bilinear pairing	$	V\times \mathcal{N}^2\to k$ defined by $(x,z)\mapsto\lambda(xz)$	is at most $c$.
\end{lemma}

\begin{proof}	
	Consider the symmetric trilinear form
	$T_\lambda:\mathcal{N}\times \mathcal{N}\times \mathcal{N}\to k,
	\ \
	T_\lambda(x,y,z)=\lambda(xyz).$	For each $y,z\in \mathcal{N}$, the assignment $x\mapsto\lambda(xyz)$
	gives $T_\lambda(-,y,z):\mathcal{N}\to k$	is an element of $\mathcal{N}^*$. Define the following subspaces of $\mathcal{N}^*$:	
	\[\begin{aligned}	
		W_\lambda	
		&:=\operatorname{span}_k
		\{T_\lambda(-,y,z):y,z\in \mathcal{N} \},\\		U_\lambda		&:=\operatorname{span}_k\{T_\lambda(-,y,y):y\in \mathcal{N} \}.
	\end{aligned}\]	
	It is useful to interpret these spaces through the linear map	$	\Phi_\lambda:\mathcal{N}^2\longrightarrow \mathcal{N}^*, 	\Phi_\lambda(z)(x)=\lambda(xz).	$
	Since $\mathcal{N}^2$ is spanned by the products $yz$, we have
	$	W_\lambda=\operatorname{Im}\Phi_\lambda.$
	On the other hand, since $B$ is spanned by the squares $y^2$, we obtain	$	U_\lambda=\Phi_\lambda(B).$
	In particular, $U_\lambda\subseteq W_\lambda$.		The $\Phi_\lambda$  induces a surjective linear map $\mathcal{N}^2/B\longrightarrow W_\lambda/U_\lambda.$ 	Indeed, this map is given by	$z+B\longmapsto\Phi_\lambda(z)+U_\lambda,$	and it is well-defined because $\Phi_\lambda(B)=U_\lambda$.  Consequently,	$$
	(\ast):\quad	\dim_k W_\lambda-\dim_k U_\lambda	=\dim_k(W_\lambda/U_\lambda)	\leq\dim_k(\mathcal{N}^2/B)=c.$$		We next observe that $D_\lambda(x)=\Phi_\lambda(x^2)$	  for every $x\in \mathcal{N}.$	Since $k$ is perfect, every element of $B$ is an actual square in $\mathcal{N}$. Indeed, if	$	b=\sum_{i=1}^n\alpha_i x_i^2\in B,$	choose $\beta_i\in k$ with $\beta_i^2=\alpha_i$. Then, using the additivity of Frobenius,	$b=\sum_{i=1}^n(\beta_i x_i)^2	=(\sum_{i=1}^n\beta_i x_i)^2.$	It follows that $\operatorname{Im}D_\lambda	=\Phi_\lambda(B)	=U_\lambda.	$	Although $D_\lambda$ need not be $k$-linear, it is Frobenius-semilinear:	\[	D_\lambda(x+x')=D_\lambda(x)+D_\lambda(x'),	\qquad	D_\lambda(\alpha x)=\alpha^2D_\lambda(x).	\]	As $k$ is perfect, 	$$(+):\quad\dim_k\ker D_\lambda	=\dim_k \mathcal{N}-\dim_k U_\lambda.	$$	For a subspace $W\subseteq \mathcal{N}^*$, write $W^\perp=\{x\in \mathcal{N}:f(x)=0\text{ for every }f\in W\}$	for its annihilator in $R$. We claim that	$	W_\lambda^\perp\subseteq\ker D_\lambda.	$	Indeed, if $x\in W_\lambda^\perp$, then, since	$W_\lambda=\Phi_\lambda(\mathcal{N}^2)$, we have	$	\lambda(xz)=0$ for every $z\in \mathcal{N}^2.$	In particular, for every $y\in \mathcal{N}$, we may take $z=xy\in \mathcal{N}^2$, obtaining	$D_\lambda(x)(y)=\lambda(x^2y)=0.$	Thus $D_\lambda(x)=0$, as claimed.
	Since $W_\lambda\subseteq \mathcal{N}^*$, the usual annihilator dimension formula gives
	$\dim_k W_\lambda^\perp	=\dim_k \mathcal{N}-\dim_k W_\lambda.$
	Combining this with $(+)$  we obtain
	\[\begin{aligned}
		\dim_k(\ker D_\lambda/W_\lambda^\perp)	
		&=\dim_k\ker D_\lambda-\dim_k W_\lambda^\perp\\		
		&=(\dim_k \mathcal{N}-\dim_k U_\lambda)	-(\dim_k \mathcal{N}-\dim_k W_\lambda)\\		&=\dim_k W_\lambda-\dim_k U_\lambda \leq c,	\end{aligned}	\]
	where the last inequality follows from $(\ast)$. Thus	\[{		\dim_k(\ker D_\lambda/W_\lambda^\perp)		=\dim_k W_\lambda-\dim_k U_\lambda\leq c.}	\tag{$\dagger$}	\]
	Finally, consider the linear map induced by the bilinear pairing	$\Psi:V\longrightarrow(\mathcal{N}^2)^*$ via	$\Psi(x)(z)=\lambda(xz).$ Its kernel is	$	\ker\Psi=\{x\in V:\lambda(xz)=0	\text{ for every }z\in \mathcal{N}^2\}	 =V\cap W_\lambda^\perp	$	Consequently,
	$\operatorname{rank}\Psi	=\dim_k\bigl(V/(V\cap W_\lambda^\perp)\bigr).$	Since $V\subseteq\ker D_\lambda$, the natural map
	$V/(V\cap W_\lambda^\perp)	\longrightarrow	\ker D_\lambda/W_\lambda^\perp$	is injective. Therefore, by $(\dagger)$,
	$	\operatorname{rank}\Psi	\leq\dim_k(\ker D_\lambda/W_\lambda^\perp)	\leq c.$
\end{proof}

\begin{proposition}\label{prop:fifth-power}	One has
	$\dim_k\bigl(B^2/(B^2\cap \mathcal{N}^5)\bigr)	\leq\dim_k(\mathcal{N}^2/B).$
\end{proposition}

\begin{proof}
We may extend scalars to an algebraic closure of $k$. Indeed, if	$x_1,\ldots,x_d$ is an $k$-basis of $R$, the squares of these	elements span the Frobenius image after any perfect scalar extension.	Moreover, ordinary powers commute with extension of scalars, and	intersections of finite-dimensional vector subspaces are preserved	under field extension. Thus all the dimensions occurring in the	assertion are unchanged. We may therefore assume that $k$ is	algebraically closed, and in particular infinite.	We set	$a:=\dim_k\bigl(B^2/(B^2\cap \mathcal{N}^5)\bigr).$	If $a=0$, there is nothing to prove. Assume henceforth that $a>0$.	Since	$B^2=(\mathcal{N}^2)^{[2]},$	we can choose elements $u_1,\ldots,u_a\in \mathcal{N}^2$ such that	$u_1^2,\ldots,u_a^2$	are linearly independent modulo $\mathcal{N}^5$.
For every	$\lambda\in(\mathcal{N}/\mathcal{N}^5)^*,$	viewed as a linear functional on $\mathcal{N}$ vanishing on $\mathcal{N}^5$, we have	$\mathcal{N}^2\subseteq\ker D_\lambda.$	Indeed, if $x\in \mathcal{N}^2$ and $y\in \mathcal{N}$, then	$x^2y\in \mathcal{N}^5,$	and hence	$D_\lambda(x)(y)=\lambda(x^2y)=0.$	Applying Lemma~\ref{lem:trilinear-bound} with $V=\mathcal{N}^2$, we conclude that the bilinear pairing	$	\mathcal{N}^2\times \mathcal{N}^2\to k$ with  $(x,y)\mapsto\lambda(xy)$,
has rank at most $c$. In particular, its restriction to the subspace	$U:=\operatorname{span}_k\{u_1,\ldots,u_a\}$	has rank at most $c$.	The matrix of this restricted pairing with respect to the chosen basis	$u_1,\ldots,u_a$ is the symmetric matrix
$M_\lambda=	\bigl(\lambda(u_i u_j)\bigr)_{1\leq i,j\leq a}.$	We have therefore shown that	\[	\operatorname{rank}M_\lambda\leq c	\qquad\text{for every }\lambda\in(\mathcal{N}/\mathcal{N}^5)^*.	\]	We shall prove that $M_\lambda$ is nonsingular for at least one	choice of $\lambda$. This will give $a\leq c$.
To this end, let $E:=\mathcal{N}/\mathcal{N}^5$. Since the elements	$\overline{u_1^2},\ldots,\overline{u_a^2}$	are linearly independent in $E$, the corresponding coordinate	functions	$	X_i:E^*\to k$ defined b for $i\leq a$ by	$X_i(\lambda)=\lambda(u_i^2)$	are linearly independent. Extend them to a system of linear	coordinates	$\{	X_1,\ldots,X_a,X_{a+1},\ldots,X_N\}$	on $E^*$, where $N=\dim_k E$.	We regard the entries of $M_\lambda$ as linear polynomials in these	coordinates. Since	$\lambda(u_i^2)=X_i,$	the matrix has the form	\[M=	\begin{pmatrix}		X_1&L_{12}&\cdots&L_{1a}\\		L_{12}&X_2&\cdots&L_{2a}\\		\vdots&\vdots&\ddots&\vdots\\		L_{1a}&L_{2a}&\cdots&X_a	\end{pmatrix},	\]	where each $L_{ij}$ is a linear form in	$X_1,\ldots,X_N$. In particular, $M$ is a symmetric matrix	whose diagonal entries are the independent variables	$X_1,\ldots,X_a$.	We claim that	$\det M\neq0$	as a polynomial in $k[X_1,\ldots,X_N]$.	To see this, expand the determinant:	$M	=	\sum_{\sigma\in\mathfrak S_a}	\operatorname{sgn}(\sigma)	\prod_{i=1}^a m_{i,\sigma(i)},	$	where $m_{ij}$ denotes the $(i,j)$-entry of $M$.	Since $k$ has characteristic two, we have	$\operatorname{sgn}(\sigma)=1$ for every $\sigma\in\mathfrak S_a.$	Moreover, the symmetry of $M$ implies that the terms corresponding	to $\sigma$ and $\sigma^{-1}$ are equal. Indeed,	\[	\begin{aligned}		\prod_{i=1}^a m_{i,\sigma(i)}	&=\prod_{i=1}^a m_{\sigma(i),i}=\prod_{i=1}^a m_{i,\sigma^{-1}(i)}.	\end{aligned}	\]	Thus, whenever $\sigma\neq\sigma^{-1}$, the two corresponding	terms cancel in characteristic two. 	It follows that only involutions, namely permutations satisfying	$\sigma^2=\operatorname{id}$, can contribute to the determinant.	Every involution is a product of disjoint transpositions and fixed	points.	The identity permutation contributes the monomial	$$(\ast):\quad	m_{11}m_{22}\cdots m_{aa}	=X_1X_2\cdots X_a.	$$	We show that no other involution contributes this squarefree monomial.	Let $\sigma\neq\operatorname{id}$ be an involution. Then $\sigma$	contains at least one transposition, say $(i\,j)$. The corresponding	term in the determinant contains the factor	$m_{ij}m_{ji}=L_{ij}^2.$	More generally, the entire term has the form	$$(+):\quad	\prod_{k\in\operatorname{Fix}(\sigma)}X_k	\prod_{(i\,j)\text{ a transposition of }\sigma}L_{ij}^2.	$$	Now write an arbitrary linear form as	$L=\alpha_1X_1+\cdots+\alpha_NX_N.$	Since $k$ has characteristic two,	$L^2=\alpha_1^2X_1^2+\cdots+\alpha_N^2X_N^2.$	In particular, every monomial occurring in $L^2$ has at least one	variable with exponent at least two. The same is consequently true	of every monomial occurring in the product in $(+)$. Thus no	nonidentity involution can contribute the squarefree monomial	$X_1X_2\cdots X_a$.	Together with $(\ast)$, this proves that the coefficient of	$X_1X_2\cdots X_a$ in $\det M$ is exactly $1$. Hence	$\det M\neq0$	as a polynomial.	Since $k$ is infinite, a nonzero polynomial on the finite-dimensional	vector space $E^*$ cannot vanish at every point. Therefore there	exists some	$\lambda\in E^*=(\mathcal{N}/\mathcal{N}^5)^*$	such that	$\det M_\lambda\neq0.$	For this choice of $\lambda$, the matrix $M_\lambda$ is	nonsingular, and hence	$\operatorname{rank}M_\lambda=a.$	On the other hand, we observed that	$\operatorname{rank}M_\lambda\leq c.$	We conclude that	$a\leq c,$	which proves	$\dim_k\bigl(B^2/(B^2\cap \mathcal{N}^5)\bigr)	\leq\dim_k(\mathcal{N}^2/B).$	
\end{proof}

\begin{corollary}\label{prop:index-bound-two}
	Suppose $\mathcal{N}\ne0$, and let $s$ be such that $\mathcal{N}^s\ne0$ and $\mathcal{N}^{s+1}=0$.
	Then
	$\dimF(\mathcal{N}^2/\mathcal{N}^{[2]})\geq \left\lfloor\frac{s}{2}\right\rfloor-1. $
	In particular, $\mathcal{N}^2=\mathcal{N}^{[2]}$ implies $\mathcal{N}^4=0$.
\end{corollary}

\begin{proof}
	We may assume $s\geq4$, as otherwise the bound is immediate.
	let $i=\lceil s/2\rceil$. Choose $a_1,\ldots,a_s\in \mathcal{N}$ such that
	$a_1\cdots a_s\ne0$, and take $\lambda\in \mathcal{N}^*$ with
	$\lambda(a_1\cdots a_s)\ne0$. Since $2i+1\geq s+1$, we have
	$\mathcal{N}^i\subseteq\ker D_\lambda$. For $i\leq j\leq s-2$, let
	\[
	u_j=a_1\cdots a_j\in \mathcal{N}^i,\qquad
	v_j=a_{j+1}\cdots a_s\in \mathcal{N}^2.
	\]
	The matrix $(\lambda(u_jv_k))_{i\leq j,k\leq s-2}$ is upper
	triangular with all diagonal entries equal to the nonzero scalar
	$\lambda(a_1\cdots a_s)$. Indeed, if $j>k$, then
	$u_jv_k\in \mathcal{N}^{s+j-k}=0$. This matrix has rank
	$s-1-i=\lfloor s/2\rfloor-1$. Apply Lemma~\ref{lem:trilinear-bound}
	with $V=\mathcal{N}^i$ to obtain the desired inequality.
	Finally, suppose that $\mathcal{N}^2=\mathcal{N}^{[2]}$. Then
	$\dim_k(\mathcal{N}^2/\mathcal{N}^{[2]})=0,$
	and the inequality established above gives
	$0\geq \left\lfloor\frac{s}{2}\right\rfloor-1.$
	Hence $s\leq3$. By the definition of $s$, we have $\mathcal{N}^{s+1}=0$, and therefore $\mathcal{N}^4=0$. The conclusion is also clear when $R=0$.
\end{proof}

\subsection{Toward higher characteristic} We use the following elementary form of the one-dimensional layer
argument. The existence of an element of full nilpotency class under
this hypothesis also follows from Amberg and Kazarin
\cite[Theorem~1.4(i)]{AK}.

\begin{lemma}\label{lem:tail}	Let $\mathcal N$ be a finite-dimensional commutative	associative nilpotent algebra over a field $k$. Let
$h_i=\dim_k(\mathcal N^i/\mathcal N^{i+1}),$
and let $s$ be the largest integer such that	$\mathcal N^s\ne0$.	If $h_j=1$ and $s>j$, then there exists $x\in\mathcal N$	such that
$\mathcal N^i	=\langle x^i,x^{i+1},\ldots,x^s\rangle_k$ for $j\le i\le s$.	In particular, $x^j,\ldots,x^s$ are linearly independent.
\end{lemma}

\begin{proof}	Consider the associated graded algebra
$G:=\operatorname{gr}_{\mathcal N}(\mathcal N)	=\bigoplus_{i\ge1}G_i,$ where	$G_i:=\mathcal N^i/\mathcal N^{i+1}.$
Define $:V=G_1$. Since $G$ is generated by $V$, every	element of $G_i$ is a linear combination of products of	$i$ elements of $V$.
By hypothesis, $G_j$ is one-dimensional. Choose a	nonzero product
$g=z_1z_2\cdots z_j\ne0,$
so that $G_j=kg$ where 	 $z_1,\ldots,z_j\in V$.	
For every $v\in V$, the element	$vz_2\cdots z_j$ belongs to $G_j$, and hence is a	scalar multiple of $g$. It follows that $vg$ is a	scalar multiple of $z_1g$. Since	$G_{j+1}=VG_j\ne0$, we necessarily have $z_1g\ne0$.	Consequently, there is a nonzero linear functional
$\ell:V\longrightarrow k$	such that	\[	vg=\ell(v)z_1g	\qquad\text{for every }v\in V.	\]	Choose $u\in V$ with $\ell(u)=1$. Then	$ug=z_1g\ne0.$ We claim that every product of $j$ elements of $V$	is a scalar multiple of $u^j$. Indeed, let	$v\in\ker\ell$ and let $v_2,\ldots,v_j\in V$.	By associativity and commutativity,	\[	u(vv_2\cdots v_j)	=v(uv_2\cdots v_j)=0\quad(\ast)	\]	because $uv_2\cdots v_j\in G_j=kg$ and $vg=\ell(v)z_1g=0$.	On the other hand, multiplication by $u$ defines an	injective map	$G_j\longrightarrow G_{j+1},$	since $G_j=kg$ and $ug\ne0$.	Therefore by $(\ast)$ we have $vv_2\cdots v_j=0.$	Now every element $w\in V$ can be written as	$w=\alpha u+v$, where $\alpha\in k$ and	$v\in\ker\ell$. Expanding any product of $j$ elements	of $V$, all terms containing a factor from	$\ker\ell$ vanish by $(\ast)$.	Thus every such product is a scalar multiple of $u^j$.	Since $G_j\ne0$, we conclude that
$G_j=ku^j$, $ u^j\ne0.$
We now proceed by induction. Suppose that	$G_i=ku^i$ for some $i\ge j$. Since $G$ is generated	by $V$, we have
$G_{i+1}=VG_i=V(ku^i)=ku^{i+1}.$	Moreover, $G_{i+1}\ne0$ as long as $i+1\le s$.	Indeed, if $\mathcal N^{i+1}	=\mathcal N^{i+2}\ne0$, nilpotence would imply	$\mathcal N^{i+1}=0$.	Consequently,
$G_i=ku^i\ne0$ 
for $j\le i\le s.$ Choose $x\in\mathcal N$ whose image in	$\mathcal N/\mathcal N^2=V$ is $u$.	Then the initial form of $x^i$ in $G_i$ is $u^i$.	In particular, $x^i$ generates	$\mathcal N^i/\mathcal N^{i+1}$ for every	$j\le i\le s$.
Starting with $\mathcal N^{s+1}=0$ and proceeding	downward, we obtain	\[	\mathcal N^i	=kx^i+\mathcal N^{i+1}	=\langle x^i,x^{i+1},\ldots,x^s\rangle_k	\]	for every $j\le i\le s$.
Finally, the elements $x^j,\ldots,x^s$ are linearly	independent: in any nontrivial linear relation, take	the smallest exponent with nonzero coefficient.	Passing to the corresponding graded component gives	a nonzero scalar multiple of $u^i$, a contradiction.	This proves the lemma.
\end{proof}

\begin{lemma}\label{lem:socle}	Under the hypotheses of Lemma~\ref{lem:tail}, set
$C:=\langle x,x^2,\ldots,x^s\rangle_k,$ and 
$I:=\operatorname{Ann}_{\mathcal N}(\mathcal N^j).$	Then $\mathcal N=C+I$ and	\[	I^{j+1}=0,\qquad I^j\subseteq kx^s.
\]	In particular, for every power $Q$ of $p$ with $Q>j$,
$\dim_k\mathcal N^{[Q]}	=\left\lfloor\frac{s}{Q}\right\rfloor.$
If $j$ itself is a power of $p$, then
$\mathcal N^{[j]}=C^{[j]}+I^{[j]}$ and $I^{[j]}\subseteq kx^s.$
\end{lemma}

\begin{proof}	We first show that $\mathcal N=C+I$.	Let $z\in\mathcal N$. Since $zx^j\in\mathcal N^{j+1}$,	Lemma~\ref{lem:tail} gives a polynomial $f(T)\in k[T]$	with zero constant term such that
$zx^j=f(x)x^j.$	Thus $(z-f(x))x^j=0$. Since
$\mathcal N^j	=\langle x^j,x^{j+1},\ldots,x^s\rangle_k,$	it follows that $z-f(x)$ annihilates all of $\mathcal N^j$.	Hence $z-f(x)\in I$, and therefore	$\mathcal N=C+I$.
Next, since $I\subseteq\mathcal N$, we have
$I^{j+1}=I I^j\subseteq I\mathcal N^j=0.$	We claim more precisely that $I^j\subseteq kx^s$.	Indeed, let $y\in I$. For every $z\in\mathcal N$,	we have $zy^{j-1}\in\mathcal N^j$, and consequently
$zy^j=y(zy^{j-1})=0.$	Thus $y^j$ belongs to the socle of $\mathcal N$.	In particular, $xy^j=0$. On the other hand,	$y^j\in\mathcal N^j$, so we may write
$y^j=\sum_{i=j}^s a_i x^i.$	Multiplication by $x$ gives	\[
0=xy^j=\sum_{i=j}^{s-1}a_i x^{i+1}.	\]	Since $x^{j+1},\ldots,x^s$ are linearly independent,	we obtain $a_j=\cdots=a_{s-1}=0$. Hence	$y^j\in kx^s$, proving the claim.
Now let $Q=p^r>j$. Since the $Q$-th power map is	additive, the decomposition $\mathcal N=C+I$ yields
$\mathcal N^{[Q]}=C^{[Q]}+I^{[Q]}.$	For every $y\in I$, the preceding assertion gives	$y^j\in kx^s$. Since $x^s\mathcal N=0$ and $Q>j$,	we obtain
$y^Q=y^j y^{Q-j}=0.$	Therefore $I^{[Q]}=0$, and hence	$
\mathcal N^{[Q]}=C^{[Q]}.$
Writing an arbitrary element of $C$ as	$c=\sum_{i=1}^s a_i x^i$, we have
$c^Q=\sum_{i=1}^s a_i^Q x^{iQ}.$	Since $k$ is perfect, it follows that	\[
C^{[Q]}
=\langle x^Q,x^{2Q},\ldots,
x^{\lfloor s/Q\rfloor Q}\rangle_k.	\]
These elements are linearly independent, since they	are distinct powers of $x$ with distinct radical orders.	Consequently,
$\dim_k\mathcal N^{[Q]}=\dim_k C^{[Q]}
=\left\lfloor\frac{s}{Q}\right\rfloor.$		Finally, if $j$ is a power of $p$, the same additivity	of the Frobenius map gives
$\mathcal N^{[j]}=C^{[j]}+I^{[j]}.$	The already established inclusion $I^j\subseteq kx^s$	then gives $I^{[j]}\subseteq kx^s$, as required.
\end{proof}

\begin{theorem}\label{thm:main}	If $h_q\le1$, then $\dim_k\N\ge q\dim_k\N^{[q]}$.	In particular, in characteristic five the full coefficient $5$ holds	whenever $h_5\le1$. In this case, if $\N\ne0$, then for every $a\ge2$,
$\dim_k\N^{[5^a]}=\left\lfloor s/5^a\right\rfloor .$
\end{theorem}

\begin{proof} 	The assertion is clear if $\mathcal N=0$. Suppose	$\mathcal N\ne0$.
First, if $h_q=0$, then	$\mathcal N^q=\mathcal N^{q+1}$. By nilpotence,	this forces $\mathcal N^q=0$, and hence	$\mathcal N^{[q]}=0$. Thus the desired inequality	is immediate.		Next, suppose that $s=q$ and $h_q=1$. In this case,	$\dim_k\mathcal N^q=1$, and consequently	$\dim_k\mathcal N^{[q]}\leq1$. If	$\mathcal N^{[q]}\ne0$, choose $y\in\mathcal N$	such that $y^q\ne0$. We claim that	$y,y^2,\ldots,y^q$ are linearly independent.	Indeed, suppose
$a_1y+a_2y^2+\cdots+a_qy^q=0.$	If $i$ is the smallest index for which $a_i\ne0$,	multiplication by $y^{q-i}$ gives	$a_i y^q=0$, since $\mathcal N^{q+1}=0$.	This is a contradiction. Hence	$\dim_k\mathcal N\geq q$, proving the assertion	in this case.	We may therefore assume that $s>q$ and $h_q=1$.	Apply Lemma~\ref{lem:socle} with $j=q$. We obtain	\[	\mathcal N=C+I,	\qquad	C=\langle x,x^2,\ldots,x^s\rangle_k,	\qquad	I=\operatorname{Ann}_{\mathcal N}(\mathcal N^q),	\]	and
$I^q\subseteq kx^s.$	Since $q$ is a power of $p$, the Frobenius map is	additive. Thus
$\mathcal N^{[q]}=C^{[q]}+I^{[q]}.$
By Lemma~\ref{lem:socle},
\[	C^{[q]}	=\langle x^q,x^{2q},\ldots,	x^{\lfloor s/q\rfloor q}\rangle_k,	\qquad	I^{[q]}\subseteq kx^s.	\]	In particular, $I^{[q]}$ has dimension at most one.
If $I^{[q]}\ne0$, choose $y\in I$ with $y^q\ne0$.	Then $I^{[q]}=ky^q$. If $I^{[q]}=0$, let $y=0$.	Let $S$ be the nonunital $k$-subalgebra of	$\mathcal N$ generated by $x$ and $y$.
We claim that
$S^{[q]}=\mathcal N^{[q]}.$	Indeed, since $S\subseteq\mathcal N$, we have	$S^{[q]}\subseteq\mathcal N^{[q]}$. Conversely,	every generator $x^{mq}$ of $C^{[q]}$ belongs to	$S^{[q]}$, since $x^{mq}=(x^m)^q$ and $x^m\in S$.	Moreover, if $I^{[q]}\ne0$, then	$y^q$ generates $I^{[q]}$ and belongs to	$S^{[q]}$. Thus the reverse inclusion follows.	For $i\geq0$, let
$S_i:=S^{[p^i]}.$	Since $S$ is generated by $x$ and $y$, the algebra	$S_i$ is generated by $x^{p^i}$ and $y^{p^i}$.	Here we use the additivity and multiplicativity	of Frobenius, together with the perfection of $k$.	In particular, every $S_i$ is again a	finite-dimensional nilpotent commutative	associative algebra generated by at most two	elements.
Korbel\'a\v{r}'s two-generator theorem therefore	applies to each $S_i$, giving
$\dim_k S_i\geq p\dim_k S_{i+1}$	Iterating these inequalities, we obtain	\[	\dim_k S\geq p^r\dim_k S^{[p^r]}	=q\dim_k S^{[q]}.	\]	Since $S\subseteq\mathcal N$ and	$S^{[q]}=\mathcal N^{[q]}$, it follows that	\[	\dim_k\mathcal N	\geq\dim_k S	\geq q\dim_k S^{[q]}	=q\dim_k\mathcal N^{[q]}.	\]
	This proves the first assertion.
Finally, suppose that $p=5$, $h_5\leq1$, and	$\mathcal N\ne0$. If $h_5=0$, then	$\mathcal N^5=0$, so $s<5$ and	$\mathcal N^{[5^a]}=0$ for every $a\geq2$.	If $h_5=1$ and $s\leq5$, the same conclusion	holds. In both cases,	$\dim_k\mathcal N^{[5^a]}	=\left\lfloor\frac{s}{5^a}\right\rfloor=0.$	If $h_5=1$ and $s>5$, apply	Lemma~\ref{lem:socle} with $j=5$ and	$Q=5^a>5$. We obtain $\dim_k\mathcal N^{[5^a]}	=\left\lfloor\frac{s}{5^a}\right\rfloor,$	as desired.
\end{proof}
 
\begin{corollary}\label{cor:equality}	Suppose $h_q=1$, $s\ge2q-1$, and
$\dim_k\mathcal N^{[q]}>
\left\lfloor\frac{s}{q}\right\rfloor.$	Then $q\nmid s$ and
$\dim_k\mathcal N\ge s+q-1.$	In particular, equality in Eggert's inequality in this	case forces	\[	s\equiv1\pmod q	\qquad\text{and}\qquad	\dim_k\mathcal N=s+q-1.	\]
\end{corollary}

\begin{proof}	By Lemma~\ref{lem:socle}, we have
$\mathcal N=C+I, 	C=\langle x,x^2,\ldots,x^s\rangle_k.$ Also,
$\mathcal N^{[q]}=C^{[q]}+I^{[q]}$ and $ I^{[q]}\subseteq kx^s.$
Since
$\dim_k C^{[q]}=\left\lfloor\frac{s}{q}\right\rfloor$ and the dimension of $\mathcal N^{[q]}$ is strictly	larger, we must have $I^{[q]}=kx^s$. Thus we may	choose $y\in I$ such that
$y^q=x^s.$	If $q\mid s$, then $x^s=(x^{s/q})^q\in C^{[q]}$,	which would imply $\mathcal N^{[q]}=C^{[q]}$,	a contradiction. Hence $q\nmid s$.
We next determine the intersection $C\cap I$.	Since	\[	\mathcal N^q	=\langle x^q,x^{q+1},\ldots,x^s\rangle_k,	\]	an element $c\in C$ belongs to $I$ if and only if	$cx^q=0$. Indeed, if $cx^q=0$, then	$cx^i=(cx^q)x^{i-q}=0$ for every $i\ge q$.	Writing
$c=\sum_{i=1}^s a_i x^i$	we obtain
$cx^q=\sum_{i=1}^{s-q}a_i x^{i+q}.$	Since $x^{q+1},\ldots,x^s$ are linearly independent,	this vanishes precisely when	$a_1=\cdots=a_{s-q}=0$. Therefore
$C\cap I	=\langle x^{s-q+1},\ldots,x^s\rangle_k.$	In particular, $\dim_k(C\cap I)=q$.		Now the hypothesis $s\ge2q-1$ gives	$s-q+1\ge q$, and hence $
C\cap I\subseteq\mathcal N^q.$	Since $y\in I=\operatorname{Ann}_{\mathcal N}	(\mathcal N^q)$, it follows that	$y(C\cap I)=0.$ Also, $y^q=x^s\ne0$ and $x^s\mathcal N=0$,	so
$y^{q+1}=0.$
	
We claim that $y,y^2,\ldots,y^{q-1}$ are linearly	independent modulo $C$. Suppose otherwise. Then	there are scalars $a_1,\ldots,a_{q-1}\in k$,	not all zero, such that
$\sum_{t=1}^{q-1}a_t y^t\in C.$	Since $y\in I$ and $I$ is an ideal, the same	element belongs to $I$. Thus
$\sum_{t=1}^{q-1}a_t y^t\in C\cap I.$	Let $i$ be the smallest index such that $a_i\ne0$.	Multiplying the preceding relation by $y^{q-i}$,	and using $y^{q+1}=0$, gives
$a_i y^q=0,$	because multiplication by $y$ annihilates $C\cap I$.	This contradicts $a_i\ne0$ and $y^q=x^s\ne0$.	Therefore the images of	$y,y^2,\ldots,y^{q-1}$ in $\mathcal N/C$	are linearly independent.
	
As $x,x^2,\ldots,x^s$ form a basis of $C$, we	conclude that
$\dim_k\mathcal N	\ge\dim_k C+(q-1)	=s+q-1.$	Finally, suppose equality holds in Eggert's inequality.	Since	$\dim_k\mathcal N^{[q]}	=\left\lfloor\frac{s}{q}\right\rfloor+1,$	we have	$\dim_k\mathcal N	=q(\left\lfloor\frac{s}{q}\right\rfloor+1).$	Combining this with the lower bound just established,	$s+q-1	\le q(\left\lfloor\frac{s}{q}\right\rfloor+1).$	Write $s=mq+t$, where $0\le t<q$. The last inequality	becomes $t\le1$. Since $q\nmid s$, we have $t\ne0$,	and therefore $t=1$. Hence
$s\equiv1\pmod q.$	Substituting this into the equality in Eggert's	inequality gives
$\dim_k\mathcal N=q(m+1)=s+q-1.$	This completes the proof.
\end{proof}

\begin{example}	The possible extra socle generator occurs in the binomial family	from the manuscript. In characteristic $5$, take $m\ge1$ and let	$\N=(x,y)$ in	\[	k[X,Y]/(XY,\ Y^5-X^{5m+1},\ X^{5m+2}).	\]	A basis of $\N$ is $x,\ldots,x^{5m+1},y,\ldots,y^4$.	Indeed the relations give these normal forms, and the only overlap	between $XY$ and $Y^5$ reduces to $X^{5m+2}=0$.	Here $h_5=1$, and $\N^{[5]}$ has basis	$x^5,x^{10},\ldots,x^{5m},x^{5m+1}$. Thus	$\dim_k\N=5m+5=5\dim_k\N^{[5]}$.	The extra power $y^5=x^{5m+1}$ lies in $\N^6$.
\end{example}
\iffalse
\begin{corollary}
	Every counterexample in characteristic five has $h_5\ge2$,
	$\dim_k\N^{[5]}\ge5$, and $\dim_k\N\ge21$.
\end{corollary}

\begin{proof}
	The first assertion follows from Theorem~\ref{thm:main}.
	For any prime $p$, the small-image theorem of Amberg and Kazarin
	applies when $\dim_k\N^{[p]}\le4$ (see \cite[\S6]{Bergman}).
	If the image dimension is $b>4$, pass to successive quotients by
	one-dimensional ideals in the annihilator. Such an ideal exists in
	every nonzero nilpotent quotient. At each step the Frobenius image
	is the image of the preceding one under the quotient map, so its
	dimension drops by at most one. A quotient of image dimension four
	is reached after at least $b-4$ steps. Its dimension is at least
	$4p$, giving $\dim_k\N\ge4p+b-4$. Now take $p=5$.
\end{proof}

\fi

We retain the notation of Theorem~\ref{thm:main}, and let
$R=k\oplus\N$ and $\mathfrak m=\N$. Throughout this section $q=p^r$,
$r\ge1$, and $s\ge q$.

\begin{lemma}\label{lem:numerical-layer}	The following conditions are equivalent:	\begin{enumerate}		\item $h_q=1$;		\item $\mathfrak m^q$ is a nonzero principal ideal of $R$;		\item $h_i=1$ for some $1\le i\le q$.	\end{enumerate}	In particular, either of the numerical conditions	\[	\dim_k(R/\mathfrak m^{q+1})\le 2q,	\qquad\text{or}\qquad	\dim_k\mathcal N\le s+q-1	\]	implies $h_q=1$.
\end{lemma}

\begin{proof}	Since $R$ is an Artinian local ring with maximal ideal	$\mathfrak m$, Nakayama's lemma gives	\[	\mu_R(\mathfrak m^q)	=\dim_k(\mathfrak m^q/\mathfrak m\mathfrak m^q)	=\dim_k(\mathfrak m^q/\mathfrak m^{q+1})	=h_q.	\]	Thus $h_q=1$ if and only if $\mathfrak m^q$ is a nonzero	principal ideal. This proves the equivalence of (1) and (2).
We next prove the equivalence with (3). The associated graded	ring
$G=\operatorname{gr}_{\mathfrak m}(R)
=\bigoplus_{i\ge0}\mathfrak m^i/\mathfrak m^{i+1}$	is a standard graded $k$-algebra, and its Hilbert function is	$H_G(i)=h_i$. By Macaulay's theorem, if $h_i=1$ for some	$i\ge1$, then
$h_{i+1}\le 1.$	Indeed, the Macaulay growth bound in this case is	$h_{i+1}\le 1^{\langle i\rangle}=1$ (see \cite[Theorem 4.2.10]{BH}).	Iterating this inequality gives $h_q\le1$ whenever	$h_i=1$ for some $i\le q$. Since $s\ge q$, we have	$\mathfrak m^q\ne0$, and Nakayama's lemma therefore gives	$h_q>0$. Hence $h_q=1$. This proves (3) implies (1).	The converse is immediate by taking $i=q$.
	
Finally, suppose that $h_q\ge2$. The implication just proved	shows that $h_i\ne1$ for every $1\le i\le q$. Since	$\mathfrak m^i\ne0$ for $i\le s$, Nakayama's lemma gives	$h_i>0$ in these degrees. Consequently,
$h_i\ge2$ for $1\le i\le q.$	Using $0\to \mathfrak m^n/ \mathfrak m^{n+1} \to  R/ \mathfrak m^{n+1}\to R/ \mathfrak m^n  \to 0$, and an easy induction, we have
$\dim_k(R/\mathfrak m^{q+1})	=1+\sum_{i=1}^q h_i,$	we obtain
$	\dim_k(R/\mathfrak m^{q+1})\ge 1+2q=2q+1.$
Similarly, since	$\dim_k\mathcal N=\sum_{i=1}^s h_i$ and $h_i\ge1$	for $1\le i\le s$, we get	\[
\begin{aligned}
\dim_k\mathcal N	&=\sum_{i=1}^s h_i 	&=\sum_{i=1}^q h_i+\sum_{i=q+1}^s h_i 	&\ge 2q+(s-q) 	&=s+q.
\end{aligned}
\]
Thus, if either	$\dim_k(R/\mathfrak m^{q+1})\le2q$ or	$\dim_k\mathcal N\le s+q-1$, we must have $h_q<2$.	Since $h_q>0$, it follows that $h_q=1$.
\end{proof}

\begin{corollary}	Eggert's inequality holds at $q$ if $\dim_k\N\le s+q-1$.	In particular, in characteristic five, if $s\ge5$ and	$\dim_k\N\le s+4$, then $\dim_k\N\ge5\dim_k\N^{[5]}$.
\end{corollary}
\begin{proof}
	Combine Lemma~\ref{lem:numerical-layer} with Theorem~\ref{thm:main}.
\end{proof}

\begin{example}	If $R$ is stretched, i.e., $\mathfrak m^2$ is principal, then	$h_q=1$ for $2\le q\le s$. More generally, for an almost stretched	Artinian Gorenstein ring with Hilbert function	\[	(1,e,\underbrace{2,\ldots,2}_{t-1},	\underbrace{1,\ldots,1}_{s-t}),	\]	we have $h_q=1$ for $t<q\le s$. In particular, if $t<p$, the	inequality holds for every positive power of $p$ (the case $q>s$	being trivial).
\end{example}

\begin{lemma}\label{lem:orthogonal}	Suppose $x\in\N$ and $x^q\ne0$. If $\N^q\subseteq Rx^q$,	then $h_q=1$. In particular, this holds if $\N=Rx+I$, where	$I$ is an ideal with $xI=0$ and $I^q\subseteq Rx^{q+1}$.
\end{lemma}
\begin{proof}	In the first case $\N^q=Rx^q$. In the second case,	$\N^q=Rx^q+I^q=Rx^q$. Apply Lemma~\ref{lem:numerical-layer}.
\end{proof}

\begin{example}[Connected sums]
Let $A=k[X]/(X^{s+1})$ and let $B$ be an Artinian Gorenstein local	$k$-algebra with residue field $k$, maximal ideal $\mathfrak n$,	and socle degree $t$, where $1\le t\le q<s$.	Choose a generator $\delta$ of its socle and set	\[	R=(A\times_k B)/((x^s,-\delta)).	\]	The ideal being factored out is the one-dimensional space spanned	by $(x^s,-\delta)$, since both entries are socle elements.	The natural maps of $A$ and $B$ into $R$ are injective.	Writing $\N$ for the maximal ideal of $R$, mixed products vanish,	and $\mathfrak n^q$ is either zero or $k\delta$. Since $\delta=x^s$	in $R$, we obtain	\[	\N^q=\langle x^q,\ldots,x^s\rangle_k,	\qquad \N^{q+1}=\langle x^{q+1},\ldots,x^s\rangle_k.	\]	Thus $h_q=1$, and Theorem~\ref{thm:main} applies.
For a concrete family, take $q\ge2$, $s>q$, and $e\ge1$, and set	\[	R=k[X,Y_1,\ldots,Y_e]/	(X^{s+1},XY_i,Y_iY_j\ (i\ne j),Y_i^q-X^s\ (1\le i\le e)),	\]	where all mixed-product relations are imposed for the indicated indices.	A basis of $\N$ consists of $x,\ldots,x^s$ and	$y_i,\ldots,y_i^{q-1}$ for $1\le i\le e$; this also follows from	the connected sum construction with	$B=k[Y_1,\ldots,Y_e]/(Y_iY_j\ (i\ne j),Y_i^q-Y_1^q,Y_i^{q+1})$.	Indeed, $B$ has socle spanned by $y_1^q$.	The Hilbert function of $R$ is	\[	(1,\underbrace{e+1,\ldots,e+1}_{q-1},	\underbrace{1,\ldots,1}_{s-q+1}).	\]	Moreover, by additivity of Frobenius,	\[	\dim_k\N=s+e(q-1),\qquad	\dim_k\N^{[q]}=\lfloor s/q\rfloor+	\begin{cases}0&q\mid s,\\1&q\nmid s.\end{cases}
\]	Thus the hypothesis $h_q=1$ is compatible with arbitrarily large	embedding dimension. For $q=5$, this gives examples with Hilbert	function $(1,e+1,e+1,e+1,e+1,1,\ldots,1)$.
\end{example}

We retain the notation above. The following results do not require
$h_q=1$. We distinguish applications of known theorems from elementary
sufficient conditions obtained by reduction to them.

\begin{theorem}\label{thm:twoimage}	Suppose that $\mathcal N$ is standard graded. If $h_p\le2$,	then Eggert's inequality holds for every $q=p^r$.	More generally, for an arbitrary finite-dimensional	commutative nilpotent $k$-algebra $\mathcal N$, it suffices	that $\mathcal N^{[p]}$ be generated as a $k$-algebra by	at most two elements.
\end{theorem}

\begin{proof}	We first show that, under either hypothesis,	$\mathcal N^{[p]}$ is generated by at most two elements.	This is already assumed in the second case. In the standard	graded case, write
$\mathcal N=\bigoplus_{i\ge1}\mathcal N_i.$	Since $\mathcal N$ is generated by $\mathcal N_1$, its	Frobenius image $\mathcal N^{[p]}$ is generated by the	$p$th powers of elements of $\mathcal N_1$. These powers	belong to $\mathcal N_p$. Moreover, since $k$ is perfect,	their $k$-linear span has dimension at most
$\dim_k\mathcal N_p=h_p\le2.$	Thus $\mathcal N^{[p]}$ is generated by at most two elements.	We now explain how to apply Korbel\'a\v{r}'s theorem.	Choose algebra generators $a,b$ of $\mathcal N^{[p]}$,	omitting a generator if necessary. Since $a,b\in	\mathcal N^{[p]}$, there exist $x,y\in\mathcal N$ such that	\[	a=x^p,\qquad b=y^p.	\]	Let $S$ be the $k$-subalgebra of $\mathcal N$ generated	by $x$ and $y$. Then $S$ is a finite-dimensiona	commutative nilpotent algebra generated by at m	elements. Furthermore,
$S^{[p]}=\mathcal N^{[p]}.$	Indeed, the inclusion $S\subseteq\mathcal N$ gives	$S^{[p]}\subseteq\mathcal N^{[p]}$, while the reverse	inclusion follows because $S^{[p]}$ contains $a=x^p$	and $b=y^p$, which generate $\mathcal N^{[p]}$.		By Korbel\'a\v{r}'s theorem,
$\dim_k S\ge p\dim_k S^{[p]}.$	Since $S\subseteq\mathcal N$, we obtain
$$	\dim_k\mathcal N	\ge\dim_k S	\ge p\dim_k S^{[p]}	=p\dim_k\mathcal N^{[p]}.
$$
	
Finally, since 
$\mathcal N^{[p]}$
is 
generated by at most
two elements, so is each of its subsequent Frobenius images.
More precisely, if $a,b$ generate $\mathcal N^{[p]}$,
then $a^{p^i},b^{p^i}$ generate	$\mathcal N^{[p^{i+1}]}$ for every $i\ge0$.
Consequently, the same argument applies successively to	
$\mathcal N^{[p]},\mathcal N^{[p^2]},\ldots$ and gives	
\[	\dim_k\mathcal N^{[p^i]}	\ge p\dim_k\mathcal N^{[p^{i+1}]}	\qquad(i\ge0).	\]	Iterating these inequalities, we conclude that
\[	\dim_k\mathcal N	\ge p^r\dim_k\mathcal N^{[p^r]}	=q\dim_k\mathcal N^{[q]}.	\]	This is Eggert's inequality.
\end{proof}

\begin{corollary}	If $\mathcal N$ is standard graded and $h_5\le2$ in	characteristic five, then	\[	\dim_k\mathcal N\ge	5^r\dim_k\mathcal N^{[5^r]}	\qquad\text{for every }r\ge1.	\]	In particular, the same conclusion holds if $s\ge5$ and $
\dim_k\mathcal N\le s+9.$
\end{corollary}

\begin{proof}	The first assertion follows immediately from	Theorem~\ref{thm:twoimage}. We prove the second assertion.		Suppose that $\dim_k\mathcal N\le s+9$. We claim that	either $h_5\le2$ or $h_1=2$.	Indeed, suppose that $h_5\ge3$. By Macaulay's growth	theorem  (see \cite[Theorem 4.2.10]{BH}), for $i\ge2$ we have	\[	h_i\le2\quad\Longrightarrow\quad h_{i+1}\le2.	\]
	Taking contrapositives successively, we obtain
$h_2,h_3,h_4,h_5\ge3.$	Moreover, $h_1\ge2$, since $h_1=1$ would imply	$h_2\le1$ by Macaulay's theorem. Since $h_i\ge1$	for every $1\le i\le s$, it follows that	\[	\begin{aligned}		\dim_k\mathcal N
		&=\sum_{i=1}^s h_i
\ge h_1+h_2+h_3+h_4+h_5+(s-5)\\
		&\ge 2+4\cdot3+(s-5)=s+9.
	\end{aligned}
\]	If $h_1\ge3$, the same estimate improves to	\[	\dim_k\mathcal N\ge3+4\cdot3+(s-5)=s+10,	\]	contrary to our assumption. Thus $h_1=2$, proving	the claim.
If $h_5\le2$, the desired inequality follows from	Theorem~\ref{thm:twoimage}. Otherwise, $h_1=2$.	Since $\mathcal N$ is standard graded, it is generated	as a $k$-algebra by its degree-one component, which has	dimension two. Hence $\mathcal N$ is generated by at	most two elements. Korbel\'a\v{r}'s theorem, applied	successively to the Frobenius images, gives	\[	\dim_k\mathcal N\ge	5^r\dim_k\mathcal N^{[5^r]}	\qquad\text{for every }r\ge1.	\]	This completes the proof.
\end{proof}

\section{Higher dimensional approach}\label{sec:higher}

In this section $(R,\mathfrak m,k)$ is a $d$-dimensional Cohen--Macaulay
local ring of characteristic $p>0$, otherwise specializes. Also, we assume throughout that the residue field $k$ is perfect
and infinite. We use $q=p^r$, where $r\geq1$.
The book \cite[\S 8]{HS} is our reference book for all unexplained notions here.
If $Q$ is a minimal reduction of $\mathfrak m$, then $Q$ is a parameter
ideal and
$\ell_R(R/Q)=e(R).$
Let $A=R/Q$ and $\mathfrak n=\mathfrak m/Q$. By the equicharacteristic
coefficient field theorem, $A$ has a coefficient field isomorphic to
$k$. We regard $A$ as a $k$-algebra via such a field. In particular,
$\dim_k\mathfrak n=e(R)-1$. As we shall see, the numerical invariants
below do not depend on the choice of the coefficient field.
\begin{definition}For a minimal reduction $Q$ of $\mathfrak m$, set
$\alpha_q(R,Q)=\dim_k(\mathfrak n^{[q]})$ and
$\alpha_q(R)=\sup_Q\alpha_q(R,Q).$
 It is important to distinguish this invariant from
$\beta_q(R,Q)=\ell_R(R/(Q+\mathfrak m^{[q]}))$ and $
\beta_q(R)=\inf_Q\beta_q(R,Q).$
\end{definition}

Consequently,
$\alpha_q(R,Q)\leq\ell_A(\mathfrak n^{[q]})
=e(R)-\beta_q(R,Q).$
Consider the inequality
\begin{equation*}
\inf_Q\ell_R(R/(Q+\mathfrak m^{[p]}))
\geq\frac{(p-1)e(R)+1}{p}.\tag{$\star$}
\end{equation*}

\begin{example}\label{prop:starfalse}
There is a
one-dimensional Gorenstein local domains over an algebraically closed
field. More precisely, for every $N\geq2$ and every prime $p$, there
exists such a ring $R$ with $e(R)=N$ and a minimal reduction $Q$ such that
$\alpha_q(R,Q)=\left\lfloor\frac{N-1}{q}\right\rfloor$ and $\beta_q(R,Q)=\min\{N,q\}$
for every $q=p^r$. In particular, $(\star)$ fails whenever $N>p+1$.
\end{example}

\begin{proof}
Let  
$R:=k[X,Y]_{(X,Y)}/(Y^N-X^{N+1})$ and set $Q=(x)$,
where $x,y$ denote the residue classes of $X,Y$. The map sending
$x$ to $t^N$ and $y$ to $t^{N+1}$ identifies the unlocalized
quotient with $k[t^N,t^{N+1}]$. Indeed, reduction modulo the monic
relation gives a basis $X^iY^j$ ($i\geq0$, $0\leq j<N$), and the
images have distinct exponents $Ni+(N+1)j$. Thus $R$ is a
one-dimensional local domain and, being a hypersurface, is Gorenstein.
Since $y^N=x^{N+1}$, we have $\mathfrak m^N=x\mathfrak m^{N-1}$.
Consequently $Q$ is a reduction of $\mathfrak m$; as a parameter ideal
it is a minimal reduction. Moreover,
$R/Q\cong k[y]/(y^N)$ and so $ e(R)=\ell_R(R/Q)=N.$
The nonzero $q$th powers in the maximal ideal of this quotient span
$ky^q+ky^{2q}+\cdots+ky^{\lfloor(N-1)/q\rfloor q}$, whereas the ideal
generated by them is $(y^q)$. This gives the asserted formulas.
Since $Q=(x)$ is a minimal reduction of $\mathfrak m$, the definition of $\beta_p(R)$ gives
\[\begin{aligned}
	\beta_p(R)
=\inf_{Q'}\ell_R(R/(Q'+\mathfrak m^{[p]}))\leq \ell_R(R/(Q+\mathfrak m^{[p]}))=\ell_R(R/(x,x^p,y^p))=\ell_R(R/(y^N,y^p)).
\end{aligned}\]
For $N>p+1$ we get
$\beta_p(R)\leq p <\frac{(p-1)N+1}{p}=\frac{(p-1)e(R)+1}{p}.$
Every element of $\mathfrak n$ can be written as
\[a=c_1y+c_2y^2+\cdots+c_{N-1}y^{N-1},
\qquad c_i\in k.\]
Since $q=p^r$, the Frobenius identity yields
$a^q=\sum_{i=1}^{N-1}c_i^q y^{iq}.$
As $y^N=0$ in $A$, all terms with $iq\geq N$ vanish. Moreover, since $k$ is perfect, every element of $k$ is a $q$-th power. It follows that
$\mathfrak n^{[q]}=
\operatorname{Span}_k
\left\{
y^q,y^{2q},\ldots,
y^{\lfloor (N-1)/q\rfloor q}
\right\}.$
The displayed monomials are linearly independent over $k$. Therefore,
$\alpha_q(R,Q)	=\dim_k\mathfrak n^{[q]}	=\left\lfloor\frac{N-1}{q}\right\rfloor.$
\end{proof}

In fact, the optimal lower bound for the left hand side of $(\star)$
in terms of multiplicity alone is considerably smaller.

\begin{proposition}\label{prop:betasharp}
Let $c=\edim R-d$. For every minimal reduction $Q$ and every $q=p^r$,
$$(*):\quad
\beta_q(R,Q)\geq\min\{e(R),c+q-1\}\quad\text{if }c\geq1.$$
In particular, $\beta_q(R)\geq\min\{e(R),q\}$, including the regular case.
\end{proposition}

\begin{proof}
We first recall that
$\dim_k(\mathfrak n/\mathfrak n^2)=c$ for every minimal reduction.
Indeed, if $Q=(x_1,\ldots,x_d)$, the degree-one classes of the $x_i$
in $\Gr_{\mathfrak m}(R)$ generate an ideal with finite-dimensional
quotient, by the reduction identity in high degrees. Since the
associated graded ring has dimension $d$, these $d$ classes form a
linear system of parameters and are linearly independent. This proves the assertion.
If $\mathfrak n^q=0$, then $\beta_q(R,Q)=e(R)$. Otherwise each of the
quotients $\mathfrak n^i/\mathfrak n^{i+1}$, $1\leq i<q$, is nonzero,
by nilpotence. Since $\mathfrak n^{[q]}\subseteq\mathfrak n^q$, we get
\[
\beta_q(R,Q)\geq\ell_A(A/\mathfrak n^q)
=1+\sum_{i=1}^{q-1}\dim_k(\mathfrak n^i/\mathfrak n^{i+1})
\geq c+q-1.
\]
If $c=0$, then $A=k$ and $e(R)=1$.
\end{proof}

\iffalse

\begin{remark}
Both bounds are sharp: the multiplicity-only bound is attained by
Proposition~\ref{prop:starfalse}; for every $c\geq1$ and $E\geq c+1$,
(*) is attained by a Cohen--Macaulay local ring of
any prescribed dimension. Thus, for a fixed multiplicity $E$,
$(\star)$ holds for all rings under consideration if and only if
$E\leq p+1$.
For sharpness when $c\geq1$, consider the fibre product
\[
B=k[u]/(u^{E-c+1})\times_k
\underbrace{k[v]/(v^2)\times_k\cdots\times_k k[v]/(v^2)}_{c-1\ \text{factors}},
\]
with the last factors omitted if $c=1$. Its length is $E$, its
embedding dimension is $c$, and its maximal ideal $\mathfrak b$
satisfies $\dim_k(B/\mathfrak b^{[q]})=\min\{E,c+q-1\}$. For any
$d\geq0$, the ring $B[T_1,\ldots,T_d]_{(\mathfrak b,T_1,\ldots,T_d)}$
is Cohen--Macaulay of dimension $d$ and has the minimal reduction
$(T_1,\ldots,T_d)$; its Artinian quotient is $B$. The assertion that
this is a reduction follows by taking a power of the maximal ideal
larger than the nilpotency index of $\mathfrak b$, and the variables
are a regular sequence. Finally, $\min\{E,p\}\geq((p-1)E+1)/p$
if $E\leq p+1$. Proposition~\ref{prop:starfalse} handles all larger $E$.
\end{remark}\fi
\subsection{Reformulation of Eggert's conjecture}

For an ideal $J$ of $R$, denote by
$
K_q(J):=F^{-r}(J):=\{a\in R:a^{p^r}\in J\}
$
its inverse image under the $r$th iterate of Frobenius. This is an
ideal. It is not the Frobenius closure of $J$, which uses the
Frobenius powers $J^{[p^r]}$ in its definition.

\begin{lemma}\label{lem:alphalength}
For every minimal reduction $Q$ and every $q=p^r$, we have
\begin{enumerate}
\item $\alpha_q(R,Q) =\ell_R(R/K_q(Q))-1$,
\item $e(R)-1-\alpha_q(R,Q) =\ell_R(K_q(Q)/Q)$.
\end{enumerate}
In particular, $\alpha_q(R,Q)$ is independent of 
field, and
$\alpha_q(R)=\max_Q\ell_R(R/K_q(Q))-1.$
\end{lemma}

\begin{proof}
Since $Q\subseteq K_q(Q)\subseteq\mathfrak m$, the kernel of the
$q$th-power map on $A=R/Q$ is exactly $K_q(Q)/Q$. This map is
semilinear over the perfect coefficient field $k$ and its image is
$A^{[q]}=k\oplus\mathfrak n^{[q]}$. Rank-nullity and the fact that
length equals $k$-dimension for finite $A$-modules give
\[
1+\alpha_q(R,Q)=\dim_k A-\dim_k(K_q(Q)/Q)
=\ell_R(R/K_q(Q)).
\]
The remaining assertions follow immediately.
\end{proof}

\begin{theorem}\label{thm:higherequiv}
Fix a prime $p$ and a nonnegative integer $d$. The following
statements are equivalent:
\begin{enumerate}
\item Eggert's conjecture holds in characteristic $p$.
\item For every $d$-dimensional Cohen--Macaulay local ring $R$ as
above, $p\alpha_p(R)\leq e(R)-1$.
\item For every such $R$,
$\min_Q\ell_R(K_p(Q)/Q)\geq\frac{p-1}{p}(e(R)-1).$
\item For every such $R$ and every $r\geq1$,
$p^r\alpha_{p^r}(R)\leq e(R)-1.$
\end{enumerate}
\end{theorem}

\begin{proof}
$(1)\Rightarrow(4)$: Apply Eggert's conjecture successively to the
nilpotent $k$-algebras
\[
\mathfrak n,\ \mathfrak n^{[p]},\ \mathfrak n^{[p^2]},\ldots,
\ \mathfrak n^{[p^{r-1}]},
\qquad\mathfrak n=\mathfrak m/Q.
\]
Here perfection ensures that all the images are $k$-subalgebras.
It follows that $E-1=\dim_k\mathfrak n\geq p^r\dim_k\mathfrak n^{[p^r]}$.
Taking the maximum over $Q$ proves $(4)$. Clearly $(4)\Rightarrow(2)$,
and $(2)\Leftrightarrow(3)$ is precisely \ref{lem:alphalength}(2).

$(2)\Rightarrow(1)$: Let $U$ be a finite-dimensional commutative
nilpotent algebra over a perfect field of characteristic $p$. We
may extend scalars to its algebraic closure $k$, since the rank of
Frobenius is the rank of the matrix of the $p$th powers of a basis
and does not change on perfect scalar extension. Thus we may
assume $k$ infinite. Let $B=k\oplus U$ be its unitization and let
\[
R=B[T_1,\ldots,T_d]_{(U,T_1,\ldots,T_d)},\qquad
Q=(T_1,\ldots,T_d).
\]
As in the proof of Proposition~\ref{prop:betasharp}, $R$ is
Cohen--Macaulay of dimension $d$, essentially of finite type over
$k$, and $Q$ is a minimal reduction with $R/Q=B$. For $d=0$ take
$R=B$ and $Q=0$. In particular, $e(R)-1=\dim_k U$ and
$\alpha_p(R,Q)=\dim_k U^{[p]}$. Applying (2) gives Eggert's inequality
for $U$. This proves the equivalence.
\end{proof}

In the same vein, we can prove:

\begin{proposition}\label{prop:reduction}	
\begin{enumerate}
\item With the above notation,		$\len_R(R/K_q(Q))=\dim_k A^{[q]}$ and	$\len_R(R/Q)=\len_A(A).$		If $Q$ is a reduction of $\m$, then $\len_R(R/Q)=e(R)$. In particular,		$q\big(\len_R(R/K_q(Q))-1\big)\leq e(R)-1 $ is precisely the $q$th-power version of Eggert's inequality for $\m_A$.	
\item Conversely, every finite-dimensional local $k$-algebra $A$ occurs as	an Artinian reduction of a Cohen--Macaulay local ring of any prescribed	positive dimension $d$ whose tangent cone is Cohen--Macaulay.	Moreover, in this construction all parameter reductions of the maximal	ideal give Artinian quotients isomorphic to $A$.  
\end{enumerate}
	
\end{proposition}

\begin{proof}
(1) Without loss of generality, we may assume the ring is complete. Use the coefficient	field $k$ to regard $A=R/Q$ as a finite-dimensional $k$-algebra. Since	$Q$ is an ideal, $Q\subseteq K_q(Q)$. The Frobenius map on $A$,	is well-defined and additive. Its kernel is $K_q(Q)/Q$, and its image	is $A^{[q]}=\{a^q:a\in A\}$. The map is $q$-semilinear over the perfect	field $k$; hence its image is a $k$-space, and the induced semilinear	bijection $A/(K_q(Q)/Q)\to A^{[q]}$ preserves $k$-dimensions. Thus	\[\dim_k A^{[q]}=\dim_k A-\dim_k(K_q(Q)/Q)	=\len_R(R/K_q(Q)).\]	The equality $\len_R(R/Q)=\len_A(A)$ follows because the $R$-submodules	and the $A$-submodules of $A$ are the same. Also $\len_A(A)=\dim_k A$.	Since $R$ is Cohen--Macaulay and $Q$ is generated by a system of	parameters, $\len_R(R/Q)=e(Q,R)$. If $Q$ is a reduction of $\m$,	then $e(Q,R)=e(R)$. Finally, writing $\n=\m/Q$, we have	$A=k\oplus\n$ and $A^{[q]}=k\oplus\n^{[q]}$, by perfection of $k$.	Consequently	\[	\len_R(R/K_q(Q))-1=\dim_k\n^{[q]},\qquad	\len_R(R/Q)-1=\dim_k\n.	\]	This gives the asserted equivalence with Eggert's inequality.
	
(2) Let $A$ be a finite-dimensional local $k$-algebra with	residue field $k$ and maximal ideal $\n$. let	\[	R:=A[[t_1,\ldots,t_d]],\qquad \m:=(\n,t_1,\ldots,t_d),\qquad	Q_0:=(t_1,\ldots,t_d).	\]	Since $\n$ is nilpotent, the ideal $\n R$ is nilpotent, and	$R/\n R\cong k[[t_1,\ldots,t_d]]$. Hence $\dim R=d$. Also	$t_1,\ldots,t_d$ is an $R$-regular sequence. Thus $R$ is Cohen--Macaulay and	$R/Q_0\cong A$. Choose $N$ so that $\n^N=0$. Each product of $N$	generators of $\m$ either belongs to $\n^NR=0$ or is divisible by	one of the $t_i$. It follows that	$\m^N=Q_0\m^{N-1}$, so $Q_0$ is a minimal reduction of $\m$.	In particular, $e(R)=\dim_k A$.	To see that the tangent cone is Cohen--Macaulay, consider a series	$\sum_{\mathbf a}c_{\mathbf a}t^{\mathbf a}$ in $R$, where	$\mathbf a=(a_1,\ldots,a_d)$, $t^{\mathbf a}=\prod_i t_i^{a_i}$,	and $|\mathbf a|=\sum_i a_i$. The series lies in $\m^i$ if and only	if $c_{\mathbf a}\in\n^{i-|\mathbf a|}$ for all $|\mathbf a|<i$;	coefficients with $|\mathbf a|\geq i$ are unrestricted. Comparing	coefficients modulo $\m^{i+1}$ gives	\[\m^i/\m^{i+1}\cong	\bigoplus_{|\mathbf a|\leq i}	(\n^{i-|\mathbf a|}/\n^{i-|\mathbf a|+1})T^{\mathbf a},	\qquad \n^0=A\]	Here $T_i$ denotes the degree-one class of $t_i$. These identifications	respect multiplication, so	$\gr_{\m}(R)\cong\gr_{\n}(A)[T_1,\ldots,T_d].$	As $\gr_{\n}(A)$ is Artinian, the variables form a homogeneous regular	sequence with zero-dimensional quotient. Thus $\gr_{\m}(R)$ is	Cohen--Macaulay of dimension $d$. Its $h$-vector is the radical Hilbert	function of $A$.

It remains to show that the quotient is independent, up to	isomorphism, of the chosen parameter reduction. Let	$Q'=(u_1,\ldots,u_d)$ be any parameter reduction of $\m$. Denote by	$\overline u_i$ the images of the $u_i$ in	$R/\n R=k[[t_1,\ldots,t_d]]$. Reducing a reduction identity for $Q'$	modulo $\n R$, we see that $(\overline u_1,\ldots,\overline u_d)$	is a reduction of $(t_1,\ldots,t_d)$ in this regular local ring.	It is a parameter ideal there, and the multiplicity of the regular	local ring is one. Hence	$\ell_{k[[t_1,\ldots,t_d]]}	\big(k[[t_1,\ldots,t_d]]/(\overline u_1,\ldots,\overline u_d)\big)=1,$	so $(\overline u_1,\ldots,\overline u_d)=\mathfrak t:=(t_1,\ldots,t_d)$. In particular, the linear terms of the	$\overline u_i$ form a basis of $\mathfrak t/\mathfrak t^2$ over $k$.	Write $u_i=a_i+\sum_{j=1}^d b_{ij}t_j+v_i$, where $a_i\in\n$,	$b_{ij}\in A$, and $v_i\in\mathfrak t^2$. The matrix	$(b_{ij}\bmod\n)$ is invertible over $k$ by the preceding paragraph.	Hence $(b_{ij})$ is invertible over the local ring $A$.	Consider the $A$-algebra homomorphism	\[	\varphi:R\longrightarrow R,\qquad \varphi(t_i)=u_i,	\qquad \varphi|_A=\id_A.	\]	This is well-defined by substitution of formal power series:since	$u_i\in\m$, the series obtained from the substitution converges in	the $\m$-adic topology. The ring $R$ is complete and separated for this topology. Indeed,	if $\n^N=0$, then	$\mathfrak t^i\subseteq\m^i$ and	$\m^{i+N-1}\subseteq\mathfrak t^i$ for every $i\geq1$; thus the two	adic topologies are equivalent.
We claim that $\varphi$ is an automorphism. The induced map on	$\m/\m^2$ is invertible. Indeed, using	$	\m/\m^2\cong (\n/\n^2)\oplus\bigoplus_{i=1}^d k(t_i+\m^2),	$	the map is the identity on $\n/\n^2$, and on the quotient by that	subspace it is represented by the invertible matrix of linear	coefficients of the $\overline u_i$. The possible constant terms	$a_i\in\n$ contribute only to the off-diagonal block. As $\varphi$	fixes the residue field, it induces a graded $k$-algebra endomorphism	of $\gr_{\m}(R)$. This graded ring is generated by its degree-one	part over $k$, so the induced map on each homogeneous piece is	surjective. Since each piece has finite $k$-dimension, it is also	injective.	For clarity, surjectivity of $\varphi$ now follows by successive	approximation. For $z\in R$, choose $z_0\in k$ with	$z-\varphi(z_0)\in\m$. Given $z_0,\ldots,z_{i-1}$ with	$z_j\in\m^j$ and $z-\varphi(\sum_{j<i}z_j)\in\m^i$, use surjectivity	on $\m^i/\m^{i+1}$ to choose $z_i\in\m^i$ with	$z-\varphi(\sum_{j\leq i}z_j)\in\m^{i+1}$. Completeness and continuity	of $\varphi$ give $\varphi(\sum_{j\geq0}z_j)=z$. Injectivity follows	as well: a nonzero element has finite $\m$-adic order, and its initial	class cannot map to zero, by injectivity on the corresponding graded	piece. This proves the claim.	Since $\varphi(Q_0)=Q'$, the induced map	$R/Q_0\xrightarrow{\sim}R/Q'$ is an $A$-algebra isomorphism. Thus	$R/Q'\cong A$, for every parameter reduction $Q'$ of $\m$.
\end{proof}

\begin{conjecture}	\label{conj:higher}
One has	$q\big(\len_R(R/K_q(Q))-1\big)\leq e(R)-1.	$ 
\end{conjecture}

\begin{theorem}\label{thm:highcases}
Let $c=\edim R-d$. Then the following hold.
\begin{enumerate}
\item If $c\leq2$, then $q\alpha_q(R)\leq e(R)-1$ for every $q=p^r$.
\item If $e(R)\leq p+4$, then $p\alpha_p(R)\leq e(R)-1$.
\item If $\mathfrak m^{q+1}\subseteq Q$ for a minimal reduction $Q$,
then $q\alpha_q(R,Q)\leq e(R)-1$. In particular,
$q\alpha_q(R)\leq e(R)-1$ whenever $e(R)\leq c+q$.
\item If   $p=2$, then
$2\alpha_2(R)\leq e(R)-1$.
\end{enumerate}
\end{theorem}

\begin{proof}
Fix a minimal reduction $Q$ and write $A=R/Q$ and
$\mathfrak n=\mathfrak m/Q$. We know that $\dim_k\mathfrak n=e(R)-1$
and $\edim A=c$ (see Proposition~\ref{prop:betasharp}).

(1) The algebra $\mathfrak n$ is generated as a nilpotent algebra
by $c$ elements: lift a basis of $\mathfrak n/\mathfrak n^2$ and use
nilpotence successively on the powers of $\mathfrak n$. Every
Frobenius image of this algebra is generated by the corresponding
powers of the same generators. By the theorem of Korbel\'a\v r
\cite{Korbelar}, Eggert's inequality holds when the Frobenius image
is generated by at most two elements. Applying the theorem
successively gives (1).

(2) If $e(R)\leq p+4$, then $\dim_k\mathfrak n\leq p+3$ and
Corollary~\ref{cor:large} applies.

(3) If $\mathfrak m^{q+1}\subseteq Q$, then $\mathfrak n^{q+1}=0$.
The proof of Proposition~\ref{prop:short} works verbatim with the
prime $p$ replaced by the power $q$: the $q$th-power map is still
semilinear, and $v^i\in\mathfrak n^{i+1}$ implies
$v^q\in\mathfrak n^{q+1}=0$ for $1\leq i\leq q$. The same
projective dimension argument gives $\dim_k\mathfrak n\geq
q\dim_k\mathfrak n^{[q]}$.
If $\mathfrak n^{q+1}\ne0$, then its radical filtration has nonzero
quotients through degree $q+1$. Thus $e(R)\geq1+c+q$, a contradiction
if $e(R)\leq c+q$. This proves the uniform assertion. The condition
in (3) also holds whenever the reduction number of $\mathfrak m$
with respect to $Q$ is at most $q$.

(4) Apply {Corollary} \ref{cor:eggert} along with the previous argument.
\end{proof}
\iffalse
\begin{remark}
More generally, in characteristic $2$ the result holds for an
individual $Q$ whenever $R/Q$ is a socle quotient of an Artinian
Gorenstein algebra, or a fibre product of Artinian Gorenstein
algebras, by Propositions~\ref{prop:teter} and \ref{prop:fibre}.
If the relevant assumption holds for every minimal reduction, the
same conclusion holds for $\alpha_2(R)$. This is not an assertion
about arbitrary nearly Gorenstein rings.
\end{remark}
\fi

\begin{proposition}\label{prop:filteredhigher1}
For a minimal reduction $Q$, let
$h_i(Q)=\dim_k(\mathfrak n^i/\mathfrak n^{i+1}),$
where $\mathfrak n^0=A$. Then 
$\alpha_q(R,Q)\leq\min_{j\geq1}
\left\{\sum_{i=1}^{j-1}h_i(Q)+\sum_{i\geq qj}h_i(Q)\right\}$ for every $q=p^r$.
In particular, for $c\geq1$,
$\alpha_q(R)\leq\max\{0,e(R)-c-q+1\}.$
\end{proposition}

\begin{proof}
Fix $j\geq1$. Since Frobenius sends $\mathfrak n^j$	into $\mathfrak n^{qj}$, the restriction	$F^r|_{\mathfrak n^j}$ has rank at most	$\dim_k\mathfrak n^{qj}$  (this is similar to the first paragraph in the proof of \ref{thm:balancedfiltered}). On the other hand, the	induced map on $\mathfrak n/\mathfrak n^j$ has rank	at most $\dim_k(\mathfrak n/\mathfrak n^j)$.	Consequently,	$\alpha_q(R,Q)	\leq \dim_k(\mathfrak n/\mathfrak n^j)	+\dim_k\mathfrak n^{qj}.$	Using the radical filtration, we obtain	$\dim_k(\mathfrak n/\mathfrak n^j)=\sum_{i=1}^{j-1}h_i(Q $ and $\dim_k\mathfrak n^{qj}	=\sum_{i\geq qj}h_i(Q).$	Taking the minimum over $j\geq1$ gives the	first assertion.	
For the second assertion, we use
$\alpha_q(R)\leq\alpha_q(R,Q)	\leq e(R)-\beta_q(R,Q).	$	The lower bound	$\beta_q(R,Q)\geq c+q-1$, from	Proposition~\ref{prop:betasharp}, yields $	\alpha_q(R)\leq e(R)-c-q+1.	$	Since $\alpha_q(R)\geq0$, the desired bound follows.
\end{proof}

\begin{fact}\label{prop:hvectorhigher}
Let $S=\bigoplus_{n\geq0}S_n$ be a standard graded Cohen--Macaulay
algebra of dimension $d$ over an infinite perfect field $k$ of
characteristic $p>0$. Let $\ell_1,\ldots,\ell_d\in S_1$ be a linear
system of parameters, and set $Q_0=(\ell_1,\ldots,\ell_d)$, $A=S/Q_0$.
Then $\ell_1,\ldots,\ell_d$ is an $S$-regular sequence, $A$ is an
Artinian standard graded algebra, and
\[
H_A(t)=(1-t)^dH_S(t)=h_0+h_1t+\cdots+h_st^s,
\qquad e(S)=\sum_{i=0}^s h_i.
\]
Here $(h_0,\ldots,h_s)$ is the $h$-vector of $S$. If $R=S_{S_+}$
and $Q=Q_0R$, then $Q$ is a minimal reduction and $R/Q\cong A$.
\end{fact}

\begin{proof}
The parameters form a regular sequence by the Cohen--Macaulay
assumption. At each successive quotient the exact sequence for
multiplication by $\ell_i$ has the form
\[
0\longrightarrow S'(-1)\xrightarrow{\ell_i} S'
\longrightarrow S'/\ell_iS'\longrightarrow0,
\qquad S'=S/(\ell_1,\ldots,\ell_{i-1}).
\]
The Hilbert series identity follows by iteration, and evaluation
at $t=1$ gives the length of $A$, which is $e(S)$. The graded
quotient is finite-dimensional, so $S_{n+1}=\sum_i\ell_iS_n$ for
all sufficiently large $n$. This is the reduction identity upon
localization. Finally, $A$ is already local with maximal ideal
$A_+$, and hence localization does not change it.
\end{proof}

\begin{corollary}\label{cor:highgraded}
Under the hypotheses of Fact~\ref{prop:hvectorhigher},
assume that the $h$-vector of $S$ is unimodal. Then, for every
linear system of parameters and every $q=p^r$,
$$\alpha_q(R,Q)\leq\sum_{n\geq1}\min\{h_n,h_{qn}\}
\leq\frac{e(S)-1}{q},$$
where $h_i=0$ for $i>s$. In particular, the corrected inequality
holds for all linear reductions if $S$ is Gorenstein of embedding
codimension at most three. It also holds for any linear reduction
whose Artinian quotient has the weak or strong Lefschetz property.
\end{corollary}

\begin{proof}
The map $a\mapsto a^q$ sends $A_n$ into $A_{qn}$ and its rank there
is at most $\min\{h_n,h_{qn}\}$. The images for distinct $n$ lie in
distinct degrees. Now use the proof of Theorem~\ref{thm:unimodal}:
by unimodality, each of the $q$ indices in
$\{q(n-1)+1,\ldots,qn\}$ contributes at least
$\min\{h_n,h_{qn}\}$. Summing over the disjoint blocks gives
\ref{cor:highgraded}. The two particular cases follow from
Theorem~\ref{thm:gradedgor} (Stanley's unimodality theorem) and
Proposition~\ref{prop:wlp}, respectively.
\end{proof}

\begin{proposition}\label{prop:grhigher}
Assume that $G=\Gr_{\mathfrak m}(R)$ is Cohen--Macaulay, and let
$h(t)=h_0+\cdots+h_st^s$ be its $h$-polynomial. Then, for every
minimal reduction $Q$ of $\mathfrak m$, the radical Hilbert function
of $R/Q$ is $(h_0,\ldots,h_s)$. Consequently,
$\alpha_q(R)\leq\min_{j\geq1}
\left\{\sum_{i=1}^{j-1}h_i+\sum_{i\geq qj}h_i\right\},$
with $h_i=0$ for $i>s$. Moreover, $\alpha_q(R)=0$ if $q>s$, and
$q\alpha_q(R)\leq e(R)-1$ if $q\geq s$.
\end{proposition}

\begin{proof}
Write $Q=(x_1,\ldots,x_d)$ and let $x_i^*$ denote its degree-one
initial classes in $G$. As above, the reduction identity implies
that these are a linear system of parameters of $G$. They are
therefore a regular sequence in $G$.
If $x^*$ of degree one is a nonzerodivisor on an associated graded
ring, then for nonzero $a$ the $\mathfrak m$-adic order of $xa$ is
one more than that of $a$. (Orders are finite by the Krull
intersection theorem.) Thus $(x)\cap\mathfrak m^i=x\mathfrak m^{i-1}$
for every $i\geq1$, which identifies the associated graded ring of
the quotient by $x$ with the quotient by $x^*$. Applying this
observation successively to the regular initial sequence gives
$\Gr_{\mathfrak m/Q}(R/Q)\cong G/(x_1^*,\ldots,x_d^*).$
The latter has Hilbert series $h(t)$ by
Proposition~\ref{prop:hvectorhigher}. Now apply
Proposition~\ref{prop:filteredhigher1}. If $q>s$, then
$\mathfrak n^q=0$; if $q\geq s$, then $\mathfrak n^{q+1}=0$, so
Theorem~\ref{thm:highcases}(3) applies.
\end{proof}
\iffalse
\begin{remark}
The last proposition concerns the supremum over \emph{all} minimal
reductions, not just linear ones. One cannot apply
Theorem~\ref{thm:unimodal} to a filtered algebra merely because its
associated graded algebra has a unimodal Hilbert function. Indeed,
consider the factor $B$ in Example~\ref{thm:examples},
\[
B=k[x,y]/(xy,x^p-y^N,y^{N+1}),\qquad N=pu+1,\quad u\geq1.
\] The associated graded algebra is
$k[x,y]/(xy,x^p,y^{N+1})$: there is a graded surjection from this
monomial quotient, and both rings have length $p+N$. The rank of
Frobenius on the maximal ideal of $B$ is $u+1$, while that on the
positive ideal of its associated graded ring is $u$. Thus the
rank may increase on passing from a graded algebra to its filtered
deformation. Corollary~\ref{cor:highgraded} is accordingly asserted
for the linear reductions only; Proposition~\ref{prop:grhigher}
gives the estimates available for arbitrary reductions.
\end{remark}
\fi

Recall that
$
e_{\mathrm{HK}}(R)=\lim_{r\to\infty}
\frac{\ell_R(R/\mathfrak m^{[p^r]})}{p^{rd}}.
$
We first note that the asymptotic behavior of $\alpha_q(R)$ for a
fixed ring is particularly simple. Indeed, the maximal ideal of
any local Artinian ring of length $E$ has $E$th power zero. Thus
uniformly over all minimal reductions $Q$,
\[
\alpha_q(R)=0,\qquad \beta_q(R)=e(R)\qquad(q\geq e(R)).
\]
The sequences $\alpha_{p^r}(R)$ and $\beta_{p^r}(R)$ are respectively
nonincreasing and nondecreasing. The first assertion follows from
the nested Frobenius images, the second from the nested Frobenius
ideals. In particular, the limit of $\alpha_{p^r}(R)$, even after
multiplication by any function of $p^r$, is zero. It is the finite
values, rather than a nontrivial asymptotic growth rate for a fixed
ring, that should be compared with the Hilbert--Kunz function.

\begin{proposition}\label{prop:hkbound}
For every $q=p^r$ and every minimal reduction $Q$,

\begin{enumerate}	\item  $\frac{\ell_R(R/\mathfrak m^{[q]})}{q^d}	\leq\beta_q(R,Q)\leq e(R)-\alpha_q(R,Q).$ In particular,	$\alpha_q(R)\leq e(R)-\left\lceil	\frac{\ell_R(R/\mathfrak m^{[q]})}{q^d}\right\rceil.$	\item  Also, $e(R)\leq(1+\alpha_q(R,Q))\beta_q(R,Q),$   for every minimal reduction $Q$.
\end{enumerate}
\end{proposition}

\begin{proof}
Write $Q=(x_1,\ldots,x_d)$ and $M=R/\mathfrak m^{[q]}$. Each $x_i^q$
annihilates $M$. If $x^qM'=0$ for a finite-length module $M'$, the
filtration by the submodules $x^iM'$ has at most $q$ nonzero
successive quotients, and every quotient is an image of $M'/xM'$.
Hence $\ell_R(M')\leq q\ell_R(M'/xM')$. Successively applying this
to $x_1,\ldots,x_d$ gives
$
\ell_R(M)\leq q^d\ell_R(M/QM)=q^d\beta_q(R,Q).
$
The second inequality in \ref{prop:hkbound}(1) is the inclusion of
Frobenius image in Frobenius ideal. The uniform bound follows
since $\beta_q(R,Q)$ is an integer.
For \ref{prop:hkbound}(2), let $A=R/Q$ and $B=A^{[q]}$, a local
Artinian $k$-subalgebra of $A$ with maximal ideal
$\mathfrak n^{[q]}$ and length $1+\alpha_q(R,Q)$. Nakayama's lemma
shows that $A$ can be generated as a $B$-module by
$\dim_k A/(\mathfrak n^{[q]}A)=\beta_q(R,Q)$ elements. Thus there
is a $B$-linear surjection $B^{\beta_q(R,Q)}\to A$. Taking
$k$-dimensions gives \ref{prop:hkbound}(2).
\end{proof}

\begin{corollary}
$ \lceil\frac{e(R)}{\beta_q(R)} \rceil-1
\leq\alpha_q(R)\leq e(R)-\beta_q(R)$ and $e_{\mathrm{HK}}(R)\leq E $ for every $q=p^r$.
\end{corollary}

\begin{proof}
For the lower bound, choose a minimal reduction attaining
$\beta_q(R)$ in \ref{prop:hkbound}(2). For the upper bound, use
\ref{prop:hkbound}(1) for every $Q$. Finally, the first inequality
of \ref{prop:hkbound}(1) and $\beta_q(R,Q)\leq E$ give the asserted
Hilbert--Kunz bound upon passage to the limit.
\end{proof}
\begin{question}\label{que:filtered}
Suppose $\Gr_{\mathfrak m}(R)$ is Cohen--Macaulay with unimodal
$h$-vector. Is $q\alpha_q(R)\leq e(R)-1$ for every $q=p^r$?
In particular, can the conclusion of Corollary~\ref{cor:highgraded}
be extended from linear reductions to arbitrary minimal reductions
of $S_{S_+}$?
\end{question}

\subsection{The filtered question in small characteristics}

The equality examples of Section~3 give a reduction of
Question~\ref{que:filtered} to the original conjecture in
characteristics two and three. For a finite-dimensional local
$k$-algebra $A$ with residue field $k$ and maximal ideal $\mathfrak n_A$,
write
\[
D_p(A)=\dim_k\mathfrak n_A-p\dim_k\mathfrak n_A^{[p]},
\qquad
h_i(A)=\dim_k(\mathfrak n_A^i/\mathfrak n_A^{i+1}).
\]
Here $D_p(A)$ is the negative of the defect $\Delta_p(A)$ used in
Section~3. Thus Eggert's inequality is equivalent to $D_p(A)\geq0$.
For fibre products over $k$, both $D_p$ and the positive-degree
Hilbert function are additive, since the maximal ideals form a
vector-space direct sum and products between different summands vanish.

\begin{lemma}\label{lem:padding}
Let $p$ be a prime. If $j\geq2$ and $j\equiv0,1,-1\pmod p$,
there is a finite-dimensional local $k$-algebra $B_j$ such that
$D_p(B_j)=0$, $h_i(B_j)\geq h_{i+1}(B_j)$ for every $i\geq1$, and
$h_j(B_j)>h_{j+1}(B_j)$. In particular, for $p=2,3$ this holds
for every $j\geq2$.
\end{lemma}

\begin{proof}
For $p\mid j$, use $B_j=k[X]/(X^{j+1})$. Its maximal ideal has
basis $x,\ldots,x^j$ and Frobenius image with basis
$x^p,x^{2p},\ldots,x^j$. Thus $D_p(B_j)=j-p(j/p)=0$ and its
positive-degree Hilbert function is constantly one up to degree $j$
and zero thereafter. For the other cases,
generalize the binomial algebra in Example~\ref{thm:examples} as follows.
For integers $b\geq a\geq1$, set
\[
C_{a,b}=k[X,Y]/(XY,X^{pa}-Y^{pb+1},Y^{pb+2}).
\]
Since $x^{pa}=y^{pb+1}$ and $y^{pb+2}=xy=0$, the maximal ideal $\mathfrak c$ has basis
$\{
x,\ldots,x^{pa-1}; y,\ldots,y^{pb+1}
\}$.
The nonzero distinct $p$th powers of this basis elements are
\[
x^p,\ldots,x^{p(a-1)},\quad y^p,\ldots,y^{pb},\quad y^{pb+1},
\]
because $y^{pb+1}=x^{pa}$. The first group has $a-1$ elements,
the second has $b$ elements, and the last is independent of both,
since $pb+1$ is not divisible by $p$. Hence
\[
\dim_k\mathfrak c=pa-1+pb+1=p(a+b),\qquad
\dim_k\mathfrak c^{[p]}=a+b,
\]
so $D_p(C_{a,b})=0$.
Since $pb+1>pa$, the  Hilbert function is
\[
h_i(C_{a,b})=\begin{cases}
2&1\leq i\leq pa-1,\\
1&pa\leq i\leq pb+1,\\
0&i>pb+1.
\end{cases}
\]
Notice that $\mathfrak c^i$ is spanned by the members of the indicated
basis having exponent at least $i$. The relation replacing $x^{pa}$
by $y^{pb+1}$ only increases the exponent. We obtain a drop at
$j=pa-1$ by choosing $b=a$; we obtain a drop at $j=pb+1$ by
choosing $a=1$. These choices cover the two remaining residues
for $j\geq2$.
\end{proof}

\begin{theorem}\label{thm:filtered-equivalence}
Fix $p\in\{2,3\}$ and a positive integer $d$. The following are equivalent:
\begin{enumerate}
\item Eggert's conjecture holds in characteristic $p$.
\item Question~\ref{que:filtered} has an affirmative answer for all
$d$-dimensional rings satisfying its hypotheses.
\item For all $d$-dimensional rings $R$ as in Section~\ref{sec:higher}
whose associated graded ring is Cohen--Macaulay with $h$-vector satisfying
$h_2\geq h_3\geq h_4\geq\cdots$, one has
$p\alpha_p(R)\leq e(R)-1$.
\end{enumerate}
\end{theorem}

\begin{proof}
$(1)\Rightarrow(2)$: Let $R$ be as in (2), let $Q$ be a minimal
reduction of $\mathfrak m$, and let $A=R/Q$ and $\mathfrak n=\mathfrak m/Q$.
Since $k$ is perfect, each of the algebras $\mathfrak n^{[p^i]}$ is a
finite-dimensional nilpotent $k$-algebra, and
$
(\mathfrak n^{[p^i]})^{[p]}=\mathfrak n^{[p^{i+1}]}.
$
By (1), for $0\leq i<r$,
\[
p\dim_k\mathfrak n^{[p^{i+1}]}\leq\dim_k\mathfrak n^{[p^i]},
\qquad\text{where }\mathfrak n^{[p^0]}=\mathfrak n.
\]
Combining these inequalities and using $\dim_k\mathfrak n=e(R)-1$, we
obtain $p^r\alpha_{p^r}(R,Q)\leq e(R)-1$. Taking the maximum over $Q$
proves (2). In fact, unimodality is not needed in this implication.
Clearly $(2)\Rightarrow(3)$: if $h_1=0$, then the $h$-vector is $(1)$;
otherwise $h_0=1\leq h_1$, and $h_2\geq h_3\geq\cdots$ ensures that
its only possible increases occur before degree two or from degree one
to degree two. Thus the $h$-vector is unimodal. Take $r=1$ in (2).

$(3)\Rightarrow(1)$: Let $U$ be an arbitrary finite-dimensional
commutative nilpotent algebra over a perfect field $k_0$ of
characteristic $p$. We first explain why we may assume the field
algebraically closed. Let $u_1,\ldots,u_m$ be a $k_0$-basis of $U$.
For $k$ an algebraic closure of $k_0$, the $p$th powers in
$U\otimes_{k_0}k$ are precisely the elements of the form
\[
\left(\sum_{i=1}^m u_i\otimes a_i\right)^p
=\sum_{i=1}^m u_i^p\otimes a_i^p,
\qquad a_i\in k.
\]
Perfection of both fields shows that the Frobenius images are the
linear spans of the respective $u_i^p$. In particular,
$
(U\otimes_{k_0}k)^{[p]}=U^{[p]}\otimes_{k_0}k.
$
Thus neither the dimension of the algebra nor the dimension of its
Frobenius image changes. Replacing $U$ by its scalar extension, we
write $A=k\oplus U$; it is a local Artinian $k$-algebra with maximal
ideal $U$, and our aim is to show that $D_p(A)\geq0$.
We first modify the radical Hilbert function of $A$ without changing
$D_p(A)$. For every $j\geq2$ set
$
t_j=\max\{0,h_{j+1}(A)-h_j(A)\}.
$
These numbers are zero for all sufficiently large $j$, by nilpotence
of $U$. Since $p=2$ or $3$, every integer is congruent to $0$, $1$ or
$-1$ modulo $p$. Thus Lemma~\ref{lem:padding} gives, for every $j$ with
$t_j>0$, an algebra $B_j$ with $D_p(B_j)=0$, nonincreasing positive-degree
Hilbert function, and a drop of at least one from degree $j$ to degree
$j+1$. For example, when $p=3$, the drops at $j=2,3,4$ can be obtained
from $C_{1,1}$, $k[X]/(X^4)$, and $C_{1,1}$, respectively, in the
notation of the proof of Lemma~\ref{lem:padding}. The same factor may
have a drop at more than one index; this causes no difficulty.
Let $B$ be the fibre product over $k$ of $A$ and $t_j$ copies of $B_j$
for every $j$ with $t_j>0$. Explicitly, a member of the fibre product
is a tuple of elements having the same residue in $k$. Writing
$\mathfrak b_j$ for the maximal ideal of $B_j$, the maximal ideal
$\mathfrak b$ of $B$ is, as a $k$-space,
$
\mathfrak b=U\oplus\bigoplus_{j\geq2}\mathfrak b_j^{\oplus t_j}.
$
The common residue field is a single copy of $k$. Multiplication
between different summands of $\mathfrak b$ is zero. Consequently,
for every $i\geq1$,
\[
\mathfrak b^i=U^i\oplus\bigoplus_{j\geq2}(\mathfrak b_j^i)^{\oplus t_j},
\qquad
\mathfrak b^{[p]}=U^{[p]}\oplus
\bigoplus_{j\geq2}(\mathfrak b_j^{[p]})^{\oplus t_j}.
\]
Taking dimensions gives
\begin{align*}
D_p(B)&=D_p(A)+\sum_{j\geq2}t_jD_p(B_j)=D_p(A),\\
h_i(B)&=h_i(A)+\sum_{j\geq2}t_jh_i(B_j)\qquad(i\geq1).
\end{align*}
Note that the second equality is not asserted for $i=0$, since
$h_0(B)=1$. Fix $i\geq2$. By the choice of the algebras $B_j$, all the
terms $h_i(B_j)-h_{i+1}(B_j)$ are nonnegative, and when $t_i>0$ the
term with $j=i$ is at least one. Therefore
$$
h_i(B)-h_{i+1}(B)
 =h_i(A)-h_{i+1}(A)+\sum_{j\geq2}t_j\big(h_i(B_j)-h_{i+1}(B_j)\big)
 \geq h_i(A)-h_{i+1}(A)+t_i\geq0.
$$
In particular, a factor used to remove an increase at one index
cannot create a new increase at another index. We have obtained
$h_2(B)\geq h_3(B)\geq\cdots$, while $D_p(B)=D_p(A)$.

We next realize $B$ as an Artinian reduction of a ring to which (3)
applies. Set
\[
R=B[T_1,\ldots,T_d]_{(\mathfrak b,T_1,\ldots,T_d)},\qquad
\mathfrak m=(\mathfrak b,T_1,\ldots,T_d)R,\qquad
Q=(T_1,\ldots,T_d)R.
\]
The ideal $\mathfrak b R$ is nilpotent and
$R/\mathfrak b R\cong k[T_1,\ldots,T_d]_{(T_1,\ldots,T_d)}$;
hence $\dim R=d$. The variables form an $R$-regular sequence: in a
polynomial ring over any coefficient ring, multiplication by an
indeterminate is injective, and the same is true after quotienting
by the preceding indeterminates and localizing. Thus $R$ is
Cohen--Macaulay. It is essentially of finite type over $k$, since
$B$ is finite-dimensional over $k$.
Choose $N\geq1$ with $\mathfrak b^N=0$. Then every product of $N$ generators of
$\mathfrak m$ is either zero or has a factor $T_i$. Thus
$\mathfrak m^N=Q\mathfrak m^{N-1}$. This shows that $Q$ is a reduction,
and it is a minimal reduction since it is a parameter ideal. In
particular, $R/Q\cong B$ and $e(R)=\dim_k B$.

We also need the Cohen--Macaulayness of the associated graded ring.
Let $J=(\mathfrak b,T_1,\ldots,T_d)$ in $B[T_1,\ldots,T_d]$, and write
$T^{\mathbf a}=T_1^{a_1}\cdots T_d^{a_d}$ and
$|\mathbf a|=a_1+\cdots+a_d$. In $J^i$ the coefficient of
$T^{\mathbf a}$ can be chosen arbitrarily in
$\mathfrak b^{\max\{0,i-|\mathbf a|\}}$. It follows, by comparing
coefficients of each monomial in $J^i$ and $J^{i+1}$, that
$J^i/J^{i+1}\cong
\bigoplus_{|\mathbf a|\leq i}
(\mathfrak b^{i-|\mathbf a|}/\mathfrak b^{i-|\mathbf a|+1})T^{\mathbf a},$
where $\mathfrak b^0=B$. Localization at $J$ does not change these
pieces: they are annihilated by $J$ and are already vector spaces over
$B[T_1,\ldots,T_d]/J=k$. The identifications are compatible with
multiplication and give a graded isomorphism
$
\Gr_{\mathfrak m}(R)\cong
\Gr_{\mathfrak b}(B)[T_1^*,\ldots,T_d^*].
$
The ring $\Gr_{\mathfrak b}(B)$ is Artinian. The variables $T_i^*$
form a regular sequence with Artinian quotient, so the right hand side
is Cohen--Macaulay of dimension $d$. Its Hilbert series is
$
\frac{\sum_{i\geq0}h_i(B)t^i}{(1-t)^d},
$
and hence its $h$-vector is precisely $(h_i(B))_{i\geq0}$. In
particular, $R$ satisfies all the hypotheses of (3).

Applying (3) to $R$ and using the particular minimal reduction $Q$
constructed above, we get
\[
p\dim_k\mathfrak b^{[p]}=p\alpha_p(R,Q)\leq p\alpha_p(R)
\leq e(R)-1=\dim_k\mathfrak b.
\]
This says that $D_p(B)\geq0$. Since $D_p(A)=D_p(B)$, we have
$\dim_k U\geq p\dim_k U^{[p]}$. As $U$ was arbitrary and the
scalar extension preserved both dimensions, (1) follows.
\end{proof}

The following example shows that even the maximum of the Frobenius
ranks over all linear reductions need not bound the rank for a
nonlinear minimal reduction of a standard graded Cohen--Macaulay ring
with unimodal $h$-vector.

\begin{example}\label{prop:nonlinear-rank}
For every prime $p\geq5$ and infinite perfect field $k$ of characteristic
$p$, there is a one-dimensional standard graded Cohen--Macaulay
$k$-algebra $S$ with unimodal $h$-vector such that, for $R=S_{S_+}$,
$
\alpha_p(R,Q_0)=1$ \text{for every linear minimal reduction }$Q_0$
whereas $\alpha_p(R,Q)=2$ for a nonlinear minimal reduction $Q$.
\end{example}

\begin{proof}
Take
$
S=k[X,Y,Z]/(X^p-ZY^{p-1},XY^{p-1},Y^{p+2}).
$
Since $S$ is a free graded $k[z]$-module with homogeneous basis
\[
\mathcal B:=
\{1,y,\ldots,y^{p+1}\}
\cup
\{x^iy^j:1\leq i\leq p-1,\ 0\leq j\leq p-2\},
\]
and $\deg(z)=1$, its Hilbert series is determined by the degrees
of the elements of $\mathcal B$. More precisely, since
$H_{k[z]}(t)=\frac{1}{1-t},$
we have
$H_S(t)={\sum_{u\in\mathcal B}
	t^{\deg(u)}}/{1-t}.$
The $h$-polynomial is
\[
\begin{aligned}	h(t)	&=(1-t)H_S(t)=\sum_{j=0}^{p+1}t^j	+\sum_{i=1}^{p-1}\sum_{j=0}^{p-2}t^{i+j}\\	&=\sum_{j=0}^{p+1}t^j	+(\sum_{i=1}^{p-1}t^i)
(\sum_{j=0}^{p-2}t^j)=\sum_{j=0}^{p+1}t^j	+t(1+t+\cdots+t^{p-2})^2.
\end{aligned}
\]
In particular, the multiplicity of $S$ is
$e(S)=h(1)
=(p+2)+(p-1)^2
=p^2-2p+3.
$
Since $x$ and $y$ are nilpotent, any linear parameter must have
nonzero $z$-coefficient. Thus a linear minimal reduction is of the
form $Q_0=(z-a x-b y)R$. In the quotient, the defining relations give
$x^p=b y^p$ and $ y^{p+2}=0.$
The class $y^p$ is nonzero, as is seen either from the same
Gr\"obner-basis comletation after substitution or from the standard
monomials above. Because $2p\geq p+2$, all $p$th powers of monomials
of degree at least two are zero. Thus the Frobenius image of the
maximal ideal is spanned by $y^p$ and has dimension one.
On the other hand $Q=(z-y^2)R$ is a minimal reduction, since its
initial form is the regular linear parameter $z$. Here we have
\[
R/Q\cong k[X,Y]/(X^p-Y^{p+1},XY^{p-1},Y^{p+2}).
\]
The same standard monomials are a basis of this quotient, as the
only nontrivial new $S$-polynomial reduces using $Y^{p+2}$.
Now $x^p=y^{p+1}$ and $y^p$ are linearly independent, and again
all $p$th powers of monomials of degree at least two vanish.
Therefore $\alpha_p(R,Q)=2$.
\end{proof}

The following observation answers Question~\ref{que:filtered} under
an additional symmetry condition. It is a statement about filtered
algebras, not only graded ones. We record a slightly more general
numerical hypothesis.

\begin{corollary}\label{cor:balancedhigher}
Under the hypotheses of Section~\ref{sec:higher}, suppose that
$G:=\Gr_{\mathfrak m}(R)$ is Cohen--Macaulay and its $h$-vector satisfies
\ref{thm:balancedfiltered}(+). Then $q\alpha_q(R)\leq e(R)-1$ for every
$q=p^r$. In particular, the conclusion holds in either of the
following cases:
\begin{enumerate}
\item $R$ is a strict complete intersection, i.e. $G$ is a complete
intersection;
\item $G$ is Gorenstein and $\edim R-\dim R\leq3$.
\end{enumerate}
\end{corollary}

\begin{proof}
Fix an arbitrary minimal reduction $Q=(x_1,\ldots,x_d)$ of
$\mathfrak m$ and let $A=R/Q$, $\mathfrak n=\mathfrak m/Q$. Write
$x_i^*$ for the degree-one initial classes of $x_i$ in $G$. We
explain why the same numerical condition on the Hilbert function
applies to $A$, independently of the choice of $Q$.

As in Proposition~\ref{prop:grhigher}, the reduction identity
$\mathfrak m^{N+1}=Q\mathfrak m^N$ for $N\gg0$ implies that
$G/(x_1^*,\ldots,x_d^*)$ has finite length. Since $G$ is
Cohen--Macaulay of dimension $d$, the initial classes form a
homogeneous regular sequence. For the first initial form, regularity
implies $\operatorname{ord}_{\mathfrak m}(x_1a)=1+
\operatorname{ord}_{\mathfrak m}(a)$ for $a\neq0$; consequently
$(x_1)\cap\mathfrak m^i=x_1\mathfrak m^{i-1}$ for every $i\geq1$.
It follows that the associated graded ring of $R/(x_1)$ is $G/(x_1^*)$.
Repeating the same argument in the successive quotients (as in
Proposition~\ref{prop:grhigher}) gives
$
\Gr_{\mathfrak n}(A)\cong G/(x_1^*,\ldots,x_d^*).
$
For each initial class of degree one, taking the quotient multiplies
the Hilbert series by $1-t$ (use the exact sequence for multiplication
by a homogeneous nonzerodivisor). Therefore, if
$H_G(t)=h(t)/(1-t)^d$, then
$
H_{\Gr_{\mathfrak n}(A)}(t)=(1-t)^dH_G(t)=h(t)
=\sum_{i=0}^s h_it^i.
$
In other words, $h_i=\dim_k(\mathfrak n^i/\mathfrak n^{i+1})$ for
every $i$, $\mathfrak n^{s+1}=0$, and
$
e(R)-1=\ell_R(R/Q)-1=\sum_{i=1}^s h_i.
$
Since the sequence $(h_i)$ satisfies \ref{thm:balancedfiltered}(+),
Theorem~\ref{thm:balancedfiltered}, applied to the local algebra $A$
gives
$
q\alpha_q(R,Q)=q\dim_k\mathfrak n^{[q]}
\leq\sum_{i=1}^s h_i=e(R)-1.
$
The important point is that the theorem concerns the radical Hilbert
function of a filtered algebra. Indeed, the $q$th-power map on
$\mathfrak n$ need not preserve an ordinary grading of $A$ (such a
grading need not even exist). What is used  is the
inclusion $(\mathfrak n^j)^{[q]}\subseteq\mathfrak n^{qj}$, which gives
\[
\dim_k\mathfrak n^{[q]}\leq
\dim_k(\mathfrak n/\mathfrak n^j)+\dim_k\mathfrak n^{qj}
=\sum_{i=1}^{j-1}h_i+\sum_{i=qj}^s h_i.
\]
The estimate in Theorem~\ref{thm:balancedfiltered} uses only these
numbers, not a comparison with the Frobenius rank on
$\Gr_{\mathfrak n}(A)$. Since $Q$ was arbitrary, taking the maximum
over all minimal reductions gives $q\alpha_q(R)\leq e(R)-1$.
It remains to verify \ref{thm:balancedfiltered}(+) in the two particular
cases. First observe that if a sequence $(h_0,\ldots,h_s)$ is symmetric
and unimodal, then $h_i=h_{s-i}$ for every $i$ and
$h_0\leq h_1\leq\cdots\leq h_{\lfloor s/2\rfloor}$. If
$1\leq i\leq j\leq s-i$, let $j'=\min\{j,s-j\}$. Then
$i\leq j'\leq\lfloor s/2\rfloor$ and hence $h_i\leq h_{j'}=h_j$.
Thus symmetry together with unimodality implies
\ref{thm:balancedfiltered}(+).

(1) Suppose $G$ is a complete intersection. Write
$c=\edim R-d$. Since $G$ is standard graded, it can be written as
$P/(f_1,\ldots,f_c)$, where $P$ is a polynomial ring in $d+c$
variables of degree one, and the $f_i$ form a homogeneous regular
sequence of degrees $a_i$. The exact sequences for multiplication by
$f_i$ give
\[
H_G(t)=\frac{\prod_{i=1}^c(1-t^{a_i})}{(1-t)^{d+c}},
\qquad
h(t)=\prod_{i=1}^c(1+t+\cdots+t^{a_i-1}).
\]
In particular, $h_i=h_{s-i}$ with $s=\sum_{i=1}^c(a_i-1)$,
since each factor is symmetric about its middle degree.
For completeness, we explain why the coefficient sequence of the
product is unimodal. If $(b_0,\ldots,b_m)$ is a symmetric unimodal
nonnegative sequence, let $b_{-1}=0$. Its polynomial can be written as
\[
\sum_{i=0}^m b_it^i=
\sum_{j=0}^{\lfloor m/2\rfloor}(b_j-b_{j-1})
\,t^j(1+t+\cdots+t^{m-2j}).
\]
All coefficients $b_j-b_{j-1}$ are nonnegative. Thus the sequence is
a nonnegative linear combination of indicator sequences of intervals,
all with center $m/2$. The convolution of two interval indicator
sequences is symmetric and unimodal: after translating the intervals
to start at zero, the coefficient of degree $n$ in
$(1+\cdots+t^{a-1})(1+\cdots+t^{b-1})$ is
\[
\min\{n+1,a,b,a+b-1-n\}\qquad(0\leq n\leq a+b-2).
\]
These coefficients increase, are possibly constant for some time,
and then decrease. The convolution is symmetric about the sum of
the two centers. Using the displayed decomposition, the convolution
of any two symmetric unimodal nonnegative sequences is a nonnegative
linear combination of such symmetric unimodal sequences with the
same center. It is therefore symmetric and unimodal. Induction on
the number of factors proves unimodality of the coefficients of
$h(t)$. If $c=0$, the empty product is $1$ and the assertion is
immediate. We have verified \ref{thm:balancedfiltered}(+) in case (1).

(2) Suppose $G$ is Gorenstein and $c=\edim R-d\leq3$. Consider the
standard graded Artinian ring $C=G/(x_1^*,\ldots,x_d^*)$. A quotient
of a Gorenstein ring by a regular sequence is Gorenstein, so $C$
is Artinian Gorenstein. Since the $x_i^*$ are linearly independent
in $G_1$, the dimension of $C_1$ is $\dim_k G_1-d=c$; thus $C$
has embedding dimension at most three. Its Hilbert function is the
$h$-vector of $G$, by the preceding calculation. The Hilbert function
of a standard graded Artinian Gorenstein algebra is symmetric (the
multiplication pairings $C_i\times C_{s-i}\to C_s$ are perfect), and
in embedding dimension at most three it is unimodal by Stanley's
theorem \cite{Stanley}; see also Theorem~\ref{thm:gradedgor}. In the
field case the assertion is immediate. The preceding observation
again gives \ref{thm:balancedfiltered}(+). This completes the proof.
\end{proof}

\begin{corollary}\label{cor:hypersurfaceexact}
If $R$ is a hypersurface, then for every minimal reduction $Q$ and every
$q=p^r$,
$
\alpha_q(R,Q)=\alpha_q(R)=\lfloor\frac{e(R)-1}{q}\rfloor.
$
\end{corollary}

\begin{proof}
An Artinian reduction $A=R/Q$ has embedding dimension at most one
and length $E=e(R)$. By the coefficient field theorem and Nakayama's
lemma it is isomorphic to $k[t]/(t^E)$, including the regular case
$E=1$. Its positive $q$th powers have basis $t^q,t^{2q},\ldots,
t^{q\lfloor(E-1)/q\rfloor}$.
\end{proof}

\begin{corollary}\label{cor:local}
	For every parameter ideal $Q$ and $q=3^m$ with $m\geq1$, one has
	\[
	\left(\frac73\right)^m\alpha_q(R,Q)\leq\len_R(R/Q)-1.
	\]
	For $q=3$, the further inequality
	\(
	3\alpha_3(R,Q)\leq\len_R(R/Q)-1
	+2\dim_k(\n^{[3]})^2
	\)
	holds. If $(\m^2)^{[3]}\subseteq Q$, then for every $q=3^m$,
	\(
	q\alpha_q(R,Q)\leq\len_R(R/Q)-1.
	\)
	In particular, if $Q$ is a minimal reduction of $\m$, then
	$\len_R(R/Q)=e(R)$ and all of the above estimates hold with
	$\len_R(R/Q)-1$ replaced by $e(R)-1$.
\end{corollary}
\begin{proof}
	Apply Corollary~\ref{cor:seven-thirds} and Theorem~\ref{thm:main}
	to $\n$. In the last case the hypothesis implies
	$(\n^{[3]})^2=(\n^2)^{[3]}=0$, so the factor-three inequality holds.
	Furthermore, $\n^{[9]}=0$, since every element of $\n^{[3]}$ has
	zero square, hence zero cube. Therefore the inequalities for
	$m\geq2$ are immediate. If $Q$ is a minimal reduction,
	Cohen--Macaulayness gives $\len_R(R/Q)=e(R)$.
\end{proof}

\subsection{Connection to local cohomology}

Recall that  $(R,\m,k)$ is a prime characteristic Cohen--Macaulay local ring of
dimension $d$, and let $Q:=(x_1,\dots,x_d)$ be a parameter ideal.
Write $H:=H^d_{\m}(R),  H_Q:=(0:_H Q)$ and $ x:=x_1\cdots x_d.$

\begin{lemma}\label{lem:ann-localcoh}
The generalized-fraction map
$\iota_Q:R/Q\longrightarrow H,$ induced by
$(a+Q)\mapsto [\frac{a}{x_1\cdots x_d}]$
is an isomorphism onto $H_Q$.
\end{lemma}

\begin{proof}
We induct on $d$. The assertion is immediate for $d=0$. For $d>0$,	Cohen--Macaulayness implies $H^{d-1}_{\m}(R)=0$, and the long exact	sequence associated with multiplication by $x_1$ gives an isomorphism	$	H^{d-1}_{\m}(R/x_1R)\xrightarrow{\sim}(0:_H x_1).	$	Taking the annihilator of the remaining parameters and applying the	inductive hypothesis identifies the source annihilator with $R/Q$.	The connecting maps in the \v Cech complex give precisely the stated
	fraction map.
\end{proof}

\begin{theorem}\label{thm:localcoh}
	The $q$-linear map
$\Phi_{Q,q}:H_Q\longrightarrow H_Q$
defined by $\eta\longmapsto x^{q-1}F_H^r(\eta)$	is well-defined and fits in the commutative diagram	\[	\begin{tikzcd}[column sep=large,row sep=large]		R/Q \arrow[r,"F^r"] \arrow[d,"\iota_Q"',"\sim"] &	R/Q \arrow[d,"\iota_Q","\sim"']\\	H_Q \arrow[r,"x^{q-1}F_H^r"'] & H_Q.	\end{tikzcd}	\]	Moreover,
$\ker\Phi_{Q,q} \cong K_q(Q)/Q$ and $\rk_k\Phi_{Q,q} =\len_R(R/K_q(Q)).$	Thus the parameter-ideal Eggert inequality is equivalent to each of	\begin{enumerate}	\item $ 	\len_R(\ker\Phi_{Q,q})	\geq\frac{q-1}{q}(\len_R(H_Q)-1),$ 	\item $	q(\rk_k\Phi_{Q,q}-1)\leq\len_R(H_Q)-1.$  
\end{enumerate}
	
\end{theorem}
\begin{proof}
Using Lemma~\ref{lem:ann-localcoh}, every element of $H_Q$ has the displayed	fraction form, and	$x^{q-1}F_H^r\left( [\frac a x ]\right)	=x^{q-1} [\frac{a^q}{x^q} ]= [\frac{a^q}{x} ].$	This proves commutativity and all the assertions by rank--nullity.  The image of a semilinear operator is understood here as a $k$-space;	it need not be an $R$-submodule of the untwisted target.
\end{proof}

Suppose now that $R$ is complete, with canonical module $\omega_R$.
It is $k$-finite because its coefficient field is perfect. Let
$D(-):=\Hom_R(-,E_R(k))$ be Matlis duality. Local duality (see \cite{BH}) identifies
$D(H)$ with $\omega_R$ and gives
$D(H_Q)\cong\omega_R/Q\omega_R.$
For the finite Frobenius map, write $F_*^r$ for restriction of scalars;
finite-map duality identifies $D(F_*^rH)$ with $F_*^r\omega_R$. Under
this identification the dual of the linearization
$H\to F_*^rH$ of $F_H^r$ is the Cartier operator
$C_q:F_*^r\omega_R\to\omega_R$ (the Frobenius trace); see \cite{SZ}.

\begin{theorem}\label{thm:cartier}
Let
$J_q(Q)=C_q\big(F_*^r(x^{q-1}\omega_R)\big)\subseteq\omega_R.$
Then $\len_R(R/K_q(Q))
=\len_R(\frac{J_q(Q)+Q\omega_R}{Q\omega_R}).$	In particular, the parameter-ideal Eggert inequality is equivalent to
$\len_R(\frac{J_q(Q)+Q\omega_R}{Q\omega_R})$.
\end{theorem}
\begin{proof}	Linearize $\Phi_{Q,q}$ as a map $H_Q\to F_*^r H_Q$.	By $	D(H_Q)\cong\omega_R/Q\omega_R $ its Matlis dual is	\[	F_*^r(\omega_R/Q\omega_R)\longrightarrow\omega_R/Q\omega_R,	\qquad F_*^r u\longmapsto C_q(F_*^r(x^{q-1}u))\pmod{Q\omega_R}.	\]	Indeed, multiplication by $x^{q-1}$ is self-dual before applying the	Cartier operator. This formula is well-defined because for $1\leq i\leq d$,	$	x^{q-1}x_i=x_i^q\prod_{j\ne i}x_j^{q-1}	$	and $C_q(F_*^r(x_i^q v))=x_iC_q(F_*^r v)$.	Exactness of Matlis duality and equality of lengths under duality give
$\len_R(R/K_q(Q))
=\len_R (\frac{J_q(Q)+Q\omega_R}{Q\omega_R} ) $, since the length of the image of the	linearized map is its semilinear rank over the perfect field $k$.	Now apply Theorem~\ref{thm:localcoh}.
\end{proof}

Fix $q=p^r$. Let $S:=k[[X_1,\ldots,X_n]]$, let
$I=(f_1,\ldots,f_n)$ be a parameter ideal, and let $A=S/I$ and
$g=f_1\cdots f_n$. For an ideal $L\subseteq S$, let
$L^{[1/q]}$ denote the smallest ideal $U$ such that $L\subseteq U^{[q]}$.
Such roots exist in $S$: write each generator in the Frobenius basis
$\{X^\alpha:0\leq\alpha_i<q\}$ over $S^{[q]}$ and take the ideal of all
$q$th roots of its coefficients in that basis. Equivalently,
$L^{[1/q]}=\Tr_q(F_*^r L)$, where $\Tr_q:F_*^r S\to S$ is the
standard Cartier trace that extracts the coefficient indexed by
$(q-1,\dots,q-1)$ in this basis. 

\begin{corollary}\label{cor:ci}	For $L_q=(g^{q-1})^{[1/q]}$ one has	$	\dim_k A^{[q]}=\len_S\big((I+L_q)/I\big).	$	Eggert's inequality for $A$ is equivalent to	$	\len_S(S/(I+L_q))	\geq\frac{q-1}{q}(\len_S(S/I)-1).	$
\end{corollary}
\begin{proof}	Apply Theorem~\ref{thm:cartier} to $S$ and the parameter ideal $I$,	using $\omega_S\cong S$. The equality	$\Tr_q(F_*^r(g^{q-1}S))=L_q$ gives the first assertion. Subtract	$\len_S((I+L_q)/I)$ from $\len_S(S/I)$ to obtain the desired claim.
\end{proof}
\iffalse
\begin{example}[The hypersurface case]	For $A=k[[X]]/(X^N)$ with $N\geq 1$,	\[	L_q=(X^{\lfloor N(q-1)/q\rfloor}),\qquad	\dim_k A^{[q]}=1+\left\lfloor\frac{N-1}{q}\right\rfloor.	\]	Thus Eggert's inequality holds. In particular, every Artinian	hypersurface over $k$ satisfies the conjecture. If a Cohen--Macaulay	local ring is a hypersurface and $Q$ is a parameter reduction, then	$\edim(R/Q)=\edim(R)-d\leq1$: the $d$ generators of $Q$ are linearly	independent modulo $\m^2$, as their initial linear forms give	homogeneous system of parameters in $\gr_{\m}(R)$. (If their span	had smaller dimension, the ideal they generate could not have	height $d$.) Hence the higher parameter-ideal inequality holds for	hypersurfaces as well.
\end{example}
\fi

Let 
$E:=E_S(k)=H^n_{\m_S}(S)
\cong k[Y_1,\dots,Y_n].$
Here the divided-power monomial $Y^{[\alpha]}$ corresponds to the
 $[X_1^{-\alpha_1-1}\cdots X_n^{-\alpha_n-1}]$.
The action of $X_i$ is contraction: it decreases the $i$th index by
one, with value zero if that index was zero. For an $\m_S$-primary
ideal $I$, its inverse system is $M=I^\perp=(0:_E I)$.
Matlis duality gives $\dim_k M=\len_S(S/I)$, and conversely every
nonzero finite-dimensional $S$-submodule of $E$ is obtained in this way.
Define the $q^{-1}$-linear compression
$P_q:E\to E$ via 
$\sum_\alpha c_\alpha Y^{[\alpha]}\mapsto
\sum_\alpha c_{q\alpha}^{1/q}Y^{[\alpha]}.$
For the natural pairing $\langle f,u\rangle$ given by the constant
coefficient of the contraction $f\cdot u$, we have
$\langle f,P_q(u)\rangle^q=\langle f^q,u\rangle.$

\begin{proposition}\label{prop:inverse}	Let $M=I^\perp$ and $A=S/I$. Then $P_q(M)$ is an $S$-submodule of $E$	and	\[	P_q(M)=\{f\in S:f^q\in I\}^\perp,	\qquad \dim_kP_q(M)=\dim_k A^{[q]}.	\]
Then Eggert's conjecture in embedding dimension at most $n$ is	equivalent to $	q(\dim_k P_q(M)-1)\leq\dim_k M-1,	$ for every nonzero finite-dimensional	$S$-submodule $M\subseteq E$.
\end{proposition}
\begin{proof}	Since $P_q(f^q\cdot u)=k\cdot P_q(u)$, the image is an $S$-submodule.	By $\langle f,P_q(u)\rangle^q=\langle f^q,u\rangle$, a power series $k$ annihilates $P_q(M)$ under the	pairing if and only if $f^q$ annihilates $M$ under the pairing, that	is, if and only if $f^q\in I$. The pairing annihilator and the module	annihilator agree for contraction-stable subspaces. Matlis duality	then identifies $P_q(M)$ with $J^\perp$, where $J=\{f:f^q\in I\}$.	Since $S/J\to A^{[q]}$ is a Frobenius-semilinear bijection, the dimensions	agree. Every Artinian local $k$-algebra of embedding dimension at most	$n$ is a quotient of $S$, which proves the equivalence.
\end{proof}

\subsection{Connection to integral closure}

We first isolate a count of dimensions in one variable. The extensions
of $k$ appearing in the lemma can have arbitrary degree.

\begin{lemma}\label{lem:degrees}	Fix $D\ge1$ and fields $L_1,\ldots,L_b$ containing $k$.
Let
$G:=\bigoplus_{d=1}^{D-1}G_d
\subseteq\prod_{j=1}^b tL_j[t]/(t^D)$
be a finite-dimensional graded $k$-subalgebra, where
$t$ has degree one. Then, for every integer $n\ge1$,
$\sum_{d=1}^{D-1}\dim_k G_d	\ge
n\sum_{\substack{d\ge1\\nd<D}}\dim_k G_d.$
\end{lemma}

\begin{proof}
We first prove the assertion when $b=1$. Write
$G_d=W_dt^d$ and $ W_d\subseteq L,$
where each $W_d$ is a $k$-vector subspace of $L$.
Since $G$ is a subalgebra, we have
$W_dW_e\subseteq W_{d+e}$
whenever  $d+e<D.$ Let $a$ be the largest integer $d$ such that $nd<D$
and $W_d\ne0$. If no such integer exists, then the
right-hand side of the desired inequality is zero, and
there is nothing to prove. By the choice of $a$, we have
$W_d=0$ for $d>a$  with $nd<D.$
Moreover, $nd\le na<D$ for every $1\le d\le a$.
Consequently,
\[\sum_{\substack{d\ge1,nd<D}}\dim_kW_d=\sum_{d=1}^a\dim_kW_d.
\]
Choose a nonzero element $u\in W_a$. For every
$1\le d\le a$ and $0\le j<n$, multiplication by $u^j$	defines a $k$-linear map
$\varphi_{d,j}:W_d \longrightarrow W_{d+ja}$
by assigning		$w \longmapsto u^jw.$
The inclusion in the indicated target follows from
$W_aW_e\subseteq W_{a+e}$. Also,
$d+ja\le a+(n-1)a=na<D,$
so the target degree is less than $D$.
Since $L$ is a field and $u\ne0$, multiplication by
$u^j$ is injective. Hence
$\dim_kW_{d+ja}\ge\dim_kW_d.$
For each fixed $j$, the degrees $d+ja$, as $d$ runs
from $1$ to $a$, form the interval
$[ja+1,(j+1)a].$
These intervals are pairwise disjoint for
$0\le j<n$. Summing the preceding dimension inequalities
over all $d=1,\ldots,a$ and $j=0,\ldots,n-1$, we obtain
\[\begin{aligned}
\sum_{e=1}^{D-1}\dim_kW_e
&\ge\sum_{j=0}^{n-1}\sum_{d=1}^a
\dim_kW_{d+ja} \ge
\sum_{j=0}^{n-1}\sum_{d=1}^a
\dim_kW_d\\
&=n\sum_{d=1}^a\dim_kW_d =n\sum_{\substack{d\ge1\\nd<D}}\dim_kW_d.
\end{aligned}	\]	This proves the assertion for one field.		We now proceed by induction on $b$. Suppose $b>1$ and	that the assertion holds for products of $b-1$ fields.	Let
$\pi:G\longrightarrow tL_1[t]/(t^D)$
be the projection onto the first coordinate. Set
$A:=\pi(G)$ and $ K:=\ker(\pi).$
Both $A$ and $K$ are graded subalgebras. The algebra $A$
is contained in a truncated polynomial ring over the
field $L_1$, while $K$ is naturally contained in
$\prod_{j=2}^b tL_j[t]/(t^D).$
Thus the one-field case applies to $A$, and the induction
hypothesis applies to $K$.
For every $d$, projection induces an exact sequence
of $k$-vector spaces
\[	0\longrightarrow K_d\longrightarrow G_d	\longrightarrow A_d\longrightarrow0.	\]	In particular,
$\dim_kG_d=\dim_kK_d+\dim_kA_d.$	Adding the inequalities for $A$ and $K$, and using	this dimension equality in every degree, gives
$\sum_{d=1}^{D-1}\dim_kG_d	\ge	n\sum_{\substack{d\ge1\\nd<D}}\dim_kG_d.$
This completes the induction on $b$.
\end{proof}

By $\overline I$ we mean the integral closure of $I$. For $n\geq 1$, set
$K_n(I):=\{x\in R:x^n\in I\}.$

\begin{theorem}\label{thm:integrally-closed-eggert}
Let $(R,\mathfrak m,k)$ be a Noetherian local ring and let
$I\subsetneq R$ be an $\mathfrak m$-primary integrally closed ideal.
Then $K_n(I)$ is an ideal of $R$, and
$$(\ast):\quad
\ell_R(R/I)-1\geq
n\bigl(\ell_R(R/K_n(I))-1\bigr).$$
In particular, suppose that $R/I$ admits a perfect coefficient
field $k$ of characteristic $p>0$. Let
$\mathcal N:=\mathfrak m/I.$
Then, for every $q=p^r$ with $r\geq1$, one has
$\dim_k\mathcal N	\geq q\dim_k\mathcal N^{[q]}.$
\end{theorem}

\begin{proof}
We first prove the length inequality. If $\dim R=0$, then	$\mathfrak m$ is nilpotent. Since $I$ is $\mathfrak m$-primary,	there is an integer $N\geq1$ such that	$\mathfrak m^N\subseteq I$. Thus, for every $x\in\mathfrak m$,	we have $x^N\in I$, so $x$ is integral over $I$. Consequently,	$\mathfrak m\subseteq\overline I=I$, and hence $I=\mathfrak m$.	In this case the desired inequality is immediate.
We may therefore assume that $\dim R>0$. Since every nilpotent	element is integral over every ideal, the equality	$\overline I=I$ implies that the nilradical of $R$ is contained	in $I$. We may consequently replace $R$ by its reduction when	applying the valuative criterion for integral dependence.	By the valuative criterion for integral closure, there is a finite	family of discrete rank-one valuations 
$\{	v_1,\ldots,v_b\}$
on the fraction fields of the relevant minimal-prime quotients
of $R_{\mathrm{red}}$, normalized to have value group $\mathbb Z$,
(see \cite[6.8.3]{HS})	such that
\[I=\overline I=\{x\in R:v_j(x)\geq c_j
\text{ for every }j=1,\ldots,b\},
\]
where $c_j:=v_j(I):=\inf\{v_j(x):x\in I\}>0$. Here, as usual, the value of an element
in the kernel of the corresponding quotient map is understood
to be $+\infty$.
For completeness, the finiteness of the family can also be seen
by starting with the full valuative intersection and successively
adding a valuation whenever the current finite intersection	strictly contains $I$. This produces a strictly descending chain	of ideals containing $I$, which must terminate because $R/I$	has finite length. Valuations for which $v_j(I)=0$ can be	discarded.
Set
$D:=\operatorname{lcm}(c_1,\ldots,c_b)$ and $ e_j:=\frac{D}{c_j}.$
For $0\leq d\leq D$, define
	\[
	F_d:=\{x\in R:e_jv_j(x)\geq d
	\text{ for every }j=1,\ldots,b\}.
	\]
Then
$F_0=R, F_1=\mathfrak m,F_D=I.$
Moreover,
$F_aF_b\subseteq F_{a+b}$ whenever $a+b\leq D.$
Indeed, this follows directly from the additivity of each
valuation.
Consider the graded $k$-algebra
$G:=\bigoplus_{d=1}^{D-1}G_d$ where	$G_d:=F_d/F_{d+1}$ and multiplication is induced by the inclusions	$F_aF_b\subseteq F_{a+b}$. Products of degree at least $D$	are declared to be zero. Since	$\mathfrak m F_d\subseteq F_{d+1}$, each $G_d$ is a	$k$-vector space.
	We next construct an embedding
$G\hookrightarrow
\prod_{j=1}^b tL_j[t]/(t^D),$
where $L_j$ is the residue field of the valuation ring associated	to $v_j$. The residue map from $R$ to $L_j$ factors through	$k=R/\mathfrak m$, so we regard $L_j$ as a field extension of $k$.
Fix $j$. Choose a uniformizer $\pi_j$ for the valuation $v_j$.	For $d$ divisible by $e_j$, define the $j$th coordinate of the	map on $G_d$ by
\[	F_d/F_{d+1}\longrightarrow L_jt^d,
\qquad	x+F_{d+1}\longmapsto	\overline{\frac{x}{\pi_j^{d/e_j}}}\,t^d.	\]	If $e_j$ does not divide $d$, define this coordinate to be zero.
This map is well-defined. Indeed, if $x$ is replaced by
$x+z$ with $z\in F_{d+1}$, then
$e_jv_j(z)\geq d+1,$
so, when $e_j\mid d$, the element
$z/\pi_j^{d/e_j}$ has positive valuation and hence has zero
residue. Notice also that the $j$th coordinate is nonzero
precisely when
$e_jv_j(x)=d.$ Combining these coordinate maps gives a graded $k$-algebra
homomorphism as in graded-embedding. To see that it	is injective, suppose that all coordinates of the class of	$x\in F_d$ vanish. Then	$e_jv_j(x)>d$ for every $j.$	Since the valuations are integer-valued, this implies	$e_jv_j(x)\geq d+1$ for every $j$, and therefore	$x\in F_{d+1}$. Thus the class of $x$ in $G_d$ is zero.
The compatibility with multiplication follows from the	multiplicativity of the residue maps: equality in
$e_jv_j(xy)=e_jv_j(x)+e_jv_j(y)$	at the relevant degree occurs precisely when equality occurs	in both valuation inequalities for $x$ and $y$.
We can now apply Lemma \ref{lem:degrees} for graded subalgebras of	products of truncated polynomial rings. It gives, for every	$n\geq1$,
$$(+):\quad		\sum_{d=1}^{D-1}\dim_kG_d		\geq		n\sum_{\substack{d\geq1,nd<D}}\dim_kG_d.$$
We identify the two sides with the lengths in the statement.
First, since $F_1=\mathfrak m$ and $F_D=I$, we have
$\ell_R(R/I)-1
=\ell_R(\mathfrak m/I)	=\sum_{d=1}^{D-1}\dim_kG_d.$	On the other hand, for every $x\in R$,
\[x^n\in I
\iff nv_j(x)\geq c_j\quad\text{for every }j
\iff e_jv_j(x)\geq\frac Dn
\quad\text{for every }j.
\]
Since the valuations are integer-valued, this is equivalent to
$x\in F_{\lceil D/n\rceil}.$	Consequently,
$K_n(I)=F_{\lceil D/n\rceil},$	which in particular proves that $K_n(I)$ is an ideal.	Moreover,
$$ \ell_R(R/K_n(I))-1
=\ell_R(\mathfrak m/F_{\lceil D/n\rceil})  =\sum_{1\leq d<\lceil D/n\rceil}\dim_kG_d =\sum_{\substack{d\geq1,nd<D}}\dim_kG_d.
$$	Substituting these identities into $(+)$	proves $(\ast)$.	 Since $k$ is perfect, Frobenius map is a $q$-semilinear map whose	associated field automorphism is an automorphism of $k$. Its kernel is
$\ker(\varphi_q)=K_q(I)/I.$	Therefore, by the dimension formula for semilinear maps,
$$\dim_k\mathcal N^{[q]} =\dim_k\operatorname{Im}(\varphi_q)  =\dim_k\mathcal N-\dim_k(K_q(I)/I)  =\ell_R(R/K_q(I))-1.$$	Also,
$\dim_k\mathcal N=\ell_R(R/I)-1.$
Applying $(\ast)$ with $n=q$ now
yields
$\dim_k\mathcal N
\geq q\dim_k\mathcal N^{[q]},$	as desired.
\end{proof}
The following  answers Bergman's power-subspace question
\cite[Question~16]{Bergman} for the indicated class.
\begin{corollary}\label{cor:curves}	Let $\N$ be a finite-dimensional $k$-subalgebra of	$\prod_{j=1}^b t_jL_j[t_j]/(t_j^{c_j})$, with $L_j/k$ field extensions.	For every $n\ge1$, the set $H_n=\{x\in\N:x^n=0\}$ is a vector subspace	and $\dim_k\N\ge n\dim_k(\N/H_n)$.	In particular, Eggert's inequality holds for these subalgebras over any	perfect field of positive characteristic. Also, if every nonzero element	of a subspace $V\subseteq\N$ has nonzero $n$th power, then	$\dim_k\N\ge n\dim_k V$ in any characteristic.
\end{corollary}

\begin{proof}	With $D=\operatorname{lcm}(c_1,\ldots,c_b)$, substitute	$t_j=t^{D/c_j}$ in each coordinate. These substitutions are injective	into the respective rings $L_j[t]/(t^D)$. Filter $\N$ by its intersection	with the elements of order at least $d$ in every coordinate.	The leading coefficients embed its associated graded algebra into	the product in Lemma~\ref{lem:degrees}. An element has zero $n$th power	exactly when every coordinate has order at least $\lceil D/n\rceil$.	The lemma gives the first inequality. For the last assertion use	$V\cap H_n=0$.  
\end{proof}

\begin{example}\label{ex:curve}
Assume that $\operatorname{char}(k)=5$, and let
$(R,\mathfrak m)=k[[t^4,t^6,t^9]].$
Set
$I:=R\cap t^{61}k[[t]], 
A:=R/I, \mathfrak n:=\mathfrak m/I.$
The ideal $I$ is integrally closed by the $t$-adic valuation.
The numerical semigroup $S=\langle4,6,9\rangle$ has gaps
\[1,2,3,5,7,11.	\]
Since the monomials $t^s$, for $s\in S$ and $s<61$, form a	$k$-basis of $A$, we get
$\dim_k\mathfrak n=60-6=54.$
We first compute the actual Frobenius image. Since	$\operatorname{char}(k)=5$, it is spanned by the fifth powers	of the monomial basis elements of $\mathfrak n$. The positive	elements of $S$ at most $12$ are	\[	4,6,8,9,10,12.	\]	Consequently,	\[	\mathfrak n^{[5]}	=	\langle t^{20},t^{30},t^{40},t^{45},t^{50},t^{60}\rangle_k,	\qquad	\dim_k\mathfrak n^{[5]}=6.	\]	As an ideal of $A$, it is generated by	$t^{20},t^{30},t^{45}$.
We next compute the $\mathfrak n$-adic orders. Every $d\in S$	has a unique expression	\[	d=4a+6b+9c,\qquad a\geq0,\quad b,c\in\{0,1\}.	\]	Indeed, $d\equiv2b+c\pmod4$ determines $b,c$ uniquely.	Moreover, this expression has the maximum possible number	of summands: the replacements	\[	9+9=6+6+6,\qquad 6+6=4+4+4	\]	increase the number of summands until at most one $6$ and	one $9$ remain. Hence, for $d<61$,
$\operatorname{ord}_{\mathfrak n}(t^d)=a+b+c.$ In particular, the monomials of order five correspond to	the solutions of $a+b+c=5$, with $b,c\in\{0,1\}$. Their	exponents are	\[	20,\quad22,\quad25,\quad27.	\]	Thus
$\dim_k(\mathfrak n^5/\mathfrak n^6)=4$.	Now consider the associated graded ring
$G=\operatorname{gr}_{\mathfrak n}(A)	=\bigoplus_{j\geq0}\mathfrak n^j/\mathfrak n^{j+1}.$	Writing $x^*$ for the initial form of $x$, we have	\[	(t^6)^2=t^{12}\in\mathfrak n^3,\qquad	(t^9)^2=t^{18}\in\mathfrak n^3.	\]	Therefore
$(t^6{}^*)^2=(t^9{}^*)^2=0.$
Similarly, since
$\operatorname{ord}_{\mathfrak n}(t^{10})=2, 
\operatorname{ord}_{\mathfrak n}(t^{50})=12,$	we also have $(t^{10}{}^*)^2=0$.
It follows that the fifth powers of the initial forms	corresponding to $t^6,t^9,t^{10}$ vanish. The only nonzero	fifth powers of the initial forms of the monomial generators	$t^4,t^6,t^8,t^9,t^{10},t^{12}$ are therefore	\[	(t^4{}^*)^5=(t^{20})^*,\qquad	(t^8{}^*)^5=(t^{40})^*,\qquad	(t^{12}{}^*)^5=(t^{60})^*.	\]	Consequently,
$\dim_k(G_+^{[5]})=3.$
Thus we obtain	\[	\dim_k\mathfrak n^{[5]}=6,	\qquad	\dim_kG_+^{[5]}=3,	\qquad	\dim_k(\mathfrak n^5/\mathfrak n^6)=4.	\]	The discrepancy between the first two numbers comes from	the fact that the nonzero fifth powers	$t^{30},t^{45},t^{50}$ in $A$ disappear upon passage to	the associated graded ring. Hence the associated graded	ring detects only half of the actual Frobenius rank.
\end{example}

\begin{corollary}\label{cor:defect}	Let $J$ be any $\m$-primary ideal in a Noetherian local ring $R$ of	characteristic $p>0$, and let $q=p^r$. Let	$\delta=\ellR(\overline J/J)$ and	$\epsilon=\ellR(K_q(\overline J)/K_q(J))$. Then	\[	\ellR(R/J)-1-q\bigl(\ellR(R/K_q(J))-1\bigr)\ \ge\ \delta-q\epsilon .	\]	In particular the full bound holds whenever $\delta\ge q\epsilon$,	including when $K_q(J)=K_q(\overline J)$.
\end{corollary}

\begin{proof}	In characteristic $p$ the inverse images $K_q(J)$ and $K_q(\overline J)$	under Frobenius are ideals. Apply Theorem~\ref{thm:integrally-closed-eggert} to $\overline J$	and use length additivity for $J\subseteq\overline J$ and	$K_q(J)\subseteq K_q(\overline J)$.
\end{proof}

\begin{example}	Equality is possible for every prescribed positive value of $h_5$.	More generally, let $R=k[[X_1,\ldots,X_b]]$ in characteristic $p$ and	take  $I=(X_iX_j\ (i<j),\ X_i^{qm+1}\ (1\le i\le b)),$  where	$q=p^r$ and $m\ge1$. A series lies in $I$ exactly when its restriction	to every coordinate axis has order at least $qm+1$. Each condition	is the inverse image of an integrally closed ideal in $k[[t]]$.	Their intersection is integrally closed, since integral dependence is	preserved by ring homomorphisms. A basis of $\m/I$ consists of	$X_i^j$ with $1\le i\le b$ and $1\le j\le qm$. The $q$th-power	image has basis $X_i^{qj}$ for $1\le j\le m$. Thus	$h_q=b$ and $\dim_k\N=bq =q\dim_k\N^{[q]}$ over a perfect field.
\end{example}

\begin{notation}

Let $J:=\overline I$, $\delta:=\ellR(J/I)$ and
$\epsilon=:\ellR(K_q(J)/K_q(I))$. More generally we can use any
proper ideal $J\supseteq I$ given by finitely many valuation conditions.
Choose a common cutoff $D$ and integral multiples $\nu_j$ of discrete
valuations, positive on $\m$, such that
\[
F_d:=\{x\in R:\nu_j(x)\ge d\text{ for all }j\},\qquad J:=F_D.
\] 
\end{notation}
We allow valuations on domain quotients with value $+\infty$ on
the kernel. In positive dimension such a description of $\overline I$
follows from the valuative criterion \cite[Thm.~6.8.3]{HS} and
the descending chain condition in $R/I$. Rescale so $D=qa$ for
an integer $a\ge1$. Thus $K_q(J)=F_a$. Set $g_d:=\ellR(F_d/F_{d+1})$.

\begin{proposition}\label{th:boundary}
	With this notation
$
		\Dq(I)\ \ge\ \delta-q\epsilon+(q-1)g_a.
$
	In particular $\Dq(I)\ge0$ if $F_{a+1}\subseteq K_q(I)$.
	This holds, for instance, if $F_{D+1}\subseteq I\subseteq F_D$.
\end{proposition}

\begin{proof}
	We first establish the following estimate for the valuation filtration:
$$(+)
		\sum_{1\le d<D}g_d
		\ge
		q\sum_{1\le d<a}g_d+(q-1)g_a.
$$
 For each valuation $\nu_j$,
	write $\nu_j=e_jv_j$, where $v_j$ is a normalized discrete
	valuation, and let $\pi_j$ be a uniformizer in the corresponding
	valuation ring. The residue field of this valuation ring will
	be denoted by $L_j$.
For $1\le d<D$, the residue of
${x}/{\pi_j^{d/e_j}} 
$
	defines a coefficient in $L_j$ when $e_j\mid d$; when
	$e_j\nmid d$, we take the corresponding coefficient to be zero.
	In this way, we obtain a graded map
$
	\bigoplus_{1\le d<D}F_d/F_{d+1}
	\longrightarrow
	\prod_j tL_j[t]/(t^D).
$
	The map is injective: indeed, a class represented by $x\in F_d$
	maps to zero in every coordinate precisely when
	$\nu_j(x)\ge d+1$ for every $j$, that is, when
	$x\in F_{d+1}$.
Moreover, these maps respect multiplication whenever the
	product has degree less than $D$. Thus the image is a graded
	subalgebra.
	
	We now prove $(+)$. We may
	successively project onto the different valuation coordinates
	and pass to the kernels. Since dimensions add in each graded
	degree, it is enough to establish the estimate for a graded
	subalgebra
$
	C=\bigoplus_{1\le d<D}W_dt^d
	\subseteq L[t]/(t^D),
$
	where $L$ is a field and $W_d$ is an $L$-vector space.
Suppose first that $W_a\ne0$. Choose a nonzero element
	$u\in W_a$. Multiplication by $u^j$ gives an injective map
$
	W_d\longrightarrow W_{d+ja}
$
	for every $1\le d<a$ and every $0\le j<q$.
	Indeed, $L$ is a field and $u\ne0$. The target degrees
$
	d,\ d+a,\ \ldots,\ d+(q-1)a
$
	are all distinct and are strictly less than $D=qa$.
	For $d=a$, the same argument gives injections
$
	W_a\longrightarrow W_{2a},\ldots,W_{(q-1)a}.
$
	Thus we obtain $q-1$ copies of $W_a$ in degrees below $D$.	
	Since the degrees arising from different pairs $(d,j)$ are
	distinct, these subspaces are linearly independent degree by
	degree. Consequently,
	\[
	\sum_{1\le d<D}\dim_L W_d
	\ge
	q\sum_{1\le d<a}\dim_L W_d
	+(q-1)\dim_L W_a.
	\]
	
	If $W_a=0$, let $b<a$ be the largest integer for which
	$W_b\ne0$. Choose $0\ne u\in W_b$. Since $W_d=0$ for
	$b<d<a$, it is enough to consider the degrees $1,\ldots,b$.
	Multiplication by $u^j$, for $0\le j<q$, gives injections
$
	W_d\longrightarrow W_{d+jb}.
$
	All these target degrees are less than $qb<D$, and they
	are distinct. Hence
	\[
	\sum_{1\le d<D}\dim_L W_d
	\ge q\sum_{1\le d<a}\dim_L W_d.
	\]
	This also implies the required estimate, since $W_a=0$.
	If every $W_d$ with $d<a$ is zero, the assertion is
	immediate.
This proves $(+)$.
	
	We now use the length formulas
$
	\ell_R(\mathfrak m/I)
	=\delta+\sum_{1\le d<D}g_d
$
	and
$
	\ell_R(\mathfrak m/K_q(I))
	=\epsilon+\sum_{1\le d<a}g_d.
$
	Substituting the estimate above gives
	\[
	\begin{aligned}
		\ell_R(\mathfrak m/I)
		&\ge
		\delta+q\sum_{1\le d<a}g_d+(q-1)g_a\\
		&=
		\delta-q\epsilon+(q-1)g_a
		+q\ell_R(\mathfrak m/K_q(I)).
	\end{aligned}
	\]
	Therefore
$
	\Dq(I)\ge
	\delta-q\epsilon+(q-1)g_a.
$	It remains to discuss the nonnegativity assertion. The
	Frobenius map induces a map
	\[
	F_a/F_{a+1}\longrightarrow J/I,
	\qquad
	x+F_{a+1}\longmapsto x^q+I.
	\]
	More precisely, its image contains the image of $F_a$ under
	the $q$th-power map, which is $K_q(J)/K_q(I)$.
	The map is well-defined because
$
	F_{a+1}^q\subseteq F_{D+q}\subseteq I
$
$
	\delta\ge\epsilon.
$
If $F_{a+1}\subseteq K_q(I)$, then the map
$
	F_a/F_{a+1}\longrightarrow K_q(J)/K_q(I)
$
	is injective as well as surjective onto its image, and
	its image is the entire target. Hence
$
	g_a\ge\epsilon.
$
	It follows that
	\[
	\begin{aligned}
		\Dq(I)
\ge\delta-q\epsilon+(q-1)g_a
\ge\delta-q\epsilon+(q-1)\epsilon=\delta-\epsilon\ge0.
	\end{aligned}
	\]
	Finally, if
$
	F_{D+1}\subseteq I\subseteq F_D,
$
	then $F_{a+1}^q\subseteq F_{D+q}\subseteq I$,
	so $F_{a+1}\subseteq K_q(I)$. This gives the
	last assertion.
\end{proof}

\begin{example}\label{ex:boundary}
	In $k[[X,Y]]$ take $I$ generated by all monomials of degree $2q$
	except $X^qY^q$, together with $\m^{2q+1}$. Then
	$J=\m^{2q}$, since $(X^qY^q)^2=X^{2q}Y^{2q}\in I^2$ and $\m^{2q}$
	is defined by the total-degree valuation.
	Here $\delta=\epsilon=1$ and $\delta-q\epsilon=1-q<0$.
	Theorem~\ref{th:boundary} applies with $a=q$ and $g_a=q+1$.
\end{example}

More generally, in a power series ring over $k$, every ideal between
$\m^{n+1}$ and $\m^n$ satisfies $\Dq(I)\ge0$ for every $q$. Take
$J=\m^n$ in Theorem~\ref{th:boundary} and use the total-degree
valuation multiplied by $q$. Then $D=qn$ and $F_{D+1}=\m^{n+1}$,
regardless of the choice of subspace $I/\m^{n+1}$.

\begin{discussion}
 Suppose now that $J=\{x:v(x)\ge c\}$ for one discrete valuation
 positive on $\m$, and $\m J\subseteq I\subseteq J$. Keep $\delta,\epsilon$
 as above. In $A:=R/I$ write $D_0:=J/I$, $H:=K_q(J)/I$ and $B:=\m/J$.
 Then
 \[
 \N D_0=0,\qquad H^q\subseteq D_0,\qquad H^{q+1}=0
 \]
 where the exponents denote ordinary products. The value of a nonzero
 class in $B$ is well defined since it is less than $c$. The same
 convention applies to elements of $\N$ outside $D_0$. Let
 \[
 a:=\max\bigl(\{v(x):x\in\m,\ qv(x)<c\}\cup\{0\}\bigr),
 \qquad r:=\ellR(\m/K_q(J)).
 \]
 Here $a$ is the largest attained value below $c/q$, with the indicated
 convention if the set is empty.
\end{discussion}

\begin{notation}
i) Choose a $k$-linear complement $E$ to $K_q(I)/I$ in $H:=K_q(J)/I$.
 Then
$\dim E=\epsilon$ and $x^q\ne0$ for every $0\ne x\in E$. In particular
$x\notin D_0$ and $(q-1)v(x)<c$, since otherwise $x^{q-1}\in D_0$
would give $x^q=0$. 

ii) Define the decreasing filtration
\[
E_i=\{0\}\cup\{0\ne x\in E:ia+(q-i)v(x)\ge c\},\qquad
e_i=\dim_k E_i\qquad(0\le i\le q).
\]
These are subspaces, since for $i<q$ the condition is a lower bound
on the value. We have $E_0=E$, $E_q=0$, and $v(x)>a$ for $0\ne x\in E$.
\end{notation}
\begin{fact}\label{fkd}	We use the following elementary dimension argument.
	If a homogeneous polynomial map from an $n$-dimensional
	vector space to an $m$-dimensional vector space has
	the origin as its only zero over an algebraically
	closed field, then $m\ge n$.
\end{fact}\begin{proof}	
	Indeed, after choosing coordinates, its components
	give $m$ homogeneous polynomials in $n$ variables.
	If $m<n$, the ideal generated by these polynomials
	has height at most $m<n$, by Krull's height theorem.
	Its zero locus therefore contains a nonzero point.
\end{proof}
\begin{proposition}\label{th:one}
	For every $1\le s\le q$ we have
$
		\ellR(\m/J)\ \ge\ qr+\sum_{i=1}^{q-1} e_i+(q-s)(\epsilon-e_s).
$
	If $E_{s-1}=E$ and $E_s=0$ for some $s$, then
	$\Dq(I)\ge\delta-\epsilon\ge0$. This holds in particular when
	all nonzero elements of $E$ have the same value.
\end{proposition}

\begin{proof}
	We divide the proof into three steps.
	
	\medskip
	\noindent
	\text{Step 1: Construction of a subspace of dimension $qr$.}
Choose a $k$-vector-space complement $P$ of $H$ in
	$\mathcal N$. Thus
	\[
	\mathcal N=P\oplus H,
	\qquad
	\dim_kP=\ell_R(\mathfrak m/K_q(J))=r.
	\]
	
	Suppose first that $a>0$. By the definition of $a$, we
	can choose $u\in\mathcal N$ with $v(u)=a$.
	For every nonzero $y\in P$, we have
$
	1\le v(y)\le a.
$
	Indeed, $y$ belongs to $\mathcal N$, and a value
	strictly larger than $a$ would contradict the maximality
	of $a$.
Consider the subspace of $B$ generated by
$
	P,\ uP,\ u^2P,\ldots,u^{q-1}P,
$
	and denote its image in $B$ by $W$.
	For every $0\le j<q$, the nonzero elements of $u^jP$
	have values in the interval
$
	(ja,(j+1)a].
$
	These intervals are pairwise disjoint. Moreover,
$
	qa<c
$
	by the definition of $a$. Hence none of these products
	vanishes in $B$, and no nontrivial linear combination
	of elements from different summands can vanish.
	Multiplication by $u^j$ is injective on $P$, since $R$
	is a domain. Therefore
$
	\dim_k W=qr.
$
We also record a useful consequence of this construction.
	If an element of $W$ has valuation greater than $ia$,
	then all its components coming from
$
	P,\ uP,\ldots,u^{i-1}P
$
	must vanish. Consequently, such an element comes from
	$u^iP\oplus\cdots\oplus u^{q-1}P$.
	If $a=0$, the definition of $a$ implies
	$\mathfrak m\subseteq K_q(J)$, so $r=0$.
	In this case we let $W=0$.
	
	\medskip
	\noindent
	\text{Step 2: Construction of the subspace $T$.}
Fix $s$ with $1\le s\le q$, and choose a vector-space
	complement $U$ such that
$
	E=E_s\oplus U.
$
	Thus
$
	\dim_kU=\epsilon-e_s.
$
	We construct a subspace $T$ of $B$ satisfying
$
	\dim_kT=(q-s)(\epsilon-e_s)
$
	and
$
	\dim_k(W+T)=qr+(q-s)(\epsilon-e_s).
$	
	There is nothing to prove if $s=q$ or $U=0$, so
	assume otherwise. Choose a nonzero element $z\in U$
	having maximal valuation among the nonzero elements
	of $U$, and let $b=v(z)$.
Since $U\cap E_s=0$, we have $z\notin E_s$, and hence
$
	sa+(q-s)b<c.
$
	For $s\le j<q$, consider the subspaces
$
	u^jz^{q-j-1}U.
$
	Let $T$ be the image in $B$ of their sum.	
	We claim that these summands are independent in $B$.
	Indeed, if $0\ne y\in U$, then
$
	v(y)\le b,
$
	and therefore
	\[
	\begin{aligned}
		&qa+(q-j-1)(b-a)\\
		&\qquad<
		v(u^jz^{q-j-1}y)\\
		&\qquad\le
		qa+(q-j)(b-a)<c.
	\end{aligned}
	\]
	The strict lower bound follows from $v(y)>a$.
	The upper bound follows from the choice of $z$ and
	the inequality $sa+(q-s)b<c$.
	For consecutive values of $j$, these intervals are
	disjoint. They also lie strictly above $qa$.
	Thus the summands are independent of one another and
	of $W$, whose elements have valuation at most $qa$.
Since multiplication by the fixed nonzero element
	$u^jz^{q-j-1}$ is injective on $U$, each summand
	has dimension $\dim_k U$. We conclude that
	\[
	\dim_k(W+T)
	=qr+(q-s)(\epsilon-e_s).
	\]
	
	\medskip
	\noindent
	\text{Step 3: Construction of the subspaces $S_i$.}
	For $1\le i<q$, let $S_i$ denote the image in $B$
	of the subspace spanned by all products of $i$
	elements of $E_i$.
	We prove that
$$(+):\quad
		\dim_k\big((S_i+M_i)/M_i\big)\ge e_i,
		\qquad
		M_i:=W+T+\sum_{i<j<q}S_j.
$$
	
	The essential point is that the $i$-fold products of
	elements of $E_i$ contribute at least $e_i$ new
	dimensions, even after the previously constructed
	subspaces have been factored out.
	We are going to apply Fact \ref{fkd}   to the homogeneous map
$
	E_i\longrightarrow B/M_i,$ via $
	x\longmapsto x^i+M_i.
$	We first show that its only zero is the origin.
	Write $L_d$ for the image in $A$ of
$
	\{y\in R:v(y)\ge d\}.
$
	Suppose that $x\in E_i$ and
$
	x^i=w+t+y
$
	in $B$, where
	\[
	w\in W,\qquad t\in T,\qquad
	y\in\sum_{i<j<q}S_j.
	\]
	
	Since $x\in E_i$, we have $v(x)>a$, and hence
$
	v(x^i)>ia.
$
	Every nonzero element of $S_j$, for $j>i$,
	is a sum of products of $j$ elements of $E_j$.
	Since every nonzero element of $E$ has valuation
	strictly greater than $a$, these products have
	valuation greater than $ja>ia$.
	
	The construction of $W$ therefore shows that the
	component $w$ comes from $u^iP+\cdots+u^{q-1}P$.
	In particular, it has a lift in $u^i\mathcal N$.
 Similarly, every element of $T$ is a sum of products
	of the form
$
	u^jz^{q-j-1}y$ with $ y\in U.
$
	After removing the factor $y\in\mathcal N$, the
	remaining $q-1$ factors have total valuation at
	least $(q-1)a\ge ia$. Thus $t$ has a lift in
	$\mathcal N L_{ia}$.
It follows that
$
	x^i\in
\mathcal N L_{ia}+H^{i+1}+D_0.
$	Now use the defining condition for $E_i$.
	For every $x\in E_i$, we have
$
	ia+(q-i)v(x)\ge c.
$
	Consequently,
$
	L_{ia}E_i^{q-i}\subseteq D_0.
$
	Multiplying the preceding containment by $x^{q-i}$
	gives
	\[
	\begin{aligned}
		x^q
		&\in
\mathcal N L_{ia}x^{q-i}
		+H^{i+1}x^{q-i}
		+D_0x^{q-i} \subseteq
\mathcal N D_0+H^{q+1}+D_0\mathcal N=0.
	\end{aligned}
	\]
	Here we used
$
\mathcal N D_0=0$ and $H^{q+1}=0.
$ Thus $x^q=0$ in $A$. But the restriction of the
	$q$th-power map to $E$ is injective, by the choice
	of the complement $E$.
Since $k$ is perfect, the $q$th powers of a basis
	of $E$ are linearly independent over $k$.
	They remain linearly independent after extending
	scalars to an algebraic closure. Hence the same
	argument works over the algebraic closure, and
	$x^q=0$ forces $x=0$.
We have proved that the homogeneous map
$
	E_i\longrightarrow B/M_i,x\longmapsto x^i+M_i
$
	has no nonzero zero, even after extending the
	ground field to an algebraic closure.	
	Then
$
	\dim_k((S_i+M_i)/M_i)\stackrel{\ref{fkd}}\ge e_i,
$
	which proves (+).

We now add the subspaces \(S_i\) successively, in the order
\(S_{q-1},S_{q-2},\ldots,S_1\). By \((+)\), at the stage when
\(S_i\) is added, the dimension increases by at least \(e_i\).
Indeed, with
\[
M_i=W+T+\sum_{i<j<q}S_j,
\]
we have
\[
\dim_k(M_i+S_i)-\dim_k M_i
=\dim_k\big((S_i+M_i)/M_i\big)\ge e_i.
\]
Iterating these inequalities gives
\[
\dim_k\left(W+T+\sum_{i=1}^{q-1}S_i\right)
\ge \dim_k(W+T)+\sum_{i=1}^{q-1}e_i.
\]
Since all these subspaces are contained in \(B=\mathfrak m/J\) we obtain\[
\begin{aligned}
	\ell_R(\mathfrak m/J)
	&\ge \dim_k\left(W+T+\sum_{i=1}^{q-1}S_i\right)\\
	&\ge qr+(q-s)(\epsilon-e_s)
	+\sum_{i=1}^{q-1}e_i,
\end{aligned}
\]
as desired.
\end{proof}

\begin{corollary}\label{cor:one}
	If $\overline I$ is defined by one discrete valuation and
	$\ellR(\overline I/I)=1$, then $\Dq(I)\ge0$ for every $q=p^e$.
\end{corollary}
\begin{proof}
	Here $\m\overline I\subseteq I$ and $\epsilon\le1$.
	If $\epsilon=0$ the ordinary valuation count suffices. Otherwise
	$E$ is a line, so its nonzero elements have the same value.
\end{proof}

\end{document}